\documentclass[10pt,a4paper]{article}

\ifdefined\pdfsuppressptexinfo
\fi

\usepackage[utf8]{inputenc}
\usepackage[T1]{fontenc} 
\usepackage[left=2cm,right=2cm,top=2cm,bottom=2cm]{geometry}

\usepackage{authblk}

\usepackage{graphicx}

\makeatletter
\newcommand{\preservePDFgroup}{%
  \ifdefined\Gread@transgroupfalse
    \let\Gread@transgrouptrue\Gread@transgroupfalse
  \fi
}
\makeatother

\usepackage{multirow}
\usepackage{amsmath,amssymb,amsfonts}
\usepackage{amsthm}
\usepackage{mathrsfs}
\usepackage[page]{appendix}
\usepackage{textcomp}
\usepackage{manyfoot}
\usepackage[rightcaption]{sidecap}
\usepackage{physics} % Derivatives
\usepackage{lineno}
\usepackage{hyperref}
\usepackage{tabularx}
\usepackage{booktabs}
\usepackage{longtable}
\usepackage{bm}
\usepackage{subcaption}
\usepackage{makecell}
\usepackage{mathtools}

\renewcommand{\epsilon}{\varepsilon}
\renewcommand{\theta}{\vartheta}
\renewcommand{\rho}{\varrho}
\renewcommand{\phi}{\varphi}

\title{\textsc{QuasiP}: A COCO-Based Toolbox for Continuation of Quasi-periodic Solutions in Nonlinear ODEs}

\usepackage{etoolbox}
\BeforeBeginEnvironment{verbatim}{\begin{samepage}}
\AfterEndEnvironment{verbatim}{\end{samepage}}

\apptocmd{\thebibliography}{%
  \setlength{\itemsep}{1.5pt plus 0.5pt minus 0.5pt}%
  \setlength{\parsep}{0pt}%
}{}{}

\AtBeginDocument{%
  \setlength{\abovedisplayskip}{7pt plus 2pt minus 3pt}%
  \setlength{\belowdisplayskip}{7pt plus 2pt minus 3pt}%
  \setlength{\abovedisplayshortskip}{0pt plus 2pt}%
  \setlength{\belowdisplayshortskip}{5pt plus 2pt minus 2pt}%
}

\author[1]{Junqing Wu}
\author[2]{Jun Jiang}
\author[1]{Mingwu Li\thanks{Corresponding author: Mingwu Li, \href{mailto:limw@sustech.edu.cn}{limw@sustech.edu.cn}.\newline
  Email addresses:
  \href{mailto:wujq@sustech.edu.cn}{wujq@sustech.edu.cn} (J. Wu) and
  \href{mailto:jun.jiang@mail.xjtu.edu.cn}{jun.jiang@mail.xjtu.edu.cn} (J. Jiang).}}

\affil[1]{Department of Mechanics and Aerospace Engineering, Southern University of Science and Technology, No. 1088 Xueyuan Avenue, Shenzhen, 518055, China}
\affil[2]{State Key Laboratory for Strength and Vibration, Xi’an Jiaotong University, No. 28, West Xianning Road, Xi’an, 710049, China}

\date{December 29, 2026}

\hypersetup{
    pdftitle={QuasiP: A COCO-Based Toolbox for Continuation of Quasi-periodic Solutions in Nonlinear ODEs},
    pdfauthor={Junqing Wu, Jun Jiang, Mingwu Li},
    pdfkeywords={Quasi-periodic solutions, Invariant torus, Numerical continuation, Phase condition, Stability analysis}
}

\begin{document}

\maketitle

\begin{abstract}

We introduce a COCO-based toolbox for numerical continuation of quasi-periodic solutions in first- and second-order nonlinear ODEs. It enables the computation of quasi-periodic solution branches with torus-doubling characteristics for both autonomous and non-autonomous dynamical systems. It currently integrates two state-of-the-art numerical approaches: namely the multi-step variable-coefficient formulation (\textit{m}-VCF), which directly solves the partial differential equations governing the invariant torus, and the Fourier series expansion-based shooting method (FSE-SHT), which searches for invariant trajectories satisfying a Poincaré map. A robust phase condition is employed to resolve the phase ambiguity of the invariant torus arising from unknown base frequencies. Lyapunov stability analysis is performed as a post-processing step after continuation. Numerical examples demonstrate that \textit{m}-VCF is highly robust and accurate, and is thus suited to in-depth analysis, while FSE-SHT features fewer unknowns and supports parallel computation, rendering it suitable for high-dimensional systems. Furthermore, the toolbox reduces naturally to the computation of periodic solutions.
\end{abstract}

\vspace{0.5cm}


\section*{Nomenclature}

\begingroup
\renewcommand{\arraystretch}{1.10}
\begin{longtable}{@{}p{3.5cm}p{\dimexpr\textwidth-3.5cm-2\tabcolsep\relax}@{}}
	\toprule
	$a$ & dimension of the parameter vector $\mathbf{p}$ \\
	$\mathbf{A},\mathbf{B},\mathbf{C}\in\mathbb{R}^{n\times n}$ & coefficient matrices of the linear term $\mathbf{l}$ \\
	$\bm{\mathcal{C}}\in\mathbb{R}^{NL}$ & vector of undetermined coefficients of the NAEs, such as $\mathbf{X}^d$ in \textit{m}-VCF and $\mathbf{Y}_s,\, \bar{\mathbf{y}}_s$ in FSE-SHT \\
	$d$ & number of base frequencies, i.e., dimension of the invariant torus \\
	$e$ & number of base frequencies of the excitation \\
	$\mathbf{e}_k$ & $k$-th column of the perturbation matrix of $\hat{\mathbf{E}}_j$ \\
	$\hat{\mathbf{E}}_j,\,\tilde{\mathbf{E}}_j,\,\mathbf{E}_j$ & the perturbation matrix at $t_j$ computed using discrete Gram--Schmidt orthonormalization \\
	$\mathbf{f}\in\mathbb{R}^{n}$ & right-hand side (vector field) of the ODEs \\
	$\mathbf{f}_e\in\mathbb{R}^{n}$ & external excitation part of $\mathbf{f}$ \\
	$\mathbf{f}_n\in\mathbb{R}^{n}$ & autonomous nonlinear part of $\mathbf{f}$ \\
	$\mathbf{g}\in\mathbb{R}^{N}$ & vector field of the first-order ODEs \\
	$\mathrm{H}_i$ &  the maximum harmonic order associated with $\omega_i$ for harmonic balance method \\
	$\bm{\mathcal{H}}$ & quasi-periodic trigonometric functions \\
	$\mathbf{J}(t)$ & Jacobian matrix, $\mathbf{J}=\partial\mathbf{g}/\partial\mathbf{y}$ \\
	$k_i$ & discrete parameter of the shape function in the $i$-th direction \\
	$\mathbf{l}\in\mathbb{R}^{n}$ & linear term of the ODEs, $\mathbf{l}=\mathbf{A}\ddot{\mathbf{x}}+\mathbf{B}\dot{\mathbf{x}}+\mathbf{C}\mathbf{x}$ \\
	$L$ & number of coefficients retained per undetermined system variable \\
	$\mathrm{L}_1$ & number of subintervals partitioning $\phi_1$ \\
	$m_i$ &  the degree of Lagrange basis polynomials associated with $\omega_i$ for collocation method\\
	$M$ & number of trajectory segments of the shooting method \\
	$\bm{\mathcal{M}}$ & monodromy matrix \\
	$n$ & dimension of $\mathbf{x}$ (number of degrees of freedom) \\
	$N$ & number of undetermined system variables \\
	$N_{Ly}$ & iteration count of the discrete Gram--Schmidt orthonormalization \\
	$\bm{\mathcal{O}}_{\phi_1}$ & rotation matrix of the FSE-SHT \\
	$\mathbf{p}\in\mathbb{R}^{a}$ & vector of system parameters \\
	$\mathrm{P}_i\in\mathbb{Z}_+$ & period-multiplication number (torus-doubling multiplicity) \\
	$\mathbf{R}\in\mathbb{R}^{NL}$ & residual vector, i.e., the set of nonlinear algebraic equations (NAEs) \\
	$\mathbf{R}^i\in\mathbb{R}^{n\mathrm{U}_{1:i}}$ & the $i$-th residual system in the \textit{m}-VCF framework \\
	$\mathrm{S}_i$ & number of sampling points on $[0,2\pi)$ \\
	$\breve{\mathrm{S}}_i$ & number of sampling points on $[0,2\mathrm{P}_i\pi)$, $\breve{\mathrm{S}}_i=\mathrm{P}_i\mathrm{S}_i$ \\
	$\tilde{\mathrm{S}}_i$ & number of densely sampled points on $[0,2\pi)$, $\tilde{\mathrm{S}}_i=z\mathrm{S}_i$ \\
	$t\in\mathbb{R}$ & time (independent variable of the ODEs) \\
	$T_i$ & period, $T_i=2\pi/\omega_i$ \\
	$\mathrm{U}_i$ & number of periodic shape functions in the $i$-th direction \\
	$w_i$ &  the position of neighboring points associated with $\omega_i$ for finite difference method \\
	$\mathbf{x}\in\mathbb{R}^{n}$ & vector of system variables (state vector) of the ODEs \\
	$\mathbf{X}^{i}(\mathbf{k}_1^i,\bm{\tau}_{i+1}^d)$ & vector of variable coefficients at step $i$ of the \textit{m}-VCF \\
	$\mathbf{X}_c(\tilde{\mathbf{k}})$ & vector of complex Fourier coefficients \\
	$\mathbf{y}\in\mathbb{R}^{N}$ & vector of state variables in the first-order reformulation \\
	$\bar{\mathbf{y}}_{s;j},\ \bar{\mathbf{y}}_{e;j}$ & discrete points at the start/end of the $j$-th segment \\
	$\mathbf{Y}_{s;j},\ \mathbf{Y}_{e;j}$ & Fourier coefficients at the start/end of the $j$-th trajectory segment \\
	$\hat{\mathbf{y}}_{e;m},\ \hat{\mathbf{Y}}_{e;m}$ & transformed discrete points and Fourier coefficients at the end of the $m$-th trajectory segment \\
	$\alpha$ & argument of the monodromy eigenvalue $\psi=\mathrm{e}^{\mathrm{i}\alpha}$ \\
	$\varepsilon$ & scale parameter in the TR-bifurcation initialization \\
	$\theta_i$ & $i$-th torus coordinate, $\theta_i=\mathrm{mod}(\omega_it,2\mathrm{P}_i\pi)$ \\
	$\hat{\theta}_i$ & vector of initial phases of the torus coordinates \\
	$\lambda$ & continuation parameter \\
	$\bm{\Lambda}_{i}{}^1,\bm{\Lambda}_{i}{}^2$ & transformation matrices of coefficient-associated vector in \textit{m}-VCF \\
	$\bm{\Theta}^0$ & force distribution matrix generally being the $n\times n$ identity matrix \\
	$\bm{\nu}(\theta_1)$ & eigenvector of the monodromy matrix $\bm{\mathcal{M}}_{\theta_1}$ associated with $\psi=\mathrm{e}^{\mathrm{i}\alpha}$ \\
	$\rho_j$ & frequency ratio $\omega_j/\omega_1$ \\
	$\sigma_k$ & $k$-th first-order Lyapunov exponent \\
	$\tau_i$ & variable in multi-period (MP) hyper-time domain \\
	$\Upsilon_i$ & coefficient-associated vector of the $i$-th proposed orthogonal phase condition (OPC) \\
	$\phi_i$ & variable in multi-trajectory (MT) hyper-time domain \\
	$\omega_i$ & base frequency \\
	$\bm{\omega}_{u}$ & vector of a priori unknown base frequencies \\
	$\bm{\Gamma}_{i}{}^0,\,\bm{\Gamma}_{i}{}^1,\,\bm{\Gamma}_{i}{}^{0,-1}$ & transformation matrices of the \textit{m}-AUS, $\bm{\Gamma}_i{}^{0,-1}\times\bm{\Gamma}_i{}^0 = \mathbf{I}_{\mathrm{U}_i}$ \\
	$\bm{\Gamma},\, \bm{\Gamma}^{-1}$ & transformation matrices of the \textit{s}-AUS, $\bm{\Gamma}^{-1}\times\bm{\Gamma} = \mathbf{I}_{\mathrm{U}_{2:d}}$ \\
	$\bm{\Psi}$ & state transition matrix \\
	$\bm{\Xi}_{i}{}^{0},\ \bm{\Xi}_{i}{}^{1},\ \bm{\Xi}_{i}{}^{2}$ & invariant (differentiation) matrices of the \textit{m}-VCF \\
	$\bm{\Xi}^{1;i}$ & invariant (differentiation) matrix of the FSE-SHT \\
	$\otimes$ & Kronecker product \\
	$\square_{a}^{b}$ & vector notation for $[\square_a,\square_{a+1},\cdots,\square_b]^{\top}$, where $a,b\in\mathbb{Z}_+$ and $a\le b$ \\
	$\square_{a:b}$ & scalar notation for $\prod_{l=a}^b\square_l$, where $a,b\in\mathbb{Z}_+$ and $a\le b$ \\
	$\mathbf{I}_\square$ & $\square\times \square$ identity matrix \\
	$\delta\square$ & the increment or perturbation of $\square$ \\
	$\Delta\square$ & the tangent vector of $\square$ in predictor during continuation \\
	\bottomrule
\end{longtable}
\endgroup
\addtocounter{table}{-1}

\section{Introduction}\label{sec1}

\subsection{Motivation}\label{sec1.1}

Recently, quasi-periodic solutions have been widely reported in numerous scientific and engineering fields. Owing to their multiple incommensurate base frequencies, these solutions pose a greater computational challenge than periodic ones, even when only two base frequencies are present. There are three main mechanisms for the emergence of such solutions in nonlinear dynamical systems.
\begin{itemize}
	\setlength{\itemsep}{0pt}
	\setlength{\parskip}{0pt}
	\item Systems forced by quasi-periodic excitation can directly exhibit quasi-periodic behavior. Constrained by non-superposition effects, the frequency composition of the response becomes more complicated \cite{Hou2023ND,Du2023ND};
	\item Systems under internal resonance conditions, remarkable modal coupling and energy exchange occur. The resulting incommensurate frequencies cause the system to exhibit quasi-periodic behavior \cite{Li2022NDpart1,Li2022NDpart2,Wei2026};
	\item Systems with mechanisms such as negative damping or motion feedback exhibit self-excited effects, which
	can also give rise to quasi-periodic motion \cite{VENKATRAMANI2017390,Wu2024JSV}.
\end{itemize}
More importantly, these three mechanisms are often coupled and coexist in practical nonlinear systems, giving rise to complex quasi-periodic behavior that may involve more than two base frequencies. Accordingly, the computation and analysis of quasi-periodic solutions with multiple base frequencies possess practical engineering relevance.

Transitions and bifurcations involving equilibria, periodic, quasi-periodic, and chaotic solutions constitute long-standing research topics in nonlinear dynamics.  For instance, a stable equilibrium loses stability at a Hopf bifurcation, giving birth to a periodic orbit; such a periodic orbit can further undergo a Neimark–Sacker bifurcation and turn into quasi-periodic motion with two incommensurate base frequencies. The Landau conjecture \cite{Landau1944} states that an equilibrium can eventually lead to chaos after an infinite sequence of generalized Hopf bifurcations. The subsequent Ruelle-Takens-Newhouse theory \cite{Newhouse1978} further demonstrates that only three generalized Hopf bifurcations are sufficient to break invariant tori and directly yield chaos. Furthermore, the torus-doubling route to chaos of quasi-periodic solutions underscores the importance of quasi-periodic solutions in studying the formation of chaos \cite{Fan2022IJBC}. In summary, developing a unified numerical framework for quasi-periodic solutions is of substantial theoretical value for systematically uncovering the transition mechanisms among these solution types.

The numerical computation of quasi-periodic solutions generally relies on the concept of invariant tori in phase space. Benefiting from the natural periodic boundary conditions along each torus coordinate of invariant tori, researchers frequently extend well-established numerical methods for periodic solutions to quasi-periodic problems. However, such extensions are mostly restricted to the special case of two base frequencies. Moreover, unlike equilibria and periodic solutions, which are supported by widely adopted general-purpose continuation and bifurcation toolboxes such as \textsc{MatCont} \cite{Dhooge2003}, \textsc{NLvib} \cite{Krack2025HB,Krack2023NLvib}, and COCO-based \cite{Dankowicz2013Recipes} \textsc{eq}, \textsc{po}, and \textsc{forward} \cite{LiForward} toolboxes, the existing toolboxes for quasi-periodic solutions still suffer from several limitations. Here, the COCO-based \textsc{Tor} toolbox \cite{Li2019TorusCollocation} is restricted to collocation discretization for quasi-periodic solutions with two base frequencies, suffers from computational bottlenecks in high-dimensional systems, and lacks stability analysis for invariant tori. The recently developed \textsc{CoSTAR} \cite{Simon2022ND,Hetzler2023GAMM,Hetzler2025CoSTAR} claims to unify the solution procedures for equilibria, periodic orbits, and two-frequency quasi-periodic solutions, yet it relies on mutually independent workflows in practice. One notable strength of \textsc{CoSTAR} is its support for Lyapunov-based stability analysis of quasi-periodic solutions. Accordingly, a unified toolbox capable of computing quasi-periodic solutions with an arbitrary number of base frequencies is highly desirable.

\subsection{Review of numerical methods}\label{sec1.2}

The multi-dimensional harmonic balance method (MHB), when combined with the alternating frequency-time domain approach (AFT), is widely adopted for PDEs subject to periodic boundary conditions. It approximates invariant tori using multi-dimensional Fourier series and yields a set of Nonlinear Algebraic Equations (NAEs) via Fourier–Galerkin projection, though most implementations are restricted to the two-dimensional case \cite{Legrand2006,Liao2020,Junge2021}. Variable-coefficient harmonic balance (VCHB) \cite{Schilder2006,Zhou2015MSP} serves as an alternative, in which the 2-torus is first approximated by trigonometric functions with variable coefficients, and discretization of these functions produces a discrete periodic system for those coefficients that is subsequently solved by HB. In addition, the two-time-scale incremental harmonic balance method (IHB-TTS) \cite{Li2025ND,Li2025CNSNS} and the twice incremental harmonic balance method (T-IHB) \cite{Zheng2022JCND}, both developed based on the IHB framework, are equivalent to the MHB and VCHB, respectively. Indeed, these two families of HB-type methods are mutually convertible \cite{Wu2023MSSP}. The \textsc {CoSTAR} toolbox opts for the widely adopted MHB to compute quasi-periodic solutions with two base frequencies.

Beyond these multi-frequency-domain approaches, researchers have also devoted efforts to developing hyper-time-domain methods. In the spectral collocation method (SCO), the invariant torus is approximated by series of basis functions constructed from unknown coefficients at base points, such as trigonometric functions \cite{Trummer2000ANM,Mavriplis2011MMNP}, Lagrange polynomials \cite{Roose2007book}, and cubic spline interpolants. The invariant torus is then required to satisfy the PDEs exactly at the collocation points, yielding a set of NAEs for the unknown coefficients. Although the extended finite difference method (EFD) \cite{Schilder2005SIADS,Fiedler2021PhD} does not employ explicit basis functions, it uses a difference scheme on the points adjacent to the base points to discretize the partial derivatives there, which also yields NAEs for the coefficient determination. Meanwhile, the EFD, owing to its simpler construction, is also adopted in the \textsc{CoSTAR} toolbox. Hyper-time-domain methods generally involve more unknowns than multi-frequency-domain ones, which restricts their practical applications.

The quasi-periodic shooting method, originally constructed from higher-order Poincaré maps \cite{KaasPetersen1987PhysD,Kim1996JSV2} of a single trajectory, suffers from the drawback that the mapped initial states can only be approximated by interpolation after long-time numerical integration. In celestial dynamics, a new shooting strategy for quasi-periodic solutions has been developed: initial points uniformly distributed on a cross-section (invariant circle) of the 2-torus are integrated back to this section, and the coupling between initial and terminal points forms a shooting formulation. The cross-section includes both user-defined geometric circles \cite{Kolemen2012CMDA} and first-order Poincaré sections from stroboscopic maps \cite{Gomez2001PhysD,Olikara2012AAS}. The latter is widely used because trajectories return synchronously and satisfy the prescribed phase difference, so the NAEs relating the initial and terminal points of the trajectories can be derived via Fourier series expansion \cite{Barresi2017PhD,Lujan2023PhD}. Compared with directly solving for invariant tori, such methods deal with objects of dimension one less, yet they are also more sensitive to initial guesses and susceptible to divergence. Meanwhile, since the number of trigonometric functions is forced to match that of the sampling points, this class of methods is prone to frequency aliasing. By adopting collocation instead of time integration, \textsc{Tor} formulates a larger-scale system of NAEs to simultaneously solve for the discrete points of the trajectory family \cite{Li2019Torus}. While this scheme yields improved convergence properties, it comes at the expense of elevated computational cost \cite{Liang2025ND}. The \textsc{CoSTAR} toolbox implements shooting based on the first-order Poincaré map; however, its NAEs are derived via interpolation and lack explicit analytical expressions.

For quasi-periodic solutions induced by internal resonance or self-excitation, multiple base frequencies may be unknown a priori. With no excitation to lock these phases, invariant tori admit non-unique phases for the corresponding torus coordinates. The phase condition is introduced to constrain this phase indeterminacy. The simplest phase condition imposes that the derivative of one DOF with respect to the torus coordinate associated with an unknown base frequency is zero at the initial hyper-time \cite{Peletan2014ND,Zheng2023CNSNS}. For complex systems, several such extremal points may arise, which may also lead to convergence failure. More robust phase conditions enforce orthogonality between the current and reference solutions at the initial hyper-time \cite{Barresi2017PhD,Lujan2023PhD}, or even orthogonality in an integral sense \cite{Simon2022ND,Hetzler2023GAMM}. That said, the introduction of such reference solutions adds implementation complexity. \textsc{Tor} and \textsc{CoSTAR} adopt these two phase conditions respectively.

\subsection{COCO and \textsc{QuasiP}}\label{sec1.3}

In recent years, numerical continuation algorithms for quasi-periodic solutions have been extended to admit an arbitrary number of base frequencies. Two representative approaches are the multi-step variable-coefficient formulation (\textit{m}-VCF) \cite{JQ2026AMS}  and the Fourier-series-expansion-based shooting method (FSE-SHT) \cite{JQ2026MSSP}
\begin{itemize}
	\setlength{\itemsep}{0pt}
	\setlength{\parskip}{0pt}
	
	\item \textit{m}-VCF: It provides a unified framework that enables HB, CO, or FD to be used for solving quasi-periodic solutions with multiple base frequencies, where high-dimensional invariant tori governed by low-dimensional PDEs are successively transformed into lower-dimensional tori of one fewer dimension governed by higher-dimensional PDEs. This recursion continues until the problem reduces to periodic orbits governed by ODEs, and ultimately to root-finding under NAE constraints. Notably, the proposed multi-step alternating $\mathbb{U}$ and $\mathbb{S}$ domain (\textit{m}-AUS) method, where $\mathbb{U}$ denotes the domain for shape functions of the discretization scheme and $\mathbb{S}$ represents the discretized hyper-time domain, decouples the evaluation
	of the nonlinear term in the conventional implementation and yields a marked gain in computational efficiency. 
	
	\item FSE-SHT: It proposes two types of shooting methods, formulated in the hyper-time and multi-frequency
	domains, for solving quasi-periodic solutions with multiple base frequencies, where Fourier series expansions are employed to derive the relations between Fourier coefficients defined on the initial and terminal sections of the trajectories. Coupled with the AFT technique and numerical integration, this framework produces the shooting formulation with a reduced number of unknowns, particularly advantageous in the multi-frequency setting. Meanwhile, it also avoids potential frequency aliasing encountered in previous approaches. More importantly, the trajectories can be integrated in parallel, which further facilitates efficient computation for high-dimensional systems. 
	
\end{itemize}
Additionally, built upon the orthogonality of continuation iterates, the new orthogonal phase condition (OPC) \cite{JQ2025JSV} demonstrates good robustness without requiring reference solutions.

For the above zero problem of NAEs, \textsc{COCO} \cite{Dankowicz2013Recipes} adopts a universal construction paradigm in which any analysis is cast as an augmented system of zero equations, monitor functions, and event conditions, thereby turning the solution of implicit manifolds into a highly tractable procedure—parameter continuation, event detection, and branch switching emerge as natural manipulations of this system. Based on the above methodological advances, we implement \textsc{QuasiP} as a native \textsc{COCO} toolbox, which offers the following distinctive capabilities not jointly available in existing toolboxes such as \textsc{Tor} and \textsc{CoSTAR}
\begin{itemize}
	\setlength{\itemsep}{0pt}
	\setlength{\parskip}{0pt}
	
	\item Presents a unified numerical framework for quasi-periodic solutions with an arbitrary number of base frequencies, where periodic solutions arise naturally as the degenerate case of a one-frequency torus;
	
	\item Computes and continues quasi-periodic solutions exhibiting torus-doubling behavior, thereby enabling systematic investigation of the torus-doubling route to chaos;
	
	\item Develops a unified formulation for first- and second-order ODE systems, covering autonomous as well as periodically and quasi-periodically forced non-autonomous systems;
	
\end{itemize}
Beyond these novel features, \textsc{QuasiP} also inherits the strengths of existing toolboxes
\begin{itemize}
	\setlength{\itemsep}{0pt}
	\setlength{\parskip}{0pt}
	\item From \textsc{Tor}, the initialization procedure for quasi-periodic solutions arising at a Neimark--Sacker (torus) bifurcation of a periodic orbit;
	\item From CoSTAR, the efficient Lyapunov-exponent-based stability assessment of quasi-periodic tori \cite{Robert2024ND}.
\end{itemize}

The toolbox is publicly available.

\subsection{Organization of this paper}\label{sec1.4}

The rest of this paper is organized as follows. Sec. \ref{sec2} formulates the governing equations and defines the quasi-periodic continuation problem for invariant tori. Sec. \ref{sec3} describes the proposed \textsc{Starter}-\textsc{Generator}-\textsc{Processor} framework for computing $d$-tori, covering the \textit{m}-VCF and FSE-SHT formulations, the phase conditions, post-processing for the amplitude and stability of quasi-periodic solutions, as well as the initialization procedure. Sec. \ref{sec4} introduces the code organization and modular structure of the \textsc{QuasiP} toolbox. Representative numerical examples are presented in Sec. \ref{sec5} to demonstrate the capacity and performance of the developed toolbox, followed by concluding remarks in Sec. \ref{sec6}.

\section{Problem setup}\label{sec2}

Consider the following nonlinear system given by the ODEs
\begin{equation}
	\underbrace{\mathbf{l}(\ddot{\mathbf{x}}(t),\dot{\mathbf{x}}(t),\mathbf{x}(t),\mathbf{p})}_{=\,\mathbf{A}(\mathbf{p})\ddot{\mathbf{x}}+\mathbf{B}(\mathbf{p})\dot{\mathbf{x}}+\mathbf{C}(\mathbf{p})\mathbf{x}}
	= \underbrace{\mathbf{f}(\mathbf{x}(t),\dot{\mathbf{x}}(t),\bm{\omega}_1^e t,\mathbf{p})}_{=\,\mathbf{f}_n(\mathbf{x},\dot{\mathbf{x}},\mathbf{p}) + \mathbf{f}_e(\bm{\omega}_1^e t,\mathbf{p})}
    \label{eqtdomain}
\end{equation}
where vector notation $\square_a^b$ denotes $[\square_a,\square_{a+1},\cdots,\square_b]^\top$ with $a,b\in\mathbb{Z}_+$ and $a\le b$; $\mathbf{x}\in \mathbb{R}^n$ denotes the vector of system variables, and over-dots represent derivatives of $\mathbf{x}$ with respect to time $t\in \mathbb{R}$; the matrices $\mathbf{A}$, $\mathbf{B}$ and $\mathbf{C} \in \mathbb{R}^{n\times n}$ in the linear term $\mathbf{l}\in \mathbb{R}^{n}$ are functions of the system parameters $\mathbf{p}\in\mathbb{R}^a$, and the ODEs can be recast into a first-order form when the matrix $\mathbf{A}$ vanishes; the nonlinear term $\mathbf{f}_n\in \mathbb{R}^n$ can be a function of $\mathbf{x}$, $\dot{\mathbf{x}}$, and $\mathbf{p}$; the $e$ base frequencies $\bm{\omega}_1^e$ are imposed on the ODEs by the external excitation $\mathbf{f}_e \in \mathbb{R}^n$, which is $2\pi$-periodic with respect to each argument $\omega_it$. It thus encompasses autonomous ($e=0$) and non-autonomous systems subjected to periodic ($e=1$) or quasi-periodic ($e\ge 2$) forcing. 

Without loss of generality, the ODEs admit quasi-periodic solutions characterized by $d \geq e$ base frequencies $\bm{\omega}_1^d$, where $\bm{\omega}_u:=\bm{\omega}_{e+1}^d$ denotes the vector of a priori unknown base frequencies, and these solutions satisfy $2\mathrm{P}_i\pi$-periodicity with respect to each angular argument $\omega_i t$, namely
\begin{equation}
	\begin{aligned}
		\mathbf{x}(\cdots,\omega_it,\cdots)
		= \mathbf{x}(\cdots,\omega_it+2\mathrm{P}_i\pi,\cdots) 
		, \quad i = 1,2,\cdots,d
	\end{aligned}
\end{equation} 
where period-multiplication number $\mathrm{P}_i\in\mathbb{Z}_+$ enables the solutions to exhibit torus-doubling behavior. The $d$-dimensional invariant torus ($d$-torus) $\mathbf{x}(\bm{\theta}_1^d)$ is typically introduced to determine the quasi-periodic solution by torus coordinates $\theta_i = \mathrm{mod}(\omega_it,2\mathrm{P}_i\pi)$, where the trajectory of $\mathbf{x}(t)$ can densely fill on invariant torus. Moreover, due to a priori unknown base frequencies $\bm{\omega}_{e+1}^d$, if $\mathbf{x}_s(\bm{\theta}_1^d)$ is a solution in system \eqref{eqtdomain}, $\mathbf{x}_s(\bm{\theta}_1^d+\hat{\bm{\theta}}_1^d)$ is also a solution, with $\hat{\theta}_{i}\in[0,2\mathrm{P}_i\pi)$ for the initial phase $\hat{\bm{\theta}}_1^d = [0;\cdots;0;\hat{\theta}_{e+1};\cdots;\hat{\theta}_{d}]$. To eliminate this phase ambiguity, the $d$-torus $\mathbf{x}(\bm{\theta}_1^d)$ constrained to a well-defined subspace by setting each $\hat{\theta}_{i}=0$ is adopted to uniquely determine the time-domain solution $\mathbf{x}(t)$.

To this end, \textsc{QuasiP} toolbox formulates the following continuation problem in COCO \cite{Dankowicz2013Recipes}
\begin{equation}
	\boldsymbol{\mathcal{R}}\big((\bm{\mathcal{C}},\bm{\omega}_{e+1}^d),(\bm{\omega}_1^e,\mathbf{p})\big)
	=\begin{cases}
		\mathbf{R}(\bm{\mathcal{C}},\bm{\omega}_1^d,\mathbf{p}) = \mathbf{0} \\
		PC_i(\bm{\mathcal{C}}) = 0,\quad i = e+1,\dots,d
	\end{cases}
	\label{eqNAEs}
\end{equation}
to compute the $d$-torus $\mathbf{x}(\bm{\theta}_1^d)$ for the rewritten system
\begin{equation}
	\mathbf{l}(\ddot{\mathbf{x}}(\bm{\theta}_1^d),\dot{\mathbf{x}}(\bm{\theta}_1^d),\mathbf{x}(\bm{\theta}_1^d),\mathbf{p}) = \mathbf{f}(\mathbf{x}(\bm{\theta}_1^d),\dot{\mathbf{x}}(\bm{\theta}_1^d),\bm{\theta}_1^e,\mathbf{p})
    \label{eqtoridomain}	
\end{equation}
where $(\bm{\mathcal{C}},\bm{\omega}_{e+1}^d) \in \mathbb{R}^{NL}\times \mathbb{R}^{d-e}$ denotes problem variables, with $N$ being the number of undetermined system variables (e.g., $\mathbf{x}$ and sometimes $\dot{\mathbf{x}}$) and $L$ the number of coefficients retained per variable. $(\bm{\omega}_1^e,\mathbf{p})\in \mathbb{R}^e\times \mathbb{R}^{a}$ denotes prescribed problem parameters; the set of NAEs, $\mathbf{R}(\bm{\mathcal{C}},\bm{\omega}_1^d,\mathbf{p}): \mathbb{R}^{NL}\times\mathbb{R}^d\times\mathbb{R}^a \to \mathbb{R}^{NL}$, provides a unified formulation for various numerical methods, where the undetermined coefficients $\bm{\mathcal{C}} \in \mathbb{R}^{NL}$ approximately characterize the dynamical behavior of the torus; the $d-e$ phase conditions $PC_i(\bm{\mathcal{C}})$ are used to fix the initial phase of the torus due to unknown frequencies.

\section{Methodology}\label{sec3}

Following \cite{Dhooge2003}, \textsc{QuasiP} implements a \textsc{Starter}-\textsc{Generator}-\textsc{Processor} technique to compute $d$-tori, namely 1) \textsc{Starter}: initialization of torus for prescribed problem parameters; 2) \textsc{Generator}: continuation of nonlinear algebraic equations (NAEs) by numerical methods and phase conditions; and 3) \textsc{Processor}: amplitude computation and stability analysis of tori. \textsc{Generator} dictates the specific operations of \textsc{Processor} and \textsc{Starter}. For this reason, the methodology is presented in this order.

\subsection{\textsc{Generator}}\label{sec3.1}

\subsubsection{Numerical methods}\label{sec3.1.1}

The existing numerical methods either solve the partial differential equations (PDEs) governing the invariant torus or locate invariant trajectories satisfying the Poincaré map. \textsc{QuasiP} adopts the multi-step variable-coefficient formulation (\textit{m}-VCF) \cite{JQ2026AMS} and the Fourier series expansion-based shooting method (FSE-SHT) \cite{JQ2026MSSP} to implement the above procedure, respectively.
\begin{table}[htp]
	\centering
	\caption{Implemented numerical methods in \textsc{QuasiP}.}
	\label{tabMethods}
	\begin{tabular}{lll} 
		\toprule
		& \textit{m}-VCF & FSE-SHT \\
		\midrule	
		Discretization objective & Invariant tori & Poincaré sections \\
		Number of coefficients $\bm{\mathcal{C}}$ & $\mathcal{O}(N\mathrm{U}^j \breve{\mathrm{S}}^{d-j}),\, 1\le j \le d $  &  $\mathcal{O}(Nm\mathrm{U}^{d-1})$ or $\mathcal{O}(Nm\breve{\mathrm{S}}^{d-1})$ \\
		Initial-guess sensitivity & Least sensitive (HB-type)   &  Sensitivity reduced by multiple SHT \\
		Parallelizability &  & Excellent speedup \\
		Solution accuracy & High accuracy & Accuracy improves with small size\\
		\bottomrule
	\end{tabular}
\end{table}

Tab. \ref{tabMethods} presents a comparison of the two methods. Here, \textit{m}-VCF usually exhibits good robustness and is recommended for the initial computation of dynamical problems owing to its low risk of continuation failure. However, it yields a large number of unknowns for high-dimensional systems. After obtaining a good initial guess for the torus, FSE-SHT is recommended for this case due to its fewer unknowns and capability of parallel operations. Furthermore, under comparable discretization resolutions in the hyper-time domain, \textit{m}-VCF generally achieves higher computational accuracy than FSE-SHT. One can also trace the solution curves using the latter and then employ the former to obtain high-precision solutions under specific parameters. The implementations of the two methods are summarized as follows.

\addvspace{6pt}
\textbf{1. Multi-step variable-coefficient formulation (\textit{m}-VCF)}
\addvspace{6pt}

The \textit{m}-VCF \cite{JQ2026AMS} adopts a multi-period (MP) hyper-time domain $\bm{\tau}_1^d \in \mathbb{T}^d$ to parameterize the $d$-dimensional invariant torus $\mathbf{x}(\bm{\theta}_1^d)$. Each hyper-time variable satisfies $\frac{\mathrm{d} \tau_i}{\mathrm{d} t} = \omega_i$, so that $\theta_i = \mathrm{mod}(\tau_i,2\mathrm{P}_i\pi)$. Here, the derivatives of the transformed torus $\mathbf{x}(\bm{\tau}_1^d)$ with respect to $t$ and its boundary conditions with respect
to each hyper-time variable $\tau_i$ are given below
\begin{equation}
	\begin{cases}
		\dot{\mathbf{x}}(\bm{\tau}_1^d)  =\sum_{i=1}^{d}\omega_i\frac{\partial \mathbf{x}}{\partial \tau_i} 
		,\quad
		\ddot{\mathbf{x}}(\bm{\tau}_1^d) =\sum_{i,j=1}^{d}\omega_i\omega_j\frac{\partial^2 \mathbf{x}}{\partial \tau_i\partial \tau_j} \\
		\mathbf{x}(\cdots,0,\cdots) 
		= \mathbf{x}(\cdots,2\mathrm{P}_i\pi,\cdots), \quad i =1,2, \cdots,d
	\end{cases}	
	\label{eqtau}
\end{equation}
Further, we rewrite $\mathbf{x}(\bm{\tau}_1^d)$ as $\mathbf{X}^0(\bm{\tau}_1^d)$, which is expanded under periodic boundary conditions
\begin{equation}
	\mathbf{X}^0(\bm{\tau}_1^d) = [\mathbf{I}_n \otimes \mathbf{\Phi}_1(k_1,\tau_1) \otimes \cdots \otimes \mathbf{\Phi}_i(k_i,\tau_i)]\mathbf{X}^i(\mathbf{k}_1^i,\bm{\tau}_{i+1}^d)
	\label{eqX0Xi}	
\end{equation}
where $\otimes$ denotes the Kronecker product of matrices; the $\mathrm{U}_i$ periodic shape functions $\mathbf{\Phi}_i(k_i,\tau_i):\mathbb{U}\times\mathbb{T}\to\mathbb{R}^{1 \times \mathrm{U}_i}$ satisfy the periodicity $\mathbf{\Phi}_i(\tau_i)= \mathbf{\Phi}_i(\tau_i +2\mathrm{P}_i\pi)$, whose discrete parameter $k_i$ is defined over the $\mathbb{U}$ domain, corresponding to the truncated frequency domain for the HB method and the discrete time domain for the CO and FD methods; $\mathbf{X}^i(\mathbf{k}_1^i,\bm{\tau}_{i+1}^d)$ denotes the vector containing $n\mathrm{U}_{1:i}$ variable-coefficients, which is transformed into $\mathbf{X}^d(\mathbf{k}_1^d)$ with $n\mathrm{U}_{1:d}$ unknown coefficients when $i = d$. The scalar notation $\square_{a:b}$ denotes $\prod_{l=a}^b\square_l$ with $a,b\in\mathbb{Z}_+$ and $a\le b$.

\begin{figure}[tb] 
	\centering 
	\preservePDFgroup
	\includegraphics[width=0.80\textwidth]{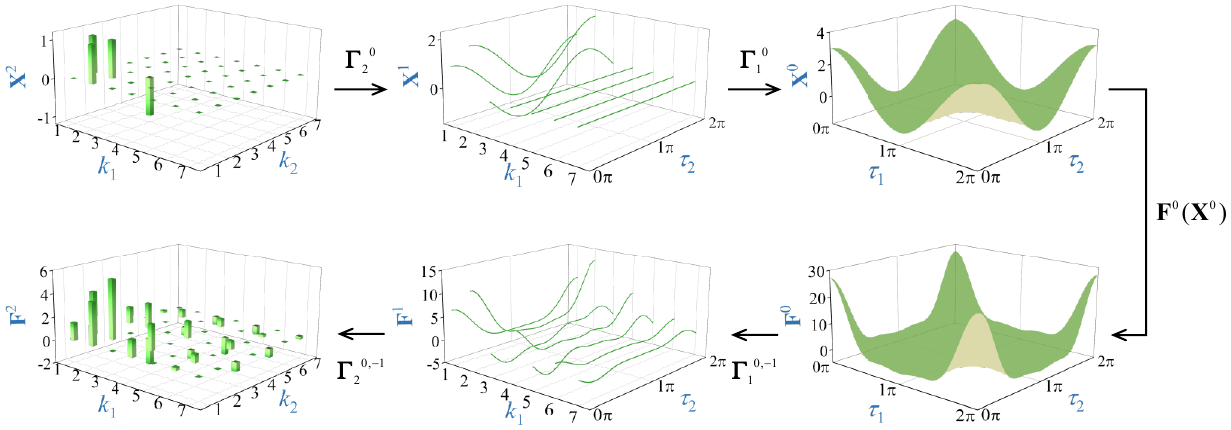} 
	\caption{\small Illustration of the multi-step alternating $\mathbb{U}$ and $\mathbb{S}$ domain method (\textit{m}-AUS)} 
	\label{figmAUS}
	% Flow diagram showing the multi-step alternating U and S domain method (m-AUS) that alternates between the multi-frequency (U) and sampled hyper-time (S) domains.
\end{figure}

Discretizing the shape functions $\mathbf{\Phi}_i$ sequentially yields the following transformation of the equations:
\begin{equation}
	\mathbf{R}^0(\mathbf{X}^0(\bm{\tau}_1^d),\bm{\tau}_1^e,\mathbf{p} )  \xrightarrow{\cdots} \mathbf{R}^i(\mathbf{X}^i(\mathbf{k}_1^i,\bm{\tau}_{i+1}^d),\bm{\tau}_{i+1}^e,\bm{\omega}_1^i,\mathbf{p} )
	\xrightarrow{\cdots} \mathbf{R}^d(\mathbf{X}^d(\mathbf{k}_1^d),\bm{\omega}_1^d,\mathbf{p} ) 
\end{equation}
with residual system
\begin{equation}
	\begin{aligned}
		\mathbf{R}^i  = \mathbf{L}^i(\ddot{\mathbf{X}}^i,\dot{\mathbf{X}}^i,\mathbf{X}^i,\bm{\omega}_1^i,\mathbf{p}) - \bm{\Theta}^i\times\mathbf{F}^i(\mathbf{X}^i,\dot{\mathbf{X}}^i,\bm{\theta}^i(\bm{\tau}_{i+1}^e),\mathbf{p})
		= \textbf{0}
	\end{aligned}
	\label{eqPDEsi}
\end{equation} 
where $\mathbf{L}^0 := \mathbf{l}$, $\mathbf{F}^0 := \mathbf{f}$, $\bm{\Theta}^0 := \mathbf{I}_n$, and $\bm{\theta}^0 := \bm{\theta}_1^e$. The \textit{m}-VCF finds that $\mathbf{L}^i$ and $\bm{\Theta}^i$ can be directly derived from $\mathbf{L}^{i-1}$ and $\bm{\Theta}^{i-1}$ by invariant matrices $\bm{\Xi}_i{}^0(k_i)$, $\bm{\Xi}_i{}^1(k_i)$, and $\bm{\Xi}_i{}^2(k_i) \in \mathbb{R}^{\mathrm{U}_i \times \mathrm{U}_i}$ that depend solely on the discrete parameter $k_i$
\begin{equation}
	\begin{aligned}
		\mathbf{A}^i(\bm{\omega}_1^i,\mathbf{p}) & = \mathbf{A}^{i-1} \otimes \bm{\Xi}_i{}^0 \\
		\mathbf{B}^i(\bm{\omega}_1^i,\mathbf{p}) & = \mathbf{B}^{i-1} \otimes \bm{\Xi}_i{}^0 + 2\mathbf{A}^{i-1} \otimes \omega_i\bm{\Xi}_i{}^1   \\
		\mathbf{C}^i(\bm{\omega}_1^i,\mathbf{p}) & = \mathbf{C}^{i-1} \otimes \bm{\Xi}_i{}^0 + \mathbf{B}^{i-1} \otimes \omega_i\bm{\Xi}_i{}^1 + \mathbf{A}^{i-1} \otimes \omega_i^2\bm{\Xi}_i{}^2  \\
		\bm{\Theta}^{i} & = \bm{\Theta}^{i-1} \otimes \bm{\Xi}_i{}^0 
	\end{aligned}
\end{equation} 
In addition, an efficient multi-step alternating $\mathbb{U}$ and $\mathbb{S}$ domain method (\textit{m}-AUS) is adopted to evaluate the nonlinear term $\mathbf{F}^d(\mathbf{k}_1^d)$ from $\mathbf{F}^0(\bar{\bm{\tau}}_1^d)$ in $\mathbb{S}^d$ domain. Here the $\mathbb{S}$ domain contains $\breve{\mathrm{S}}_i= \mathrm{P}_i\mathrm{S}_i$ uniformly spaced sampling points on the hyper-time interval $\tau_{i}\in[0,2\mathrm{P}_{i}\pi)$, i.e., $\bar{\tau}_{i} = [\tau_{i,1},\,\cdots,\,\tau_{i,\breve{\mathrm{S}}_i}]^{\top}$ with $\tau_{i,k} = 2(k-1)\pi/\mathrm{S}_{i}$. The core idea is demonstrated using a simple case with $d=2$ in Fig. \ref{figmAUS}: first, $\mathbf{X}^d(\mathbf{k}_1^d)$ is successively transformed into $\mathbf{X}^{i}(\mathbf{k}_{1}^{i},\bar{\bm{\tau}}_{i+1}^{d})$, and this recursion proceeds until the variables are expressed in the discrete hyper-time domain $\mathbb{S}^d$, namely $\mathbf{X}^0(\bar{\bm{\tau}}_1^d)$ (occasionally, $\dot{\mathbf{X}}^0(\bar{\bm{\tau}}_1^d)$ also needs to be computed); next, the sampled $\mathbf{F}^0(\bar{\bm{\tau}}_1^d)$ is successively transformed into $\mathbf{F}^{i}(\mathbf{k}_{1}^{i},\bar{\bm{\tau}}_{i+1}^{d})$ to eventually recover $\mathbf{F}^d(\mathbf{k}_1^d)$. Here, the $i$-th transformation above is carried out by

\begin{equation}
	\begin{aligned}
		\mathbf{X}^{i-1}(\mathbf{k}_1^{i-1},\bar{\tau}_{i},\bm{\tau}_{i+1}^d) & = [\mathbf{I}_{n\mathrm{U}_{1:i-1}}  \otimes \bm{\Gamma}_i{}^0(k_i,\bar{\tau}_i)]\mathbf{X}^i(\mathbf{k}_1^{i-1},k_i,\bm{\tau}_{i+1}^d) \\
		\dot{\mathbf{X}}^{i-1}(\mathbf{k}_1^{i-1},\bar{\tau}_{i},\bm{\tau}_{i+1}^d) & = [\mathbf{I}_{n\mathrm{U}_{1:i-1}}  \otimes \omega_i\bm{\Gamma}_i{}^1(k_i,\bar{\tau}_i)]\mathbf{X}^i(\mathbf{k}_1^{i-1},k_i,\bm{\tau}_{i+1}^d) \\
		& \quad + [\mathbf{I}_{n\mathrm{U}_{1:i-1}}  \otimes \bm{\Gamma}_i{}^0(k_i,\bar{\tau}_i)]\dot{\mathbf{X}}^i(\mathbf{k}_1^{i-1},k_i,\bm{\tau}_{i+1}^d) \\
		\mathbf{F}^i(\mathbf{k}_1^{i-1},k_i,\bm{\tau}_{i+1}^d) & = [\mathbf{I}_{n\mathrm{U}_{1:i-1}}  \otimes \bm{\Gamma}_i{}^{0,-1}(k_i,\bar{\tau}_i)]	\mathbf{F}^{i-1}(\mathbf{k}_1^{i-1},\bar{\tau}_{i},\bm{\tau}_{i+1}^d)
	\end{aligned}
\end{equation}
where three matrices $\bm{\Gamma}_i{}^0,\,\bm{\Gamma}_i{}^1 \in \mathbb{R}^{\breve{\mathrm{S}}_i\times\mathrm{U}_i}$ and $\bm{\Gamma}_i{}^{0,-1} \in \mathbb{R}^{\mathrm{U}_i\times\breve{\mathrm{S}}_i}$ depend only on $k_i$ and $\bar{\tau}_i$. Detailed construction of these transformations can be found in Appendix \ref{appA} and \cite{JQ2026AMS}. It should be emphasized that only $\mathrm{P}_i=1$ is allowed in the original reference. By contrast, the \textsc{QuasiP} toolbox extends this setting, enabling the numerical computation of quasi-periodic invariant tori with torus-doubling behaviors.

After $d$ successive discretization operations, we obtain the first part of NAEs $\mathbf{R}(\bm{\mathcal{C}},\bm{\omega}_1^d,\mathbf{p}) = \mathbf{0}$ in Eq. \eqref{eqNAEs}
\begin{equation}
	\begin{aligned}
		\mathbf{R}^d(\mathbf{X}^d,\bm{\omega}_1^d,\mathbf{p} )  = \mathbf{C}^d(\bm{\omega}_1^d,\mathbf{p}) \mathbf{X}^d  - \bm{\Theta}^d\times\mathbf{F}^d(\mathbf{X}^d,\mathbf{p}) = \textbf{0}
	\end{aligned}
\end{equation}
where $\bm{\mathcal{C}}:=\mathbf{X}^d$, $N=n$, and $ L = \mathrm{U}_{1:d} \le \breve{\mathrm{S}}_{1:d}$. It is worth emphasizing that $\breve{\mathrm{S}}_i = \mathrm{U}_i$ for time-domain methods, whereas $\breve{\mathrm{S}}_i \ge \mathrm{U}_i$ is adopted in frequency-domain methods to avoid frequency aliasing arising from violations of the Nyquist sampling theorem.

\addvspace{6pt}
\textbf{2. Fourier series expansion-based shooting method (FSE-SHT)}
\addvspace{6pt}

\begin{figure}[t] 
	\centering 
	\preservePDFgroup
	\includegraphics[width=0.5\textwidth]{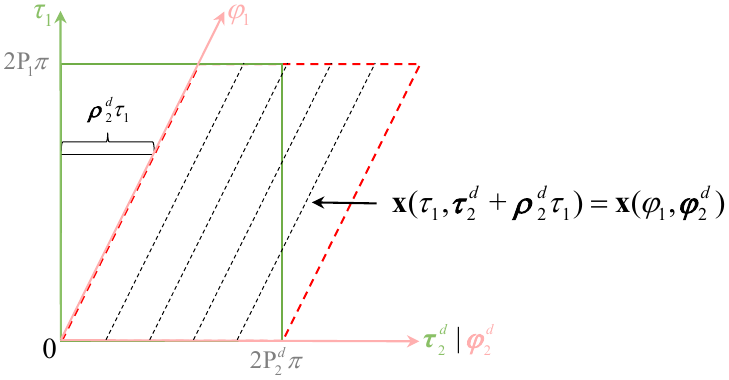} 
	\caption{\small The relationship between multi-period (MP) and multi-trajectory (MT) hyper-time domains.} 
	\label{figtauphi}
	% Schematic illustrating the relationship between multi-period hyper-time domain and multi-trajectory hyper-time domain.
\end{figure}

As shown in Fig. \ref{figtauphi}, FSE-SHT \cite{JQ2026MSSP} indirectly determines the $d$-dimensional invariant torus by locating a collection of invariant trajectories $\mathbf{x}(\tau_1,\bm{\tau}_2^d+\bm{\rho}_2^d\tau_1)$ with $\rho_j = \omega_j/\omega_1$ that satisfy the first-order Poincaré map $\mathbf{x}(0,\bm{\tau}_2^d) = \mathbf{x}(2\mathrm{P}_1\pi,\bm{\tau}_2^d)$. The trajectories originating from arbitrary $\bm{\tau}_2^d$, marked by black dashed lines, densely span a new multi-trajectory (MT) hyper-time domain $\bm{\phi}_1^d$. Within this MT hyper-time domain, the derivative expressions and boundary conditions for the transformed trajectories $\mathbf{x}(\bm{\phi}_1^d,\bm{\phi}_2^d)$ can be obtained by transformation from Eq. \eqref{eqtau}, i.e.,
\begin{equation}
	\begin{cases}
		\dot{\mathbf{x}}(\bm{\phi}_1^d) = \omega_1 \left( \frac{\partial \mathbf{x}}{\partial \phi_1} - \sum_{j=2}^d \rho_j \frac{\partial \mathbf{x}}{\partial \phi_j} \right) + \sum_{j=2}^d \omega_j \frac{\partial \mathbf{x}}{\partial \phi_j}
		=\omega_1 \frac{\partial \mathbf{x}}{\partial \phi_1} = \omega_1 \mathbf{x}^{\prime}
		\\
		\ddot{\mathbf{x}}(\bm{\phi}_1^d) = \omega_1 \frac{\partial \dot{\mathbf{x}}}{\partial \phi_1} =\omega_1{}^2\frac{\partial^2 \mathbf{x}}{\partial \phi_1{}^2} =\omega_1{}^2\mathbf{x}^{\prime\prime} \\
		\mathbf{x}(0, \bm{\phi}_2^d) = \mathbf{x}(2\mathrm{P}_1\pi, \bm{\phi}_2^d - 2\mathrm{P}_1\pi\bm{\rho}_2^d) \\
		\mathbf{x}(\phi_1,\cdots,0,\cdots) = \mathbf{x}(\phi_1,\cdots,2\mathrm{P}_j\pi,\cdots), \quad j=2,3,\cdots,d
	\end{cases}	
\end{equation}
where $\mathbf{x}(0, \bm{\phi}_2^d) = \mathbf{x}(2\mathrm{P}_1\pi, \bm{\phi}_2^d - 2\mathrm{P}_1\pi\bm{\rho}_2^d)$ is the new first-order Poincaré map.

Then the system \eqref{eqtdomain} is usually transformed into the first-order ODEs given below
\begin{equation}
	\omega_1\mathbf{y}^{\prime}(\phi_1,\bm{\phi}_2^d)
	- \mathbf{g}(\mathbf{y}, \bm{\theta}_1^e(\bm{\phi}_1^e,\bm{\omega}_1^e) ,\mathbf{p} ) = \mathbf{0}
	\label{eq1stODE}
\end{equation} 
where state variables $\mathbf{y}\in\mathbb{R}^N$ and vector field $\mathbf{g}\in\mathbb{R}^N$ are reformulated in Tab. \ref{tabyg}. $\mathbf{y}^{\prime}$ represents the derivative of state variables with respect to $\phi_1$. Using a Fourier series expansion with variable-coefficients to approximate $\mathbf{y}(\phi_1,\bm{\phi}_2^d)$, we obtain
\begin{equation}
	\mathbf{y}(\phi_1,\bm{\phi}_2^d) = [\mathbf{I}_{N} \otimes \bm{\mathcal{H}}(\mathbf{k}_2^d, \bm{\phi}_2^d)] \mathbf{Y}(\mathbf{k}_2^d,\phi_1)
\end{equation}
where $\bm{\mathcal{H}}(\mathbf{k}_2^d, \bm{\phi}_2^d)$ generally contains $\mathrm{U}_{2:d}$ quasi-periodic trigonometric functions, and $\mathbf{k}_2^d$ is termed as multi-frequency (MF) domain. Therefore, $ \mathbf{y}(\phi_1 , \bm{\phi}_2^d - \bm{\rho}_2^d\phi_1)$ can be expressed in expanded form as
\begin{equation}
	\begin{aligned}
		\mathbf{y}(\phi_1 , \bm{\phi}_2^d - \bm{\rho}_2^d\phi_1) & = [\mathbf{I}_{N} \otimes \bm{\mathcal{H}}(\mathbf{k}_2^d, \bm{\phi}_2^d - \bm{\rho}_2^d\phi_1 ]\mathbf{Y}(\mathbf{k}_2^d,\phi_1)\\
		&= [\mathbf{I}_{N} \otimes \bm{\mathcal{H}}(\mathbf{k}_2^d, \bm{\phi}_2^d)] [\mathbf{I}_{N} \otimes \bm{\mathcal{O}}(\mathbf{k}_2^d,\bm{\rho}_2^d,\phi_1)] \mathbf{Y}(\mathbf{k}_2^d, \phi_1) 
	\end{aligned}
\end{equation}
with
\begin{equation}
	\bm{\mathcal{O}}_{\phi_1} = \bm{\mathcal{O}}(\mathbf{k}_2^d,\bm{\rho}_2^d(\bm{\omega}_1^d),\phi_1) = \mathrm{diag} \left( 1, \dots, \begin{bmatrix} \cos(\bm{k}_l^\top\bm{\rho}_2^d\phi_1) & -\sin(\bm{k}_l^\top \bm{\rho}_2^d\phi_1) \\ \sin(\bm{k}_l^\top\bm{\rho}_2^d\phi_1) & +\cos(\bm{k}_l^\top \bm{\rho}_2^d\phi_1) \end{bmatrix}, \dots \right)
\end{equation}
where $\bm{k}_l$ is the $l$-th harmonic combination in $\bm{\mathcal{H}}$. 

\begin{table}[htp]
	\centering
	\caption{First-order reformulation of dynamical systems \eqref{eqtdomain}}
	\label{tabyg}
	\begin{tabular}{cccc} 
		\toprule
		systems & state variables $\mathbf{y}$ & Size $N$ of $\mathbf{y}$ & vector field $\mathbf{g}$ \\
		\midrule	
		$\dot{\mathbf{x}} = \mathbf{f}$ & $\mathbf{x}$ & $n$ & $\mathbf{f}$ \\
		$\mathbf{B}\dot{\mathbf{x}}+\mathbf{C}\mathbf{x} = \mathbf{f}$ &  $\mathbf{x}$ & $n$ &  $\mathbf{B}^{-1}(\mathbf{f} - \mathbf{C}\mathbf{x})$ \\
		$\mathbf{A}\ddot{\mathbf{x}}+\mathbf{B}\dot{\mathbf{x}}+\mathbf{C}\mathbf{x} = \mathbf{f}$ & $[
		\mathbf{x};\,\dot{\mathbf{x}}]$ & $2n$ & $[\dot{\mathbf{x}};\,\mathbf{A}^{-1}(\mathbf{f} - \mathbf{B}\dot{\mathbf{x}} - \mathbf{C}\mathbf{x})]$ \\
		\bottomrule
	\end{tabular}
\end{table}

By enforcing continuity between adjacent trajectory segments and the first-order Poincaré map of trajectories, we propose the Fourier series expansion-based multiple-shooting method in the multi-frequency domain (FSE-SHT-MF).
\begin{equation}
	\begin{aligned}
		\mathbf{R}_{\text{MF}}(\mathbf{Y}_s, \bm{\omega}_1^d ,\mathbf{p} ) = \begin{cases}
			\mathbf{R}_{j}^{\text{mf}} = \mathbf{Y}_{e;j}(\mathbf{Y}_{s;j},\bm{\omega}_1^e,\mathbf{p}) - \mathbf{Y}_{s;j+1} = \mathbf{0} , \quad 1\le j < M \\
			\mathbf{R}_{M}^{\text{mf}}  = (\mathbf{I}_{N} \otimes \bm{\mathcal{O}}_{2\mathrm{P}_1\pi}(\bm{\omega}_1^d)) \mathbf{Y}_{e;M}(\mathbf{Y}_{s;M},\bm{\omega}_1^e,\mathbf{p}) - \mathbf{Y}_{s;1} 
		\end{cases}
	\end{aligned}
	\label{eqSHTMF}
\end{equation}
where the subscripts $s$ and $e$ denote the starting and ending positions for each of the $M$ trajectory segments, respectively; the subscript $j$ denotes the $j$-th trajectory segment; $\mathbf{Y}_{s;j}$ and $\mathbf{Y}_{e;j}$ are Fourier coefficients of $\mathbf{y}(\phi_1,\bm{\phi}_2^d)$ at $\phi_{1;j}$ and $\phi_{1;j+1}$, respectively, where $\phi_{1;j} =\frac{2(j-1)\mathrm{P}_1\pi}{M}$. Beyond extending the formulation to permit $\mathrm{P}_i>0$, \textsc{QuasiP} removes the original restriction $M=1$. Therefore, we have introduced the multiple shooting approach to enhance the numerical robustness of the method in \cite{JQ2026MSSP}. In FSE-SHT-MF, $\mathbf{Y}_{e;j}$ can be obtained from $\mathbf{Y}_{s;j}$ via a sequence of transformations:

\begin{figure}[tp]
	\centering
	\begin{subfigure}{0.99\textwidth}
		\centering
		\includegraphics[width=0.325\textwidth]{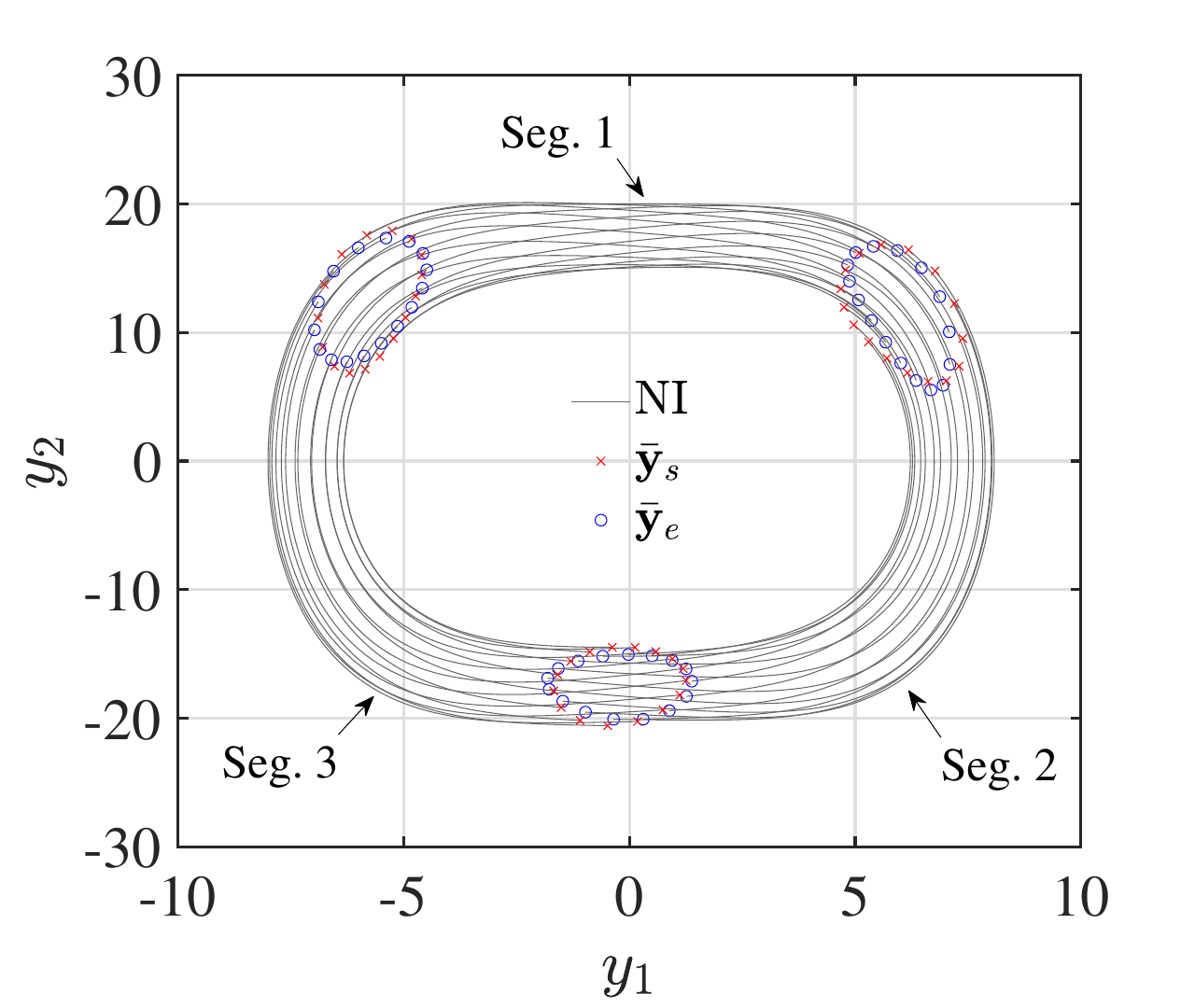}
		\caption{\small FSE-SHT}		
	\end{subfigure}
	\begin{subfigure}{0.325\textwidth}
		\centering
		\includegraphics[width=\textwidth]{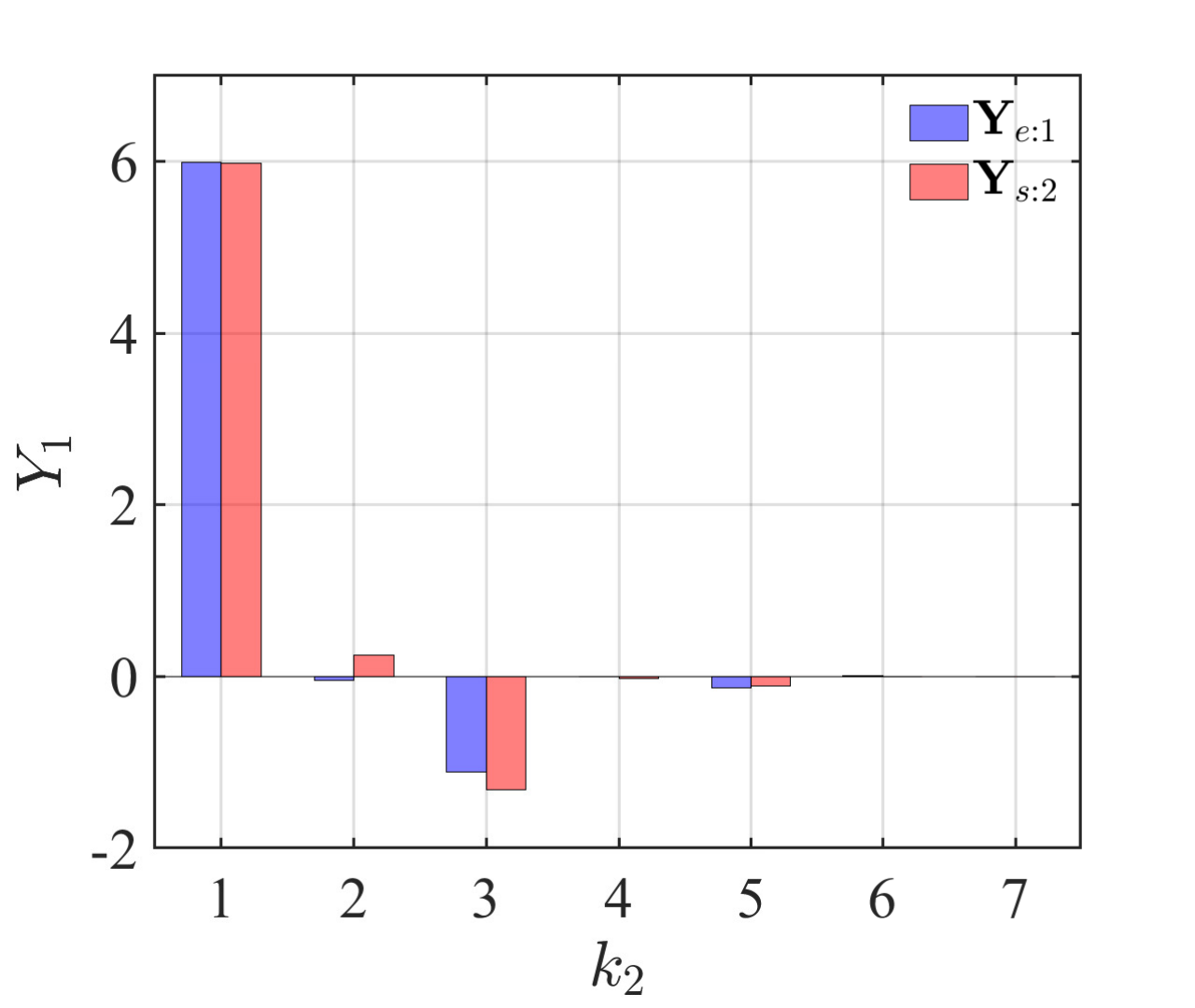}
		\caption{\small $\mathbf{R}_{1}^{\text{mf}}$}		
	\end{subfigure}
	\hfill
	\begin{subfigure}{0.325\textwidth}
		\centering
		\includegraphics[width=\textwidth]{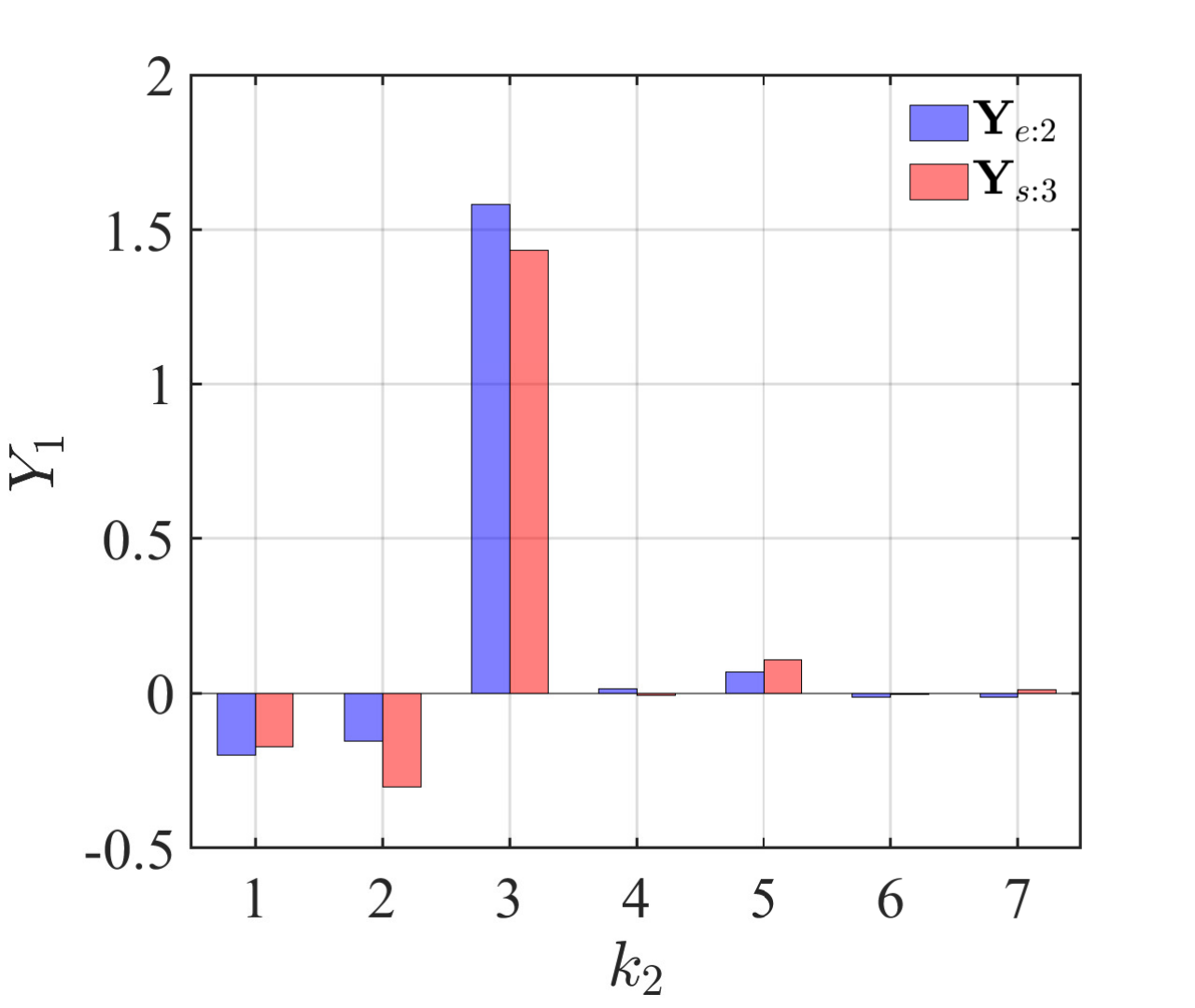}
		\caption{\small $\mathbf{R}_{2}^{\text{mf}}$}				
	\end{subfigure}
	\hfill
	\begin{subfigure}{0.325\textwidth}
		\centering
		\includegraphics[width=\textwidth]{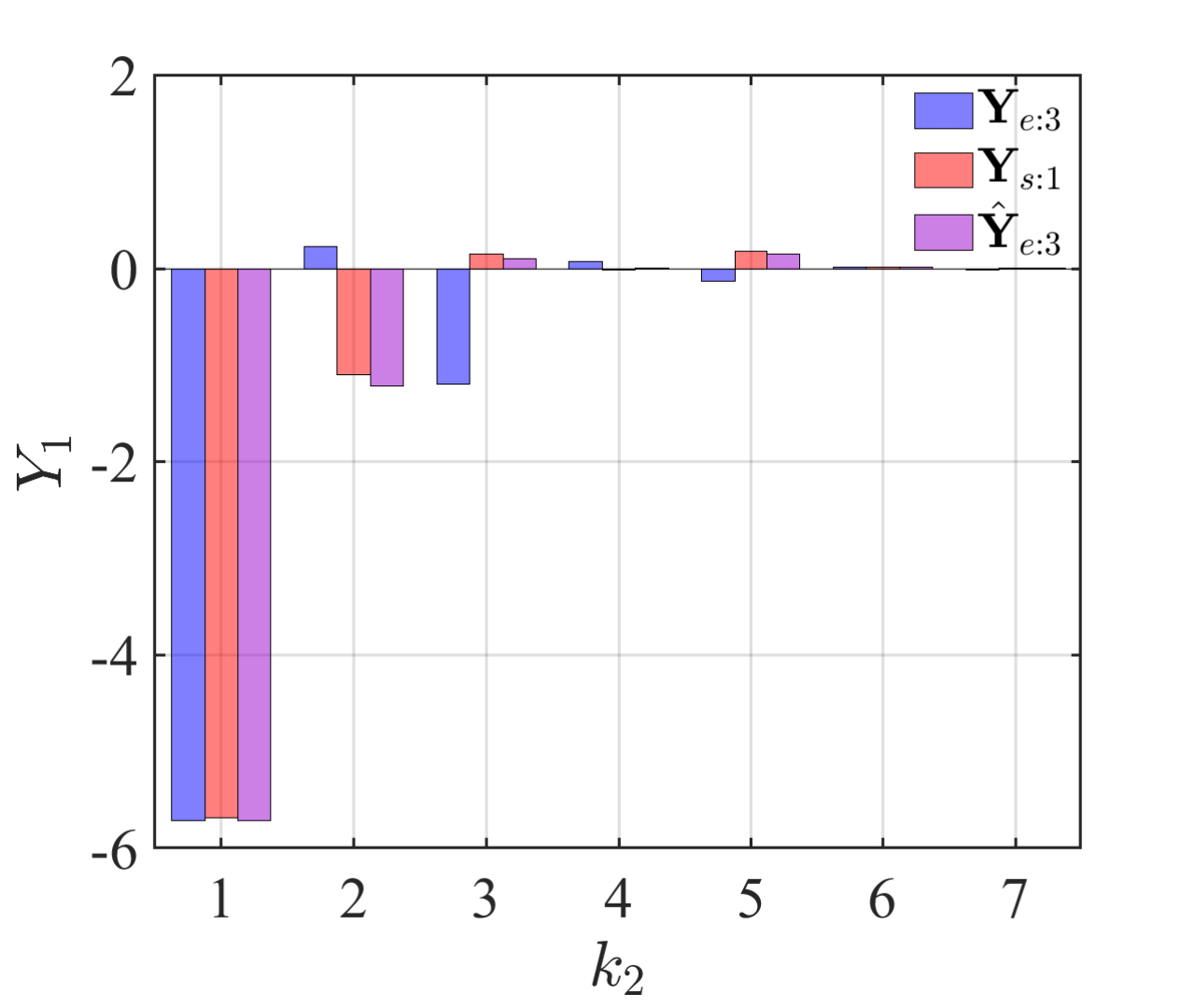}
		\caption{\small $\mathbf{R}_{3}^{\text{mf}}$}		 		
	\end{subfigure}
	\begin{subfigure}{0.325\textwidth}
		\centering
		\includegraphics[width=\textwidth]{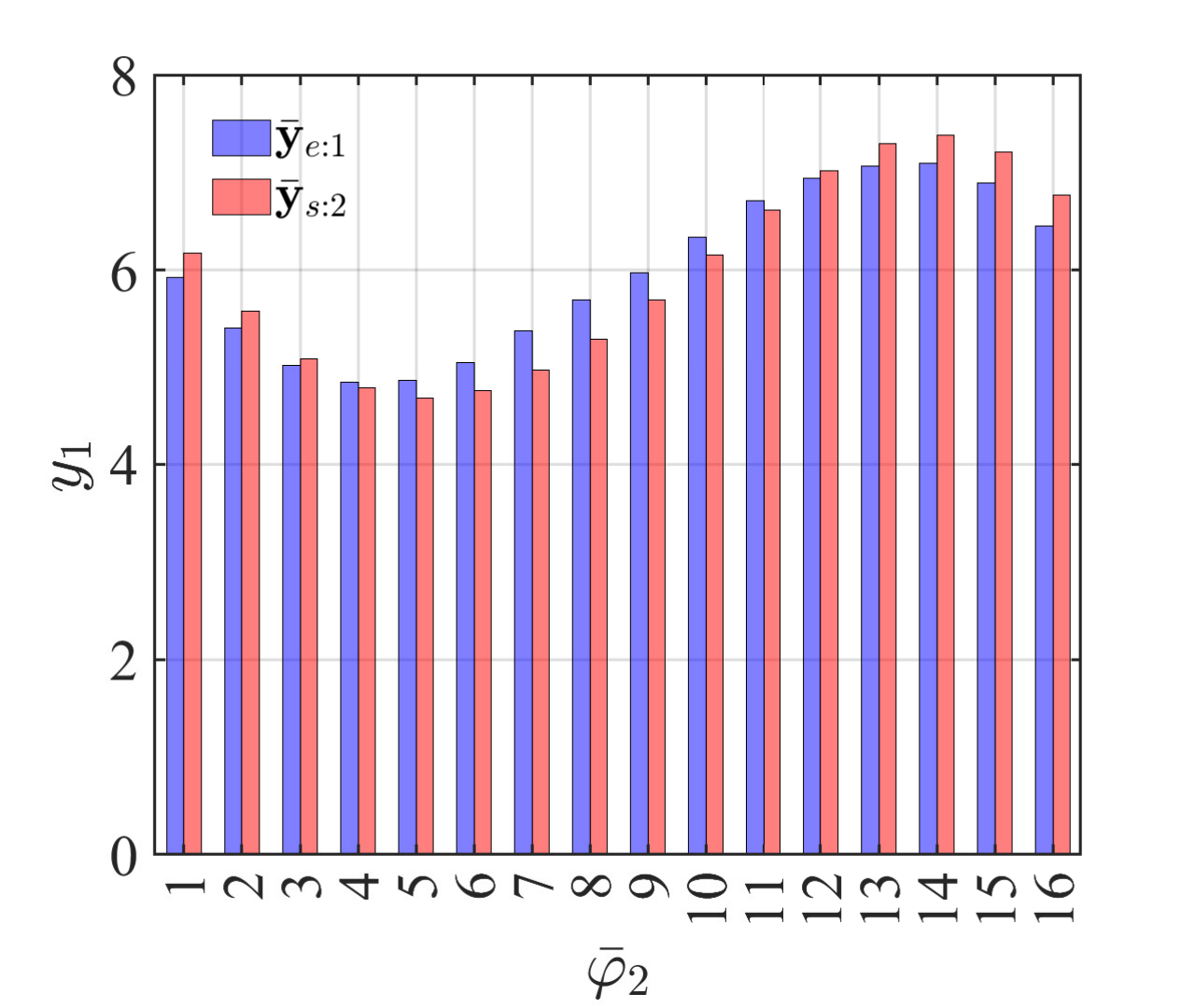}
		\caption{\small $\mathbf{R}_{1}^{\text{ht}}$}				
	\end{subfigure}
	\hfill
	\begin{subfigure}{0.325\textwidth}
		\centering
		\includegraphics[width=\textwidth]{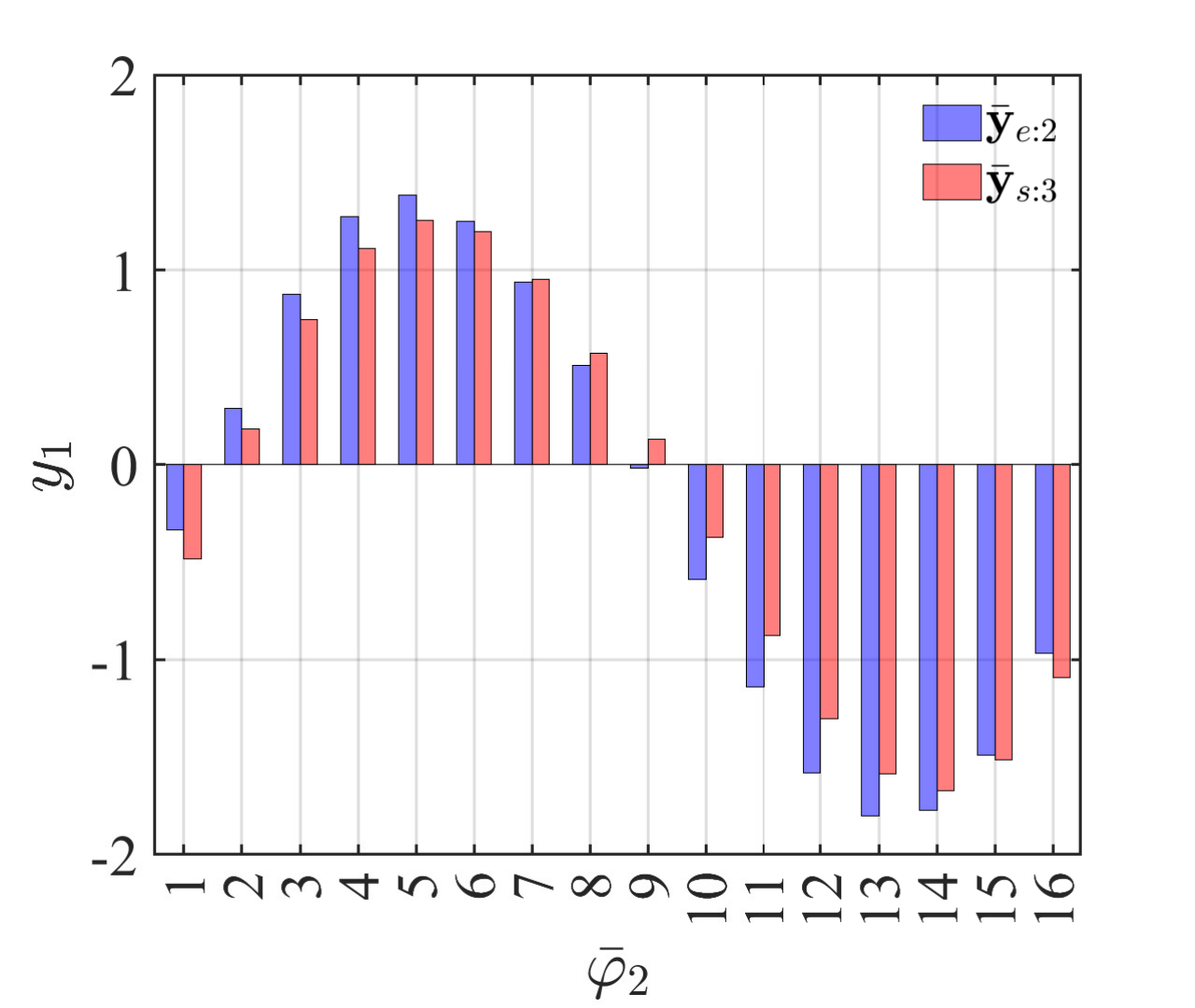}
		\caption{\small $\mathbf{R}_{2}^{\text{ht}}$}						
	\end{subfigure}
	\hfill
	\begin{subfigure}{0.325\textwidth}
		\centering
		\includegraphics[width=\textwidth]{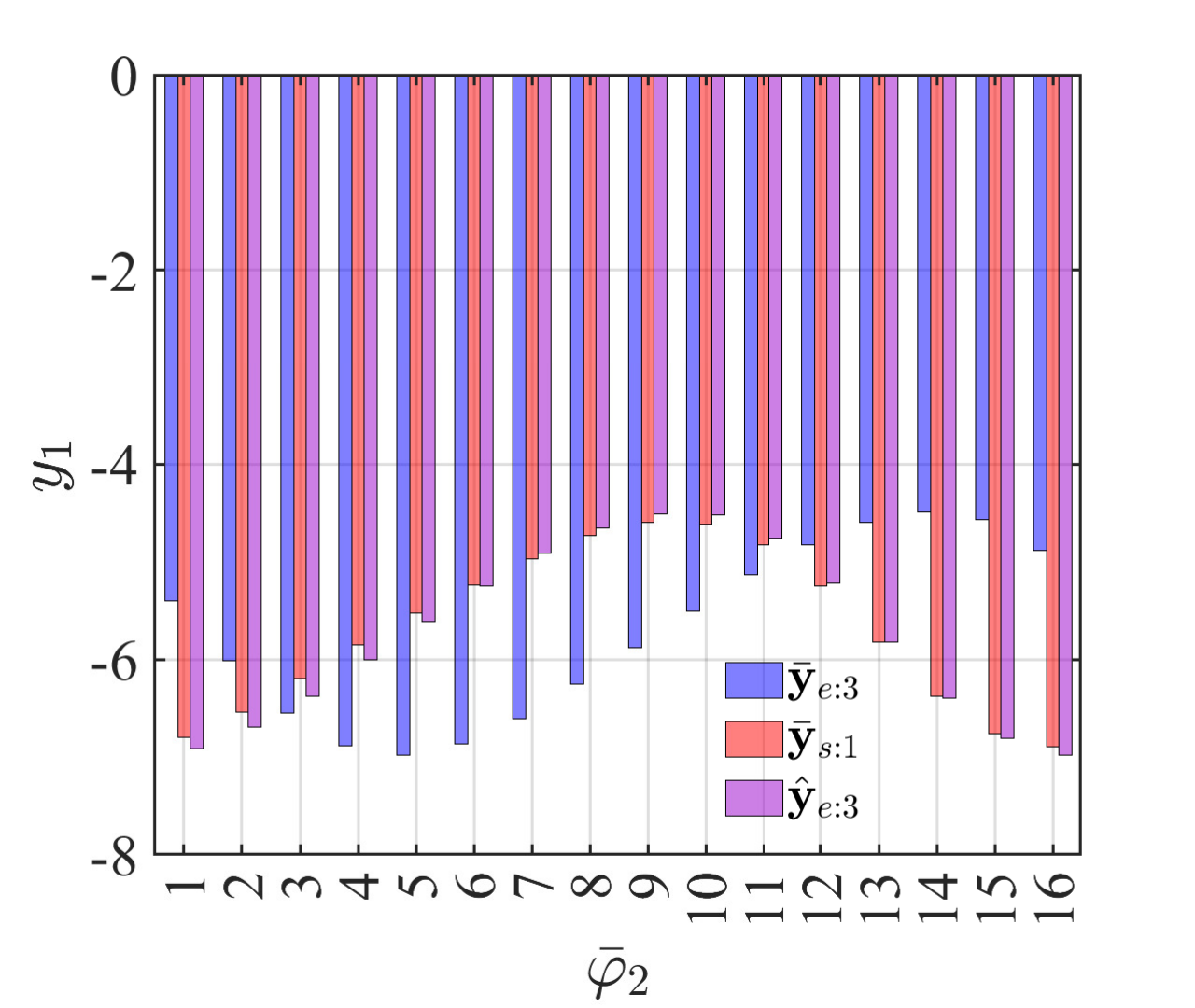}
		\caption{\small $\mathbf{R}_{3}^{\text{ht}}$}				 		
	\end{subfigure}
	\caption{\small Illustration of Fourier series expansion-based shooting method (FSE-SHT) in multi-frequency (MF) and hyper-time (HT) domains}
	\label{figSHTMF}
	% Illustration of the Fourier series expansion-based shooting method (FSE-SHT) in the multi-frequency (MF) and hyper-time (HT) domains: seven panels showing the segmented orbit in panel (a), the multi-frequency residuals of the three state components against the harmonic index k2 in panels (b) to (d), and the hyper-time residuals over the sampling nodes of phi2 in panels (e) to (g).
\end{figure}

\begin{equation}
	\mathbf{Y}_{s;j}\xrightarrow{\text{AUS}}\bar{\mathbf{y}}_{s;j}\xrightarrow{\text{NI}}\bar{\mathbf{y}}_{e;j}\xrightarrow{\text{AUS}}\mathbf{Y}_{e;j}
	\label{eqfseshemf}
\end{equation} 
where $\bar{\mathbf{y}} = \mathbf{y}(\phi_1 ,\bar{\bm{\phi}}_2^d)$ is the vector of sampled points over the $\mathbb{S}^{d-1}$ domain $\bar{\bm{\phi}}_2^d$, whose definition is analogous to that of $\bar{\bm{\tau}}_1^d$. $\bar{\mathbf{y}}_{e;j}$ can be computed by numerical integration method (NI) based on initial values $\bar{\mathbf{y}}_{s;j}$. Detailed computation of $\bar{\mathbf{y}}_{e;j}$ and its parameter sensitivity with respect to $\bar{\mathbf{y}}_{s;j}$, $\bm{\omega}_1^e$, and $\mathbf{p}$ (denoted as $\bm{\Psi}_{\mathbf{y}_{s;j}} ,\,
\bm{\Psi}_{\bm{\omega}_1^e} ,\,
\bm{\Psi}_{\mathbf{p}}$, respectively) can be found in Appendix \ref{appB}. The Newmark numerical integration procedure for the second-order system is also provided therein. It should be noted that the integration for each trajectory segment is independent, which enables parallel computation. The single-step AUS method (\textit{s}-AUS) is adopted for
\begin{equation}
	\begin{aligned}
		\bar{\mathbf{y}}_{s;j}  = \left[\mathbf{I}_{N} \otimes \bm{\Gamma}(\mathbf{k}_2^d,\bar{\bm{\phi}}_2^d)  \right] \mathbf{Y}_{s;j} ,\quad \mathbf{Y}_{e;j}  = \left[\mathbf{I}_{N} \otimes \bm{\Gamma}^{-1}(\mathbf{k}_2^d,\bar{\bm{\phi}}_2^d)  \right] \bar{\mathbf{y}}_{e;j}
	\end{aligned}
	\label{eqsAUS}	
\end{equation}
where the transformation matrices $\bm{\Gamma} \in \mathbb{R}^{\breve{\mathrm{S}}_{2:d}\times \mathrm{U}_{2:d}}$ and $\bm{\Gamma}^{-1} \in \mathbb{R}^{\mathrm{U}_{2:d} \times \breve{\mathrm{S}}_{2:d} }$ depend solely on $\mathbf{k}_2^d$ and $\bar{\bm{\phi}}_2^d$.

Furthermore, we also extend the Fourier-series-expansion-based multiple-shooting method in the hyper-time domain (FSE-SHT-HT) in \cite{Barresi2017PhD,Lujan2023PhD}
\begin{equation}
	\begin{aligned}
		\mathbf{R}_{\text{HT}}(\bar{\mathbf{y}}_s, \bm{\omega}_1^d ,\mathbf{p} ) = \begin{cases}
			\mathbf{R}_{j}^{\text{ht}} = \bar{\mathbf{y}}_{e;j}(\bar{\mathbf{y}}_{s;j},\bm{\omega}_1^e,\mathbf{p}) - \bar{\mathbf{y}}_{s;j+1} = \mathbf{0} , \quad 1\le j < M \\ \mathbf{R}_{M}^{\text{ht}} = (\mathbf{I}_{N} \otimes\bm{\Gamma} \bm{\mathcal{O}}_{2\mathrm{P}_1\pi}(\bm{\omega}_1^d)\bm{\Gamma}^{-1}) \bar{\mathbf{y}}_{e;M}(\bar{\mathbf{y}}_{s;M},\bm{\omega}_1^e,\mathbf{p}) - \bar{\mathbf{y}}_{s;1} 
		\end{cases}
	\label{eqSHTHT}		
	\end{aligned}
\end{equation}
The extended formulation also supports torus doubling ($\mathrm{P}_i>0$) and multiple shooting ($M\geq 1$).

To provide an intuitive illustration of the proposed FSE-SHT, the quasi-periodic invariant torus as well as the residual components from the MF and HT domains are visualized in Fig. \ref{figSHTMF}, where $M = 3$, $\mathrm{S}_2 = 16$, and $\mathrm{U}_2 = 7$. Fig. \ref{figSHTMF}a shows the segmented invariant trajectories computed by the numerical integration, while Fig. \ref{figSHTMF}b–d and Fig. \ref{figSHTMF}e–g compare the residual vectors $\mathbf{R}_j^\text{mf}$ and $\mathbf{R}_j^\text{ht}$ evaluated over the multi-frequency index $k_2$ and hyper-time index $\bar{\phi}_2$, respectively. 
For $j<M$, FSE-SHT requires the residual between the endpoint of Seg. $j$ and the start point of Seg. $j+1$ to vanish; for $j=M$, the residual is defined between the transformed endpoint of Seg. $M$ and the start point of Seg. 1. For brevity, these transformed coefficients are denoted as $\hat{\mathbf{Y}}_{e:M}=(\mathbf{I}_{N} \otimes \bm{\mathcal{O}}_{2\mathrm{P}_1\pi}) \mathbf{Y}_{e;M}$ and $\hat{\mathbf{y}}_{e:M}=(\mathbf{I}_{N} \otimes\bm{\Gamma} \bm{\mathcal{O}}_{2\mathrm{P}_1\pi}\bm{\Gamma}^{-1}) \bar{\mathbf{y}}_{e;M}$. 

This figure also clarifies the difference between the residual constraints for the two shooting formulations FSE-SHT-MF and FSE-SHT-HT, where the coefficients $\bm{\mathcal{C}}$ of NAEs in Eq. \eqref{eqNAEs} are defined as the Fourier coefficients $\mathbf{Y}_s$ and discrete points $\bar{\mathbf{y}}_s$. Their corresponding number $L$ takes the values $M\mathrm{U}_{2:d}$ and $M\breve{\mathrm{S}}_{2:d}$, respectively. Here, $\breve{\mathrm{S}}_i \ge \mathrm{U}_i$ is also adopted to avoid frequency aliasing arising from violations of the Nyquist sampling theorem. Accordingly, FSE-SHT-MF generally yields fewer unknowns, at the cost of relatively more complicated construction of NAEs (see Eq. \eqref{eqfseshemf}). As a guideline, the former is recommended for high-dimensional systems, whereas the latter is preferred for low-dimensional ones.

 \subsubsection{Orthogonal phase conditions}\label{sec3.1.2}

For a given $d$-torus $\mathbf{x}(\bm{\theta}_1^d)$ with unknown initial phase $\hat{\bm{\theta}}_1^d$, the unknown coefficients $\bm{\mathcal{C}}$ (i.e., $\mathbf{X}^d$ in \textit{m}-VCF and $\mathbf{Y}_s$ or $\bar{\mathbf{y}}_s$ in FSE-SHT) vary accordingly. The phase conditions $PC_i(\bm{\mathcal{C}}) = 0,\, i = e+1,\dots,d$ in Eq. \eqref{eqNAEs} are introduced to anchor the ``waveform'' of the $d$-torus at $\hat{\bm{\theta}}_1^d=\mathbf{0}$, rendering the system \eqref{eqNAEs} well-posed for prescribed $\bm{\omega}_1^e$ and $\mathbf{p}$. Since existing phase conditions \cite{Peletan2014ND,Barresi2017PhD,Simon2022ND} depend heavily on the prior solution and on the quality of the predicted initial guess, a simple and robust orthogonal phase condition (OPC) was proposed in \cite{JQ2025JSV}. Rather than constructing additional equality constraints to anchor the $d$-torus, the new OPC imposes the following geometric orthogonality condition during continuation.
\begin{equation}
	OPC_i:= \begin{cases}
		 \Upsilon_i(\bm{\mathcal{C}}) \perp	\Delta\bm{\mathcal{C}} \\
		 \Upsilon_i(\bm{\mathcal{C}}) \perp	\delta\bm{\mathcal{C}}		 
	\end{cases}, \quad i = e+1,e+2,\cdots,d
	\label{eqOPC}
\end{equation}
where $\Delta\bm{\mathcal{C}},\,\delta\bm{\mathcal{C}}\in \mathbb{R}^{NL}$ are the tangent vector in the predictor and the correction increment in the corrector, respectively. $\Upsilon_i(\bm{\mathcal{C}})\in \mathbb{R}^{NL}$ is coefficient-associated vector with respect to the coefficients $\bm{\mathcal{C}}$ of the current point, which is constructed as follows:
\begin{equation}
	OPC_i = \begin{cases}
		\int_{0}^{2\mathrm{P}_1\pi}\cdots\int_{0}^{2\mathrm{P}_d\pi}  \overbracket[0.4pt]{ \frac{\partial \mathbf{X}^{0,\top}(\bm{\tau}_1^d)}{\partial \tau_i}\mathbf{X}^{0,*}(\bm{\tau}_1^d) }^{\text{Part A}}
		+ \overbracket[0.4pt]{\frac{\partial^2 \mathbf{X}^{0,\top}(\bm{\tau}_1^d)}{\partial \tau_i{}^2}\frac{\partial \mathbf{X}^{0,*}(\bm{\tau}_1^d)}{\partial \tau_i} }^{\text{Part B}}
		\text{d} \tau_d \cdots \text{d} \tau_1 \equiv 0 \\
		\sum_{j=1}^m \left[
		\int_{0}^{2\mathrm{P}_2\pi}\cdots\int_{0}^{2\mathrm{P}_d\pi}
		\left( \left.
		\frac{\partial \mathbf{y}^\top(\phi_1,\bm{\phi}_2^d)}{\partial \phi_i}
		\mathbf{y}^*(\phi_1,\bm{\phi}_2^d)
		\right|_{\phi_{1;j}}  
		\right)
		\text{d}\phi_d \cdots \text{d}\phi_2
		\right]
		\equiv 0
	\end{cases}	
\end{equation}
where the first equation is used for the \textit{m}-VCF, and Part B is omitted for first-order ODEs \eqref{eqtdomain}, and $\mathbf{X}^{0,*} \in \mathbb{R}^n$ represents the invariant torus whose corresponding coefficients are $\Delta\mathbf{X}^d$ or $\delta\mathbf{X}^d$, e.g., $\mathbf{X}^{0,*} = [\mathbf{I}_n\otimes\bm{\Phi}_1\otimes\cdots\otimes\bm{\Phi}_d]\Delta\mathbf{X}^d$ based on Eq. \eqref{eqX0Xi}; The second equation is for the FSE-SHT, in which $\mathbf{y}^*\in \mathbb{R}^N$ represents the invariant torus parameterized by Fourier coefficients ($\Delta\mathbf{Y}_s$ or $\delta\mathbf{Y}_s$) and discrete points ($\Delta\bar{\mathbf{y}}_s$ or $\delta\bar{\mathbf{y}}_s$) at segment starts, e.g., $\mathbf{y}^*$ at $\phi_{1}=\phi_{1;j}$ is equal to $[\mathbf{I}_{N} \otimes \bm{\mathcal{H}}] \Delta\mathbf{Y}_{s;j}$ or $[\mathbf{I}_{N} \otimes \bm{\mathcal{H}}\bm{\Gamma}^{-1}] \Delta\bar{\mathbf{y}}_{s;j}$. In this case, the coefficient-associated vector $\Upsilon_i$ reads 
\begin{equation}
	\Upsilon_i = \begin{cases}
		m\text{-VCF}: &\begin{cases}
			\bm{\Lambda}_{i}{}^1\mathbf{X}^d,& 1^{\text{st}}\, \text{ODEs}\\
			[\bm{\Lambda}_{i}{}^1 + \bm{\Lambda}_{i}{}^{1,\top}\bm{\Lambda}_{i}{}^2 ]\mathbf{X}^d,& 2^{\text{nd}}\, \text{ODEs}
		\end{cases}
		\\[15pt]
		\text{FSE-SHT-MF}: &\begin{cases}
			\mathbf{Y}_s^\prime, & i = 1\\
			[\mathbf{I}_{Nm} \otimes \bm{\Xi}^{1;i}]\mathbf{Y}_s, & i \neq 1
		\end{cases} 
		\\[15pt]
		\text{FSE-SHT-HT}: &\begin{cases}
			[\mathbf{I}_{Nm} \otimes \bm{\Gamma}^{-1,\top}\bm{\Gamma}^{-1}]\bar{\mathbf{y}}_s^\prime, & i = 1\\
			[\mathbf{I}_{Nm} \otimes \bm{\Gamma}^{-1,\top}\bm{\Xi}^{1;i}\bm{\Gamma}^{-1}]\bar{\mathbf{y}}_s, & i \neq 1
		\end{cases}
	\end{cases}
\end{equation}
where $\bm{\Lambda}_{i}{}^j = \mathbf{I}_{n\mathrm{U}_{1:i-1}}\otimes \bm{\Xi}_{i}{}^j \otimes \mathbf{I}_{\mathrm{U}_{i:d}}$ with $j = 1,2$; $\bar{\mathbf{y}}_s^\prime$ and $\mathbf{Y}_s^\prime$ are discrete points and Fourier coefficients of $\mathbf{y}^\prime$ at $\phi_ 1 = \phi_{1s}$, respectively; the matrix $\bm{\Xi}^{1;i}\in \mathbb{R}^{\mathrm{U}_{2:d} \times \mathrm{U}_{2:d}}$ satisfies the rule of $\partial_{\phi_{i}}\boldsymbol{\mathcal{H}} = \boldsymbol{\mathcal{H}}\bm{\Xi}^{1;i}$. These matrices likewise depend only on $k_i$ and remain invariant during continuation. Appendix \ref{appC} illustrates the practical implementation of the proposed OPC using one-parameter continuation with tangent prediction and orthogonal correction as an example.

\subsection{\textsc{Processor}}\label{sec3.2}

\subsubsection{Amplitude calculation}\label{sec3.2.1}

After determining the unknown coefficients $\bm{\mathcal{C}}$ and base frequencies $\bm{\omega}_u = \bm{\omega}_{e+1}^d$ of the quasi-periodic solution, \textsc{QuasiP} provides the corresponding amplitudes in post-processing sequentially in the order of the hyper-time, multi-frequency, and time domains.

To obtain more detailed dynamical behavior, we typically reconstruct a denser $\mathbb{S}$ domain by replacing $\mathrm{S}_i$ with $\tilde{\mathrm{S}}_i = z_i\mathrm{S}_i$, where $z_i\in\mathbb{Z}_+$. These are denoted as $\tilde{\bm{\tau}}_1^d$ and $(\tilde{\phi}_1,\tilde{\bm{\phi}}_2^d)$. For \textit{m}-VCF, the quasi-periodic solutions in the hyper-time domain can be computed by the \textit{m}-AUS methods with reference to Fig. \ref{figmAUS} 
\begin{equation}
	\mathbf{X}^d(\mathbf{k}_1^d) \to \cdots \to \left[\begin{matrix}
		\mathbf{X}^{i}(\mathbf{k}_1^i,\tilde{\bm{\tau}}_{i+1}^d)\\
		\dot{\mathbf{X}}^{i}(\mathbf{k}_1^i,\tilde{\bm{\tau}}_{i+1}^d)
	\end{matrix}\right] \xrightarrow[\bm{\Gamma}_i{}^1(k_i,\tilde{\tau}_i)]{\bm{\Gamma}_i{}^0(k_i,\tilde{\tau}_i)}
	\left[\begin{matrix}
		\mathbf{X}^{i-1}(\mathbf{k}_1^{i-1},\tilde{\bm{\tau}}_{i}^d)\\
		\dot{\mathbf{X}}^{i-1}(\mathbf{k}_1^{i-1},\tilde{\bm{\tau}}_{i}^d)
	\end{matrix}\right]
	\to \cdots \to 
	\left[\begin{matrix}
		\mathbf{X}^0(\tilde{\bm{\tau}}_1^d)\\
		\dot{\mathbf{X}}^0(\tilde{\bm{\tau}}_1^d)
	\end{matrix}\right]
\end{equation}
where transformation matrices $\bm{\Gamma}_i{}^0$ and $\bm{\Gamma}_i{}^1$ are reconstructed in denser $\mathbb{S}$ domain. For FSE-SHT, the points $\mathbf{y}(\tilde{\phi}_1,\bar{\bm{\phi}}_2^d)$ are obtained by interpolating the trajectory $\mathbf{y}(\phi_1,\bar{\bm{\phi}}_2^d)$ from numerical integration. Then, the points $\mathbf{y}(\phi_{1;j} ,\bar{\bm{\phi}}_2^d)$ on each section are further refined using \textit{s}-AUS in Eq. \eqref{eqsAUS} 
\begin{equation}
	\bar{\mathbf{y}}(\phi_{1;j} ,\bar{\bm{\phi}}_2^d)
	\xrightarrow{\bm{\Gamma}(\mathbf{k}_2^d,\bar{\bm{\phi}}_2^d)}
	\mathbf{Y}( \mathbf{k}_2^d, \phi_{1;j})
	\xrightarrow{\bm{\Gamma}^{-1}(\mathbf{k}_2^d,\tilde{\bm{\phi}}_2^d)}
	\bar{\mathbf{y}}(\phi_{1;j} ,\tilde{\bm{\phi}}_2^d)
\end{equation}
where the transformation matrix $\bm{\Gamma}^{-1}$ is reconstructed on the denser $\mathbb{S}$ domain, while $\bm{\Gamma}$ is defined on the original $\mathbb{S}$ domain. Then, $\mathbf{x}(\tilde{\bm{\tau}}_1^d)$ is extracted via $\mathbf{x}(\tilde{\bm{\tau}}_1^d) = \mathbf{X}^0(\tilde{\bm{\tau}}_1^d)$ and $\mathbf{x}(\tau_1,\tilde{\bm{\tau}}_2^d) = \bigl(\mathbf{I}_N\otimes \tilde{\bm{\Gamma}}\bm{\mathcal{O}}_{\phi_1}\tilde{\bm{\Gamma}}^{-1}\bigr)\bar{\mathbf{x}}(\phi_1,\tilde{\bm{\phi}}_2^d)$, and the amplitudes of the quasi-periodic solution in the multi-frequency domain are computed using the $d$-dimensional fast Fourier transform ($\text{FFT}^d$)
\begin{equation}
	\mathbf{x}(\tilde{\bm{\tau}}_1^d) \xrightarrow{\text{FFT}^d} \mathbf{X}_c(\tilde{\mathbf{k}}_1^d)  \xrightarrow{\text{Filter}} \mathbf{X}_c(\tilde{\mathbf{k}}) 
	\label{eqampmf}
\end{equation}
where $\mathbf{X}_c \in \mathbb{C}^n$ is the vector of complex Fourier coefficients, $\tilde{\mathbf{k}}$ represents the retained harmonics with large magnitudes. Therefore, the quasi-periodic solution $\mathbf{x}(t)$ and its derivatives $\dot{\mathbf{x}}(t)$ are approximated in the time domain by the expansion
\begin{equation}
	\begin{aligned}
		\mathbf{x}(t) & = \sum{} \mathbf{X}_c(\tilde{\mathbf{k}}) \mathrm{e}^{\mathrm{i}\tilde{\mathbf{k}}^\top\bm{\omega}_1^dt} \\
		\dot{\mathbf{x}}(t) & = \sum{} \mathrm{i}\tilde{\mathbf{k}}^\top\bm{\omega}_1^d\mathbf{X}_c(\tilde{\mathbf{k}}) \mathrm{e}^{\mathrm{i}\tilde{\mathbf{k}}^\top\bm{\omega}_1^dt}
	\end{aligned}
\end{equation}

\subsubsection{Stability analysis}\label{sec3.2.2}

This subsection focuses on the Lyapunov stability of stationary solutions $\mathbf{y}_s$ of the ODEs $\dot{\mathbf{y}}(t) = \mathbf{g}(\mathbf{y},\bm{\omega}_1^e,t)$. By introducing the small perturbation $\delta\mathbf{y}(t)$, the long-term dynamical behavior of the perturbed system
\begin{equation}
	\Delta \dot{\mathbf{y}}(t) = \mathbf{J}(t) \delta\mathbf{y}(t),\quad \mathbf{J}(t) = \frac{\partial \mathbf{g}}{\partial \mathbf{y}}
\end{equation}
is exploited to analyze the disturbance rejection capability (i.e., stability) of the corresponding solution. The state transition matrix $\bm{\Psi}(t,t_s)$ governs the temporal evolution of the perturbation
\begin{equation}
	\delta\mathbf{y}(t) = \bm{\Psi}(t,t_s)\delta\mathbf{y}(t_s)
\end{equation}

\begin{figure}[htb] 
	\centering 
	\preservePDFgroup
	\includegraphics[width=0.54\textwidth]{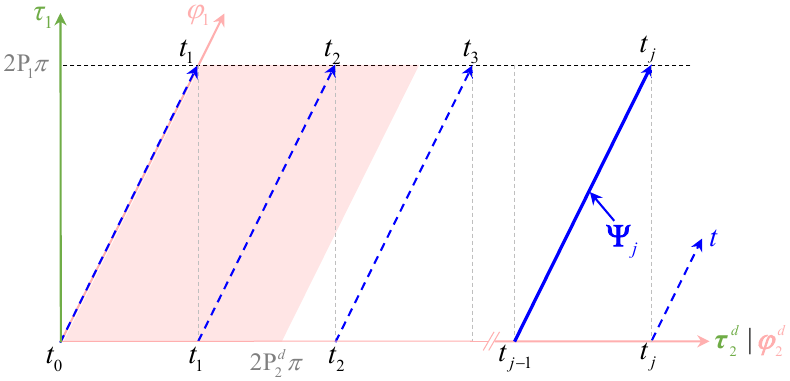} 
	\caption{\small The quasi-periodicity of state transition matrix $\bm{\Psi}_j = \bm{\Psi}(t_{j},t_{j-1})$ in terms of Lyapunov exponents.} 
	\label{figLya}
	% Schematic illustrating the quasi-periodicity of the state transition matrix used in the Lyapunov exponent computation.
\end{figure}

For equilibrium points and periodic solutions, eigenvalue analysis of the Jacobian $\mathbf{J}$ and of the monodromy matrix  $\bm{\mathcal{M}} = \bm{\Psi}(\mathrm{P}_1T_1,0)$ with $T_1={2\pi}/{\omega_1}$ is employed to assess their stability and bifurcation characteristics. However, since quasi-periodic solutions never repeat in the time domain, the first-order Lyapunov exponents need to be computed approximately using discrete Gram--Schmidt orthonormalization for stability assessment
\begin{equation}
	\sigma_k = \lim_{N_{Ly} \to \infty} \frac{1}{N_{Ly} \delta t} \sum{}_{j=1}^{N_{Ly}} \ln \|\mathbf{e}_k (t_j)\|_2
	= \lim_{N_{Ly} \to \infty} \frac{1}{N_{Ly}} \sum{}_{j=1}^{N_{Ly}} \sigma_k{}^{(j)}
	\label{eqLY}
\end{equation}
where $\mathbf{e}_k(t_j)$ is the $k$-th column of the perturbation matrix $\hat{\mathbf{E}}_j$ at $t_j=j\delta t$
\begin{equation}
	\tilde{\mathbf{E}}_j(t_j) = \bm{\Psi}_j(t_j,t_{j-1})\mathbf{E}_{j-1}(t_{j-1}) , \quad \mathbf{E}_0 = \mathbf{I}_N
\end{equation}
where $\hat{\mathbf{E}}_j$ is the orthogonalized $\tilde{\mathbf{E}}_j$, and normalization yields $\mathbf{E}_j$. As shown in Fig. \ref{figLya}, the state transition matrix $\bm{\Psi}_j$ can be interpolated from the state transition matrix $\bm{\Psi}(\bm{\phi}_2^d) := \bm{\Psi}((2\mathrm{P}_1\pi,\bm{\phi}_2^d),(0,\bm{\phi}_2^d))$ for $\delta t= \mathrm{P}_1T_1$. Owing to the underlying quasi-periodic solution, $\bm{\Psi}(\bm{\phi}_2^d)$ is also quasi-periodic in $\bm{\phi}_2^d$ \cite{Robert2024ND}. Once the transition matrix of each trajectory in the $\mathbb{S}^{d-1}$ domain $\bar{\bm{\phi}}_2^d$, denoted by $\bar{\bm{\Psi}}$, is obtained, the quasi-periodic function $\bm{\Psi}(\bm{\phi}_2^d)$ is fitted in a similar manner to Eq. \eqref{eqampmf}. By uniformly partitioning the interval $\phi_1=[0,2\mathrm{P}_1\pi)$ into $\mathrm{P}_1\mathrm{L}_1$ subintervals, $\bar{\bm{\Psi}}$ can be evaluated by the matrix exponential approximation \cite{Peletan2013ND}
\begin{equation}
	\bar{\bm{\Psi}} = \bm{\Psi}^{\mathrm{P}_1\mathrm{L}_1}\bm{\Psi}^{\mathrm{P}_1\mathrm{L}_1-1}\cdots\bm{\Psi}^{1}, \quad \bm{\Psi}^{l} = \mathrm{e}^{\frac{(\mathbf{J}(\phi_{1,l})+\mathbf{J}(\phi_{1,l-1}))T_1}{2\mathrm{L}_1}}
	\label{eqmatrixexpon}
\end{equation}    
where $\phi_{1,l}=2l\pi/\mathrm{L}_1$. Moreover, for FSE-SHT, each $\bar{\bm{\Psi}}$ can be assembled as a by-product of the numerical integration from the parameter sensitivities $\bm{\Psi}_{\mathbf{y}_{s;j}}$ in Appendix \ref{appB}, i.e.
\begin{equation}
	\bar{\bm{\Psi}} = \bm{\Psi}_{\mathbf{y}_{s;M}}\bm{\Psi}_{\mathbf{y}_{s;m-1}}\cdots\bm{\Psi}_{\mathbf{y}_{s;1}}
\end{equation}

\subsection{\textsc{Starter}}\label{sec3.3}

For the continuation problem of Eq. \eqref{eqNAEs} with a given $\bm{\omega}_1^e$ and $\mathbf{p}$, the prediction of unknown coefficients $\bm{\mathcal{C}}$ and unknown base frequencies $\bm{\omega}_{e+1}^d$ is essential to carry out the continuation. This essentially corresponds to predicting the $d$-tori $\mathbf{x}(\bm{\theta}_1^d)$, which are typically expanded as Fourier series
\begin{equation}
	\mathbf{x}(\bm{\theta}_1^d) = \sum{}_{\tilde{\mathbf{k}}} \mathbf{X}_c(\tilde{\mathbf{k}}) \mathrm{e}^{\mathrm{i}\tilde{\mathbf{k}}^\top\bm{\theta}_1^d}
\end{equation}

\textsc{QuasiP} includes several core functions as follows
\begin{enumerate}
	\item \texttt{ode\_isol2QuasiP}: continuation of tori from an initial solution guess. 
	\begin{enumerate}
		\item The Fourier coefficients $\mathbf{X}_c(\tilde{\mathbf{k}})$ and their harmonics $\tilde{\mathbf{k}}$ in the multi-frequency domain, obtained by \textsc{Processor}, naturally approximate $d$-tori
		\item The spectrum $\mathbf{X}_c(f)$ from numerical integration can be transformed for tori approximation, where $f$ stands for the combination frequency decomposed as $\tilde{\mathbf{k}}^\top \bm{\omega}_1^d$.  
    \end{enumerate}
	
	\item \texttt{ode\_QuasiP2QuasiP}: continuation of tori from a saved torus solution.
	
	\item \texttt{ode\_BP2QuasiP}: continuation of tori along a secondary branch passing through a branch point.
	
	\item \texttt{ode\_TR2QuasiP}: continuation of tori from periodic orbit at a Neimark--Sacker (torus) bifurcation.
	
	This case corresponds to a Neimark-Sacker/Torus bifurcation of periodic solution, from which quasi-periodic solution emerges. The eigenvalue $\psi = \text{e}^{\text{i}\alpha}$ and its eigenvector $\bm{\nu}(\theta_1)$ of the monodromy matrix $\bm{\mathcal{M}}_{\theta_1} = \bm{\Psi}(\theta_1+2\mathrm{P}_1\pi,\theta_1)$, $\theta_1\in[0,2\mathrm{P}_1\pi)$ are used to predict the quasi-periodic solution with two base frequencies $\bm{\omega}=[\omega_1,\alpha/T_1]^\top$ \cite{Olikara2010AAS}
	\begin{equation}
		\mathbf{x}(\theta_1,\theta_2) \approx \mathbf{x}_s(\theta_1) + \varepsilon \big[\Re\{\bm{\nu}(\theta_1)\}\cos(\theta_2) - \Im\{\bm{\nu}(\theta_1)\}\sin(\theta_2)\big]
		\label{eqTRQP}
	\end{equation}
	where the eigenvector $\bm{\nu}(\theta_1)$ is governed by
	\begin{equation}
		\bm{\nu}(\theta_1) = \text{e}^{-\text{i}\alpha\frac{\theta_1}{2\mathrm{P}_1\pi}} \bm{\Psi}_{0} \bm{\nu}(0)
	\end{equation}
	From Eq. \eqref{eqampmf}, the Fourier coefficients $\mathbf{X}_c(\tilde{\mathbf{k}})$ associated with $\mathbf{x}(\theta_1,\theta_2)$ can be computed.
\end{enumerate}

\section{Code organization}\label{sec4}

Fig. \ref{figQuasiP} shows the overall structure of the \textsc{QuasiP} toolbox, whose key module \textsc{Continuer} is implemented on the platform of Continuation Core and Toolboxes (COCO). The toolbox begins by defining the system and dynamical problem in \textsc{System}, which requires users to declare the following components: 
\begin{figure}[htp] 
	\centering 
	\preservePDFgroup
	\includegraphics[width=0.60\textwidth]{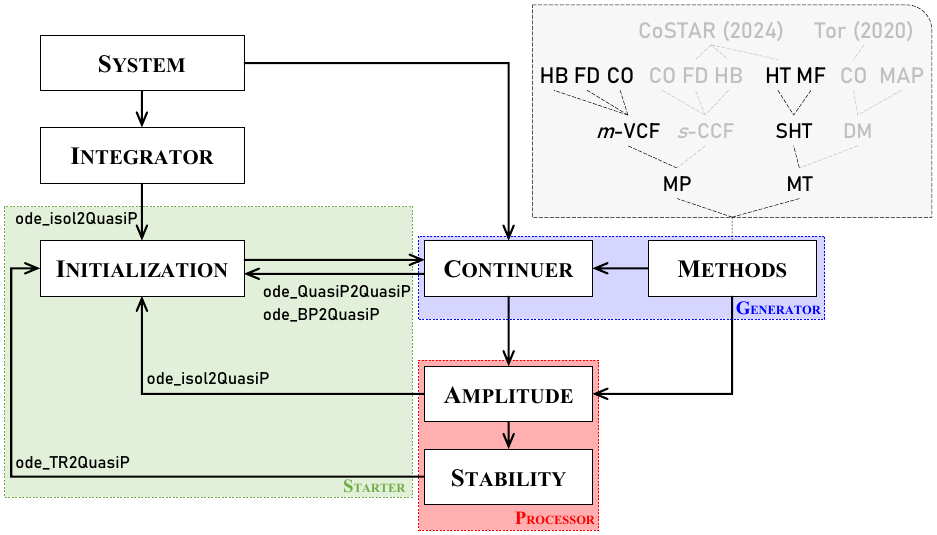} 
	\caption{\small Overall structure of the \textsc{QuasiP} toolbox.} 
	\label{figQuasiP}
	% Diagram of the overall structure of the QuasiP toolbox showing the System, Methods, Amplitude, Stability, Integrator, Continuer and Initialization modules built on the COCO platform.
\end{figure}
\begin{itemize}
	\footnotesize
	\renewcommand{\labelitemi}{---}
	\setlength{\itemsep}{0pt}  
	\setlength{\parskip}{0pt}   
	\item \makebox[5em][l]{\texttt{f}:}     Function handle to $\mathbf{f}$.
	\item \makebox[5em][l]{\texttt{fx}:}    Function handle to Jacobian of $\mathbf{f}$ w.r.t. $\mathbf{x}$ and $\dot{\mathbf{x}}$.	
	\item \makebox[5em][l]{\texttt{fp}:}    Optional function handle to Jacobian of $\mathbf{f}$ w.r.t. $\mathbf{p}$.
	\item \makebox[5em][l]{\texttt{l}:}     Optional function handle to linear part $\mathbf{l}$ and its Jacobian w.r.t. $\mathbf{p}$.	
	\item \makebox[5em][l]{\texttt{fth}:}   Optional function handle to Jacobian of $\mathbf{f}$ w.r.t. $\bm{\theta}_1^e$.
	\item \makebox[5em][l]{\texttt{pnames}:} Optional string label or cell array of string labels for continuation parameters
	\item \makebox[5em][l]{\texttt{ode\_opts}:}  Structure containing the following fields:
	\begin{itemize}
		\renewcommand{\labelitemi}{--}
		\setlength{\itemsep}{0pt}
		\setlength{\parskip}{0pt}
		\item \makebox[5em][l]{\texttt{n}:} Dimension of $\mathbf{x}$.
		\item \makebox[5em][l]{\texttt{d}:} Number of base frequencies of quasi-periodic solutions.
		\item \makebox[5em][l]{\texttt{e}:} Number of base frequencies of excitation.
		\item \makebox[5em][l]{\texttt{isfwithu}:} Logical flag indicating whether $\mathbf{f}$ depends on $\dot{\mathbf{x}}$.
	\end{itemize}
\end{itemize}
Based on the above information, the function \texttt{QuasiP\_pnames\_update} further defines the potential continuation parameters, such as \texttt{kOMnames}: $\bm{\omega}_1^e$ and \texttt{uOMnames}: $\bm{\omega}_{e+1}^d$.

The toolbox then defines modules \textsc{Amplitude} and \textsc{Stability} by the structures \texttt{amp\_opts} and \texttt{sta\_opts}, which support user-defined relevant parameters

\begingroup
\scriptsize
\begin{verbatim}
	amp_opts = struct('isamp',true,'isuamp',false,'outdof',[1,3],'Nperiod',Np,'Nsampling',Ns,'t0_per',N0,'Omt',i);
	sta_opts = struct('issta',true,'S',2^5,'L1',2^8,'N_Ly',500,'Omt',i);
\end{verbatim}
\endgroup
where the flag \texttt{isamp} controls the activation of function \texttt{PostP\_amp}, \texttt{isuamp} determines whether $\dot{\mathbf{x}}$ is computed, vector \texttt{outdof} denotes the selected components of $\mathbf{x}$. The setting \texttt{('Nperiod',Np, 'Nsampling',Ns, 't0\_per',N0, 'Omt',i)} specifies the discrete time points in the time domain, i.e., $ t = N_0T_i:T_i/N_s:(N_p+N_0)T_i$. In \texttt{sta\_opts}, the flag \texttt{issta} controls the activation of function \texttt{PostP\_sta}. \texttt{S} is used to construct the $\mathbb{S}^{d-1}$ domain $\bar{\bm{\phi}}_2^d$, \texttt{L1} denotes the parameter $\mathrm{L}_1$ in Eq. \eqref{eqmatrixexpon} used to compute the state transition matrix $\bar{\bm{\Psi}}$, \texttt{N\_Ly} corresponds to $N_{Ly}$ in Eq. \eqref{eqLY}, which specifies the number of iterations for discrete Gram–Schmidt orthonormalization. Notably, $\delta t$ in Eq. \eqref{eqLY} for stability analysis can take any $\mathrm{P}_iT_i$ with $i= 1,2,\cdots,d$. We thus introduce a new $\mathbb{S}^{d-1}$ domain $\bar{\bm{\phi}}_2^d := [\bar{\phi}_{i+1},\cdots,\bar{\phi}_d,\bar{\phi}_1,\cdots,\bar{\phi}_{i-1}]$ associated with the reordered base frequencies $\bm{\omega}_1^d = [\omega_i,\cdots,\omega_d,\omega_1,\cdots,\omega_{i-1}]$, which allows the procedure in Sec. \ref{sec3.2.2} to be reused. The \texttt{Omt} in \texttt{sta\_opts} selects the $i$-th base frequency and determines the direction of time integration; if supplied as a vector, Lyapunov exponents are computed separately for each index $i$ contained in this vector.

More importantly, the structure \texttt{PHI\_INITIAL} in module \textsc{Methods} enables users to configure the target numerical methods. As shown in Fig. \ref{figQuasiP}, the toolbox currently incorporates the numerical methods highlighted in black, namely \textit{m}-VCF and FSE-SHT. To facilitate understanding, illustrative examples with $d=3$ for \texttt{PHI\_INITIAL} are given below.

\begingroup
\footnotesize
\begin{verbatim}
	PHI_INITIAL = struct('param',      'MP', ...
	                     'method',     'mVCF', ...
	                     'type',       { {'HB','FD','CO'} }, ...
	                     'OmOd',       [2,1,3], ...
	                     'k',          { {5,-2:1:1,4} }, ...
	                     'P',          { {1,2,4} }, ...
	                     'S',          { {2^5,2^5,2^5} }, ...
	                     'S_wave',     { {2^6,2^6,2^6} }, ...
	                     'isvar',      true );	                     
	PHI_INITIAL = struct('param',      'MT', ...
	                     'method',     'SHT', ...
	                     'type',       'MF', ...
	                     'ODEsolver',  @ode45, ...
	                     'Omt',        2,...
	                     'M',          4, ...
	                     'L1',         2^8, ...
	                     'k',          { {5,5,5} }, ...
	                     'P',          { {1,4,2} }, ...
	                     'S',          { {2^4,2^4,2^4} }, ...
	                     'S_wave',     { {2^6,2^6,2^6} }, ...
	                     'isvar',      false );
\end{verbatim}
\endgroup
These two structures are applied in the \textit{m}-VCF and FSE-SHT methods, respectively. They share a common core of fields, in which \texttt{param} declares the type of hyper-time parametrization adopted, \texttt{method} specifies the numerical method, \texttt{type} identifies the particular type of that method, \texttt{k} defines parameters associated with $k_i$ in $\mathbb{U}$ domain, \texttt{P} records the period-multiplication number $\mathrm{P}_i$, \texttt{S} and \texttt{S\_wave} records the numbers $\mathrm{S}_i$ and $\tilde{\mathrm{S}}_i$ in the $\mathbb{S}$ domain and its denser counterpart, which are often set to powers of $2$ to facilitate the use of FFT, and flag \texttt{isvar} determines whether the Jacobian matrix for the NAEs is supplied by \textsc{QuasiP} or obtained via numerical differentiation in COCO.

Specifically, for the former, \texttt{param} and \texttt{method} are set to \texttt{'MP'} and \texttt{'mVCF'}, denoting the multi-period hyper-time parametrization and the \textit{m}-VCF method, respectively. \texttt{type} is specified entry by entry according to the periodic approach adopted for each base frequency, so that any base frequency independently uses \texttt{'HB'}, \texttt{'FD'} or \texttt{'CO'}, which denote harmonic balance, finite difference and collocation, respectively. The corresponding \texttt{k} specify, respectively, the maximum harmonic order $\mathrm{H}_i$ for \texttt{HB}, the position of neighboring points $w_i$ for \texttt{FD} (e.g., \{0,1\} for 1st order Forward, \{-2,-1,0,1,2\} for 4th order central, and \{-2,-1,0,1\} for 3rd order upwind), and the degree $m_i$ of Lagrange basis polynomials for \texttt{CO} ($\mathrm{S}_i$ must be a multiple of $m_i$), as detailed in Appendix \ref{appA}. In the FSE-SHT case, \texttt{param} and \texttt{method} are set to \texttt{'MT'} and \texttt{'SHT'}, denoting the multi-trajectory hyper-time parametrization and the FSE-SHT method, respectively. Here \texttt{type} takes either \texttt{'MF'} or \texttt{'HT'}, indicating that the shooting is performed in multi-frequency or hyper-time domain, respectively. The corresponding \texttt{k} specify the maximum harmonic order $\mathrm{H}_i$. \texttt{M} denotes the number of trajectory segments $M$ in Eqs. \eqref{eqSHTMF} and \eqref{eqSHTHT}. \texttt{ODEsolver} specifies the integrator used to compute the trajectories; it accepts the built-in MATLAB ODE integrators, such as \texttt{ode45} and \texttt{ode15s}, as well as second-order integrators such as Newmark. For the second-order integrators, an integration step must be prescribed as $\delta\phi_1 = 2\pi/\mathrm{L}_1$, where $\mathrm{L}_1$ is given by \texttt{L1}.

Two fields deserve particular attention, namely \texttt{OmOd} and \texttt{Omt}, because they fix the order in which the base frequencies are traversed, and \textsc{QuasiP} enforces this order in the actual computation. Their names follow the convention that the suffix \texttt{Od} abbreviates ordering and the suffix \texttt{t} denotes time integration: \texttt{OmOd} specifies the ordering of the base frequencies, whereas \texttt{Omt} selects the base frequency along which the time integration is advanced. In the \textit{m}-VCF case, \texttt{OmOd} accepts an arbitrary permutation of the base frequencies, so that with \texttt{('OmOd',[2,1,3])} the reordered $\bm{\omega}_1^3$ becomes $[\omega_2,\omega_1,\omega_3]^\top$ and $\mathbf{X}^0(\bm{\tau}_1^3)$ is accordingly discretized in the sequence $\tau_2$, $\tau_1$, and $\tau_3$. In the FSE-SHT case, \texttt{Omt} selects a single index together with the associated cyclic shift of the ordering, so that \texttt{('Omt',2)} gives $[\omega_2,\omega_3,\omega_1]^\top$, with the first hyper-time variable set as $\phi_1 := \phi_2$ and the remaining variables collected as $\bm{\phi}_2^3 := [\phi_3,\phi_1]^\top$. We emphasize that the ordering extends the applicability of the numerical methods proposed in Sec. \ref{sec3.1}, and different orderings of the base frequencies provide additional flexibility in the continuation.

The \textsc{Initialization} is another key component that computes initial guesses for $\bm{\mathcal{C}}$ and $\bm{\omega}_{e+1}^d$ from prescribed $\bm{\omega}_{1}^e$ and $\mathbf{p}$. The \textsc{Integrator}, \textsc{Continuer}, \textsc{Amplitude} and \textsc{Stability} modules can all supply initial guesses to \textsc{Initialization}, each employing their own \textsc{Starter} function as illustrated in Fig. \ref{figQuasiP}. Of particular importance is the structure \texttt{Xk\_MF}, which stores the required harmonic orders \texttt{k\_wave} and their amplitudes \texttt{Xc} at the starting point of the continuation in multi-frequency domain (see $\tilde{\mathbf{k}}$ and $\mathbf{X}_c$ in Sec. \ref{sec3.3}).

Eventually, the continuation problem \eqref{eqNAEs} is constructed using the function \texttt{ode\_\hspace{0pt}construct\_\hspace{0pt}QuasiP}, which contains four core subroutines: \texttt{QuasiP}, \texttt{QuasiP\_\hspace{0pt}PC}, \texttt{QuasiP\_\hspace{0pt}d1\_\hspace{0pt}test}, and \texttt{PostP\_\hspace{0pt}Amp\_\hspace{0pt}Sta\_\hspace{0pt}bddat}. The function \texttt{QuasiP} evaluates the residual of quasi-periodic algebraic equations together with its Jacobian matrix. \texttt{QuasiP\_\hspace{0pt}PC} imposes phase conditions to fix the initial phase of torus and render the system well-posed. \texttt{QuasiP\_\hspace{0pt}d1\_\hspace{0pt}test} is responsible for Floquet stability analysis for periodic orbits ($d=1$). \texttt{PostP\_\hspace{0pt}Amp\_\hspace{0pt}Sta\_\hspace{0pt}bddat} serves as a postprocessing slot to export amplitude and stability results to the \texttt{bddate}. In addition, prior to the formal continuation, \texttt{QuasiP\_\hspace{0pt}print\_\hspace{0pt}equation\_\hspace{0pt}table} prints a summary table of the governing system and the selected numerical scheme, e.g.,

\begingroup
\scriptsize
\begin{verbatim}
	============================================================================================
	>>>>>>>>>>>>>>>>>>>>>>>>>>>>>>>>>>>>>> dx = f(x,th1) <<<<<<<<<<<<<<<<<<<<<<<<<<<<<<<<<<<<<<<
	============================================================================================
	d    e    pnames    kOMs     uoms     PHI                      P         N    L      P*S     
	2    1              k_OM1    u_om2    MP_mVCF_HB+HB_Od(1,2)    1+1       4    225    256+256
	============================================================================================
	=========================================================================================================
	>>>>>>>>>>>>>>>>>>>>>>>>>>>>>>> A*ddx + B(p)*dx + C*x = f(x,dx,p,th1,th2) <<<<<<<<<<<<<<<<<<<<<<<<<<<<<<<
	=========================================================================================================
	d    e    pnames        kOMs           uoms    PHI                            P         N    L     P*S    
	2    2    zeta+gamma    k_OM1+k_OM2            MT_SHT_HT_Newmark_t(2)_M(2)    1+1       2    64    32+256
	=========================================================================================================
\end{verbatim}
\endgroup
The parameters of the selected numerical scheme are then printed in the order
\texttt{d}, \texttt{e}, \texttt{pnames}, \texttt{kOMs}, \texttt{uoms}, \texttt{PHI},
\texttt{P}, \texttt{N}, \texttt{L} and \texttt{P*S}:
\begin{itemize}
	\footnotesize
	\renewcommand{\labelitemi}{---}
	\setlength{\itemsep}{0pt}
	\setlength{\parskip}{0pt}
	\item \makebox[5em][l]{\texttt{d}:}       Number of base frequencies of the response.
	\item \makebox[5em][l]{\texttt{e}:}       Number of base frequencies of the excitation.
	\item \makebox[5em][l]{\texttt{pnames}:}  Labels of the system parameters $\mathbf{p}$.
	\item \makebox[5em][l]{\texttt{kOMs}:}    Labels of the known base frequencies $\bm{\omega}_1^e$, written elementwise as \texttt{k\_OM}$i,\,i= 1,2,\cdots,e$.
	\item \makebox[5em][l]{\texttt{uoms}:}    Labels of the unknown base frequencies $\bm{\omega}_{e+1}^d$, written elementwise as \texttt{u\_om}$i,\,i= e+1,e+2,\cdots,d$; 
		\item \makebox[5em][l]{\texttt{PHI}:}     Numerical scheme, encoded as
	\begin{itemize}
		\renewcommand{\labelitemi}{--}
		\setlength{\itemsep}{0pt}
		\setlength{\parskip}{0pt}
		\item \makebox[5em][l]{\textit{m}-VCF:} \texttt{param\_method\_type\_Od(OmOd)}.
		For instance, \texttt{MP\_mVCF\_HB+HB\_Od(1,2)} denotes
		multi-periodic parametrization equations (\texttt{MP}) solved by \textit{m}-VCF (\texttt{mVCF}),
		with harmonic balance adopted along both of the $d=2$ directions
		(\texttt{HB+HB}), the two entries being joined by a plus sign, and with the
		base frequencies ordered as $(1,2)$.
		\item \makebox[5em][l]{FSE-SHT:} \texttt{param\_method\_type\_ODEsolver\_t(Omt)\_M(M)}.
		For instance, \texttt{MT\_SHT\_HT\_Newmark\_t(1)\_M(2)}
		denotes multi-trajectory parametrization equations (\texttt{MT}) solved by FSE-SHT posed in the hyper-time domain (\texttt{HT}), where the trajectories
		are obtained from the second-order Newmark integrator, the time integration is
		advanced along the first base frequency, and two trajectory segments are used.
	\end{itemize}
	\item \makebox[5em][l]{\texttt{P}:}    Period-multiplication numbers $\mathrm{P}_i$ of the torus.
	\item \makebox[5em][l]{\texttt{N}:}    Number $N$ of undetermined system variables.
	\item \makebox[5em][l]{\texttt{L}:}    Number $L$ of coefficients retained per undetermined system variable.
	\item \makebox[5em][l]{\texttt{P*S}:}  Discretization parameters $\mathrm{P}_i\mathrm{S}_i$ of the $\mathbb{S}^d$ domain. In the FSE-SHT branch, the entry associated with the direction of time integration is replaced by $\mathrm{P}_{\texttt{Omt}}\mathrm{L}_1$ when a second-order fixed-step integrator such as \texttt{Newmark} is selected; by contrast, the adaptive MATLAB integrators adjust their step size during the computation, so that this entry is not fixed a priori and is printed as \texttt{UN}, standing for unknown.
\end{itemize}

\section{Examples}\label{sec5}

In this section, a SDOF Duffing oscillator system and a self-excited airfoil system with a store are considered to demonstrate the performance of the proposed \textsc{QuasiP} toolbox. In addition, the toolbox contains a non-smooth rotor–stator rubbing system \cite{JQ2025JSV} and a finite-element model of von Kármán beam \cite{JQ2026MSSP}. Interested readers may refer to \textsc{QuasiP} for these two additional examples.

\subsection{A SDOF Duffing oscillator system}\label{sec5.1}

Consider the Duffing oscillator forced by quasi-periodic excitation
\begin{equation}
	\ddot{x}(t) + 2\zeta\dot{x}(t) + x(t) = - \gamma x^3(t) + \sum{}_{i=1}^e f_i \sin(\omega_it) 
\end{equation}
which can be rewritten as
\begin{equation}
	\begin{bmatrix}
		\dot{x}_1(t) \\
		\dot{x}_2(t)
	\end{bmatrix}
	= 
	\begin{bmatrix}
		x_2(t)  \\
		-2\zeta x_2 - x_1 - \gamma x_1{}^3(t) + \sum{}_{i=1}^e f_i \sin(\omega_it) 	
	\end{bmatrix}
\end{equation}
or
\begin{equation}
	\begin{bmatrix}
		2\zeta & 1 \\
		1      & 0
	\end{bmatrix}
	\begin{bmatrix}
	\dot{x}_1(t) \\
	\dot{x}_2(t)
	\end{bmatrix}
	+ 
	\begin{bmatrix}
		1 & 0 \\
		0 & -1
	\end{bmatrix}
	\begin{bmatrix}
        x_1(t) \\
		x_2(t)
	\end{bmatrix}
	= 
	\begin{bmatrix}
		 - \gamma x_1{}^3(t) + \sum{}_{i=1}^e f_i \sin(\omega_it)  \\
		 0		
	\end{bmatrix}
\end{equation}
where $x_1 = x$ and $x_2 = \dot{x}$.
 
\begin{figure}[tp]
	\centering
	\begin{subfigure}{0.4\textwidth}
		\includegraphics[width=\textwidth]{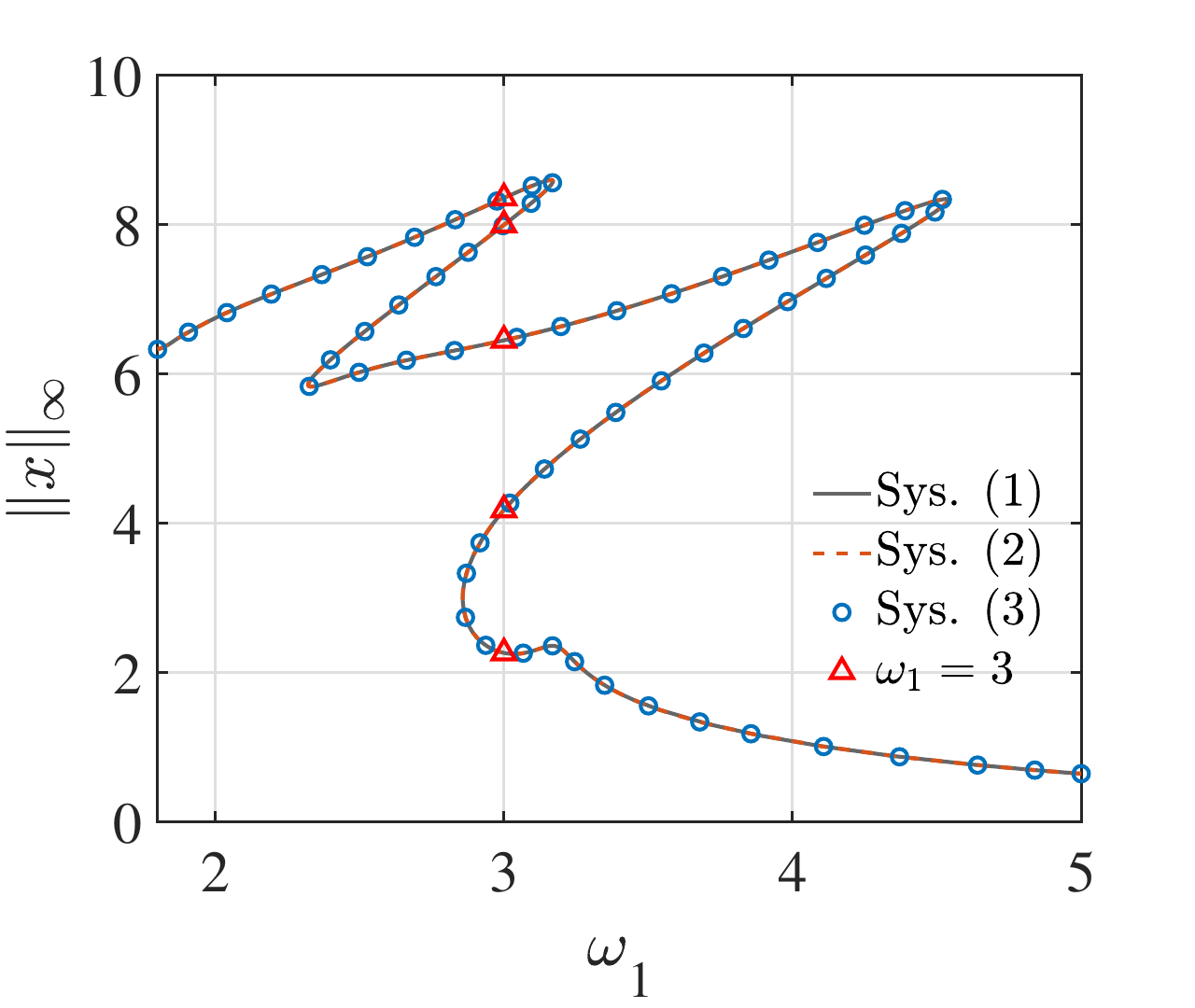}
		\caption{\small \texttt{ode\_isol2QuasiP} along $\omega_1$}
	\end{subfigure}
	\hspace{0.04\textwidth}
	\begin{subfigure}{0.4\textwidth}
		\includegraphics[width=\textwidth]{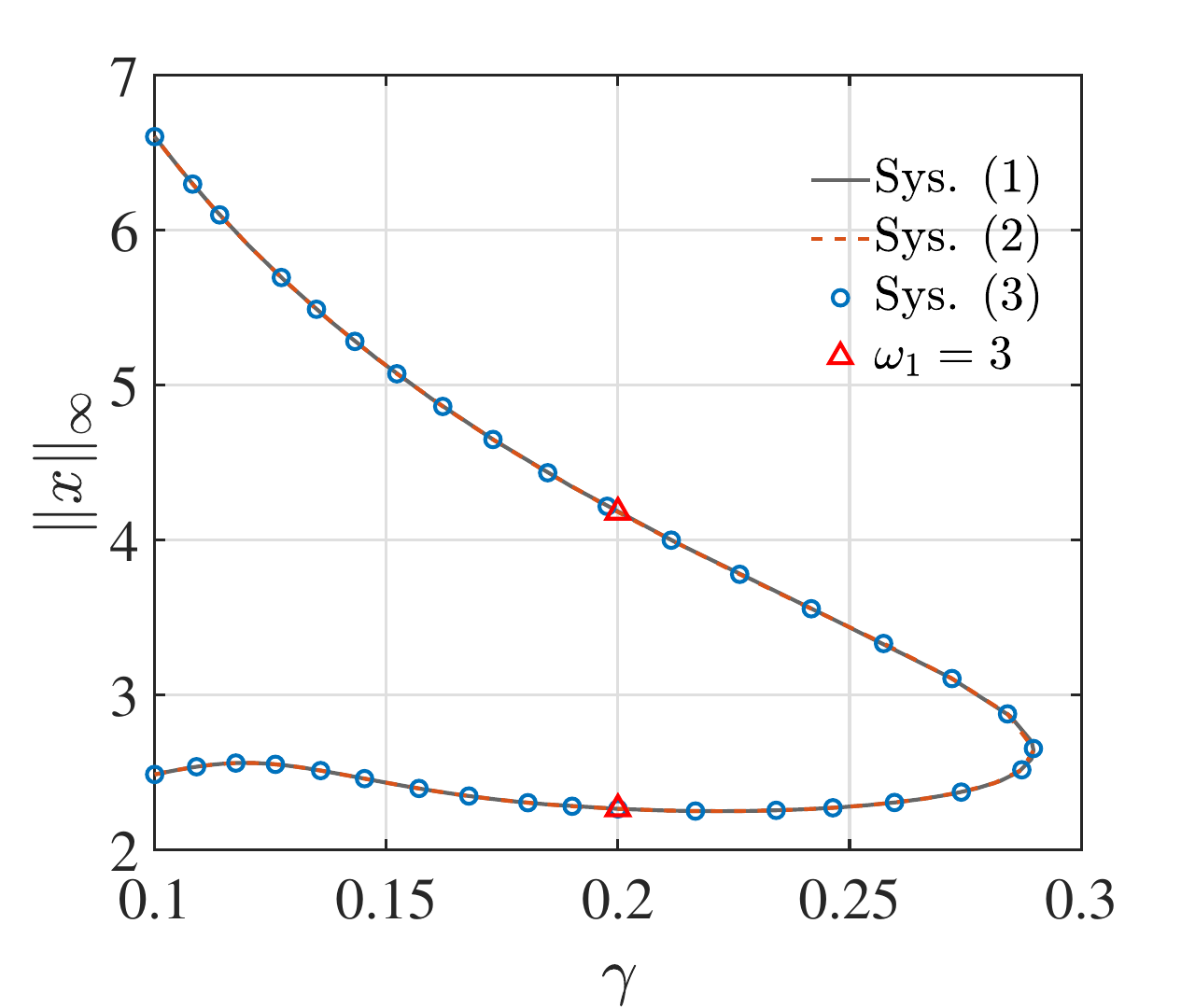}
		\caption{\small \texttt{ode\_QuasiP2QuasiP} along $\gamma$}
	\end{subfigure}
	\caption{\small Branches of 2-tori in three classes of Duffing oscillator systems.}
	\label{fig3Sys}
	% Two panels showing branches of 2-tori of three Duffing oscillators obtained with ode\_isol2QuasiP along omega1 and ode\_QuasiP2QuasiP along gamma.
\end{figure}

These three systems, labelled Sys. (1), (2) and (3), serve to illustrate the capabilities of \textsc{QuasiP}. As shown in Fig. \ref{fig3Sys}, it can track quasi-periodic solutions of various ODEs satisfying Eq. \eqref{eqtdomain}. With $e=2$ and $\zeta,\,\gamma,\,f_1,\,f_2$ taken as system parameters, the three systems are printed as \texttt{A*ddx + B(p)*dx + C*x = f(x,p,th1,th2)}, \texttt{dx = f(x,p,th1,th2)}, and \texttt{B(p)*dx + C*x = f(x,p,th1,th2)}, respectively. After obtaining \texttt{Xk\_MF0} with the required harmonic orders \texttt{k\_wave} and their amplitudes \texttt{Xc} at the starting point of continuation by the numerical integration method, one can call \texttt{ode\_isol2QuasiP} to encode the continuation problem of 2-tori in Fig. \ref{fig3Sys}a

\begingroup
\scriptsize
\begin{verbatim}
	OM0    = [5;5/2^0.5];
	pname  = {'zeta' 'gamma' 'f1' 'f2'};
	p0     = [0.1;0.2;5;5];
	Xk_MF0 = struct('Xc',Xc, 'k_wave',k_wave);
	% Initialize continuation problem and configure parameters for QuasiP
	prob  = coco_prob(); 
	prob  = coco_set(prob,'QuasiP','ode_opts',ode_opts,'amp_opts',amp_opts,'sta_opts',sta_opts);
	prob  = coco_set(prob,'QuasiP','PHI_INITIAL',PHI_INITIAL);
	% Construct continuation problem of QuasiP from an initial solution guess
	funcs = {@f,@fx,@fp,@l,@fth};
	prob  = ode_isol2QuasiP(prob, '', funcs{:}, Xk_MF0, OM0, pname, p0);
	% Add zero constraint (with derivatives)
	[data, uidx] = coco_get_func_data(prob,'QuasiP','data','uidx');
	fc_funcs = {@fc_2};
	prob  = coco_add_func(prob,'KOM_zero',fc_funcs{:},[],'zero','uidx',uidx(data.kOM_idx),'F+dF');
	% Add event condition	
	prob  = coco_add_event(prob,'Om1=3','k_OM1',3);
	% Execute continuation on selected parameter
	coco(prob, 'qp1', [], 1, {'k_OM1' 'k_OM2' 'zeta' 'gamma' 'f1' 'f2'}, [1.8 5]);
\end{verbatim}
\endgroup
where $\omega_1$ is the continuation parameter, with $\omega_2 = \omega_1/\sqrt{2}$ enforced by the zero function \texttt{fc\_2}

\begingroup
\footnotesize
\begin{verbatim}
	function [data, y, J] = fc_2(prob, data, u)
	    Om1 = u(1); 
	    Om2 = u(2); 
	    y   = Om1/2^0.5 - Om2; 
	    J   = [1/2^0.5, -1]; 
	end	
\end{verbatim}
\endgroup

\allowbreak
\begin{samepage}
For this run \texttt{qp1}, the system parameters $\zeta,\,\gamma,\,f_1,\,f_2$ are fixed to \texttt{p0=[0.1;0.2;5;5]}. We next introduce an event at $\omega_1=3$ in run \texttt{qp1}, marked by red triangles in Fig. \ref{fig3Sys}a. The \texttt{ode\_QuasiP2QuasiP} can then be invoked to set up the continuation, enabling direct tracking of the 2-torus branches shown in Fig. \ref{fig3Sys}b

\begingroup
\scriptsize
\begin{verbatim}
	bd   = coco_bd_read('qp1');
	lab  = coco_bd_labs(bd, 'Om1=3');
	lab  = min(lab);
	prob = coco_prob();
	prob = ode_QuasiP2QuasiP(prob, '', 'qp1', lab);
	[data, uidx] = coco_get_func_data(prob, 'QuasiP', 'data', 'uidx');
	prob = coco_add_func(prob,'KOM_zero',fc_funcs{:},[],'zero','uidx',uidx(data.kOM_idx),'F+dF');
	coco(prob, 'qp2', [], 1, {'gamma' 'k_OM1' 'k_OM2' 'zeta' 'f1' 'f2'}, [0.1 0.6]);
\end{verbatim}
\endgroup
\end{samepage}
For run \texttt{qp2}, we take $\gamma$ as the continuation parameter and fix $\omega_1=3$, $\omega_2=3/\sqrt{2}$, $\zeta=0.1$, $f_1=5$, and $f_2=5$. In addition, it is necessary to highlight the encoding of function \texttt{l} in the implementation, taking Sys. (1) as an example

\begingroup
\footnotesize
\begin{verbatim}
	function [l,lp,A,B,C,Ap,Bp,Cp] = Duffing1_L(p)
	    zeta = p(1,1);
	    l  = [1,1,1]; lp = [0,1,0];
	    A  = 1; Ap = [];
	    B  = 2*zeta; Bp = zeros(1,1,4); Bp(:,:,1) = 2;
	    C  = 1;	Cp = [];
	end	
\end{verbatim}
\endgroup
where \texttt{l} and \texttt{lp} provide the indicators for the presence of $\mathbf{A}$, $\mathbf{B}$, and $\mathbf{C}$ in the system and its derivative with respect to $\mathbf{p}$, respectively. For Sys. (2), this function is optional, as \textsc {QuasiP} automatically sets $\mathbf{l}=\dot{\mathbf{x}}$. The \texttt{funcs} can also be formulated without any system parameters, in which case \texttt{fp} need not be supplied. Moreover, \texttt{fth} is only required when the FSE-SHT method is adopted and $e>0$.

\begin{figure}[tp]
	\centering
	\begin{subfigure}{0.4\textwidth}
		\includegraphics[width=\textwidth]{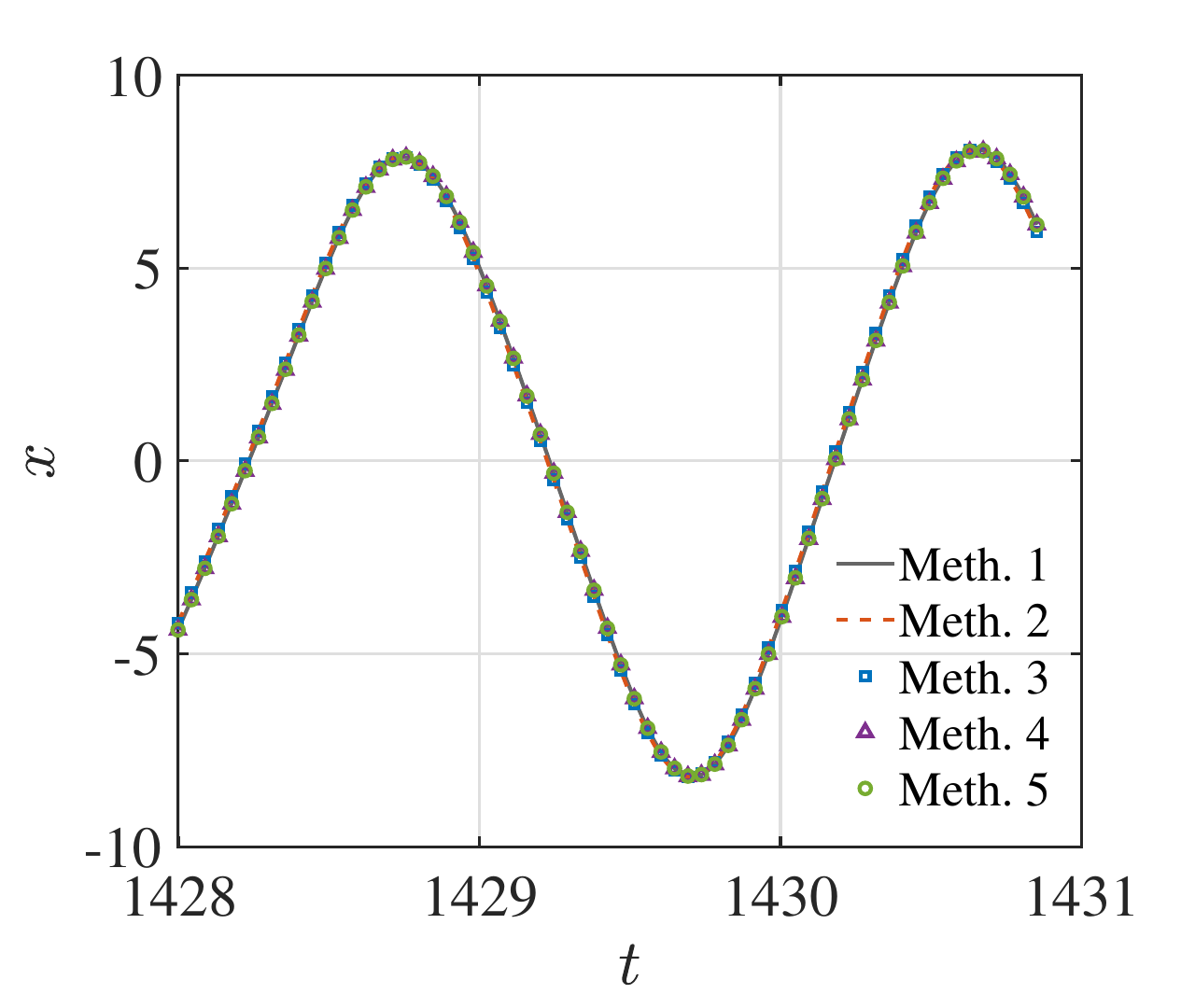}
		\caption{\small Time history of $x$}
	\end{subfigure}
	\hspace{0.04\textwidth}
	\begin{subfigure}{0.4\textwidth}
		\includegraphics[width=\textwidth]{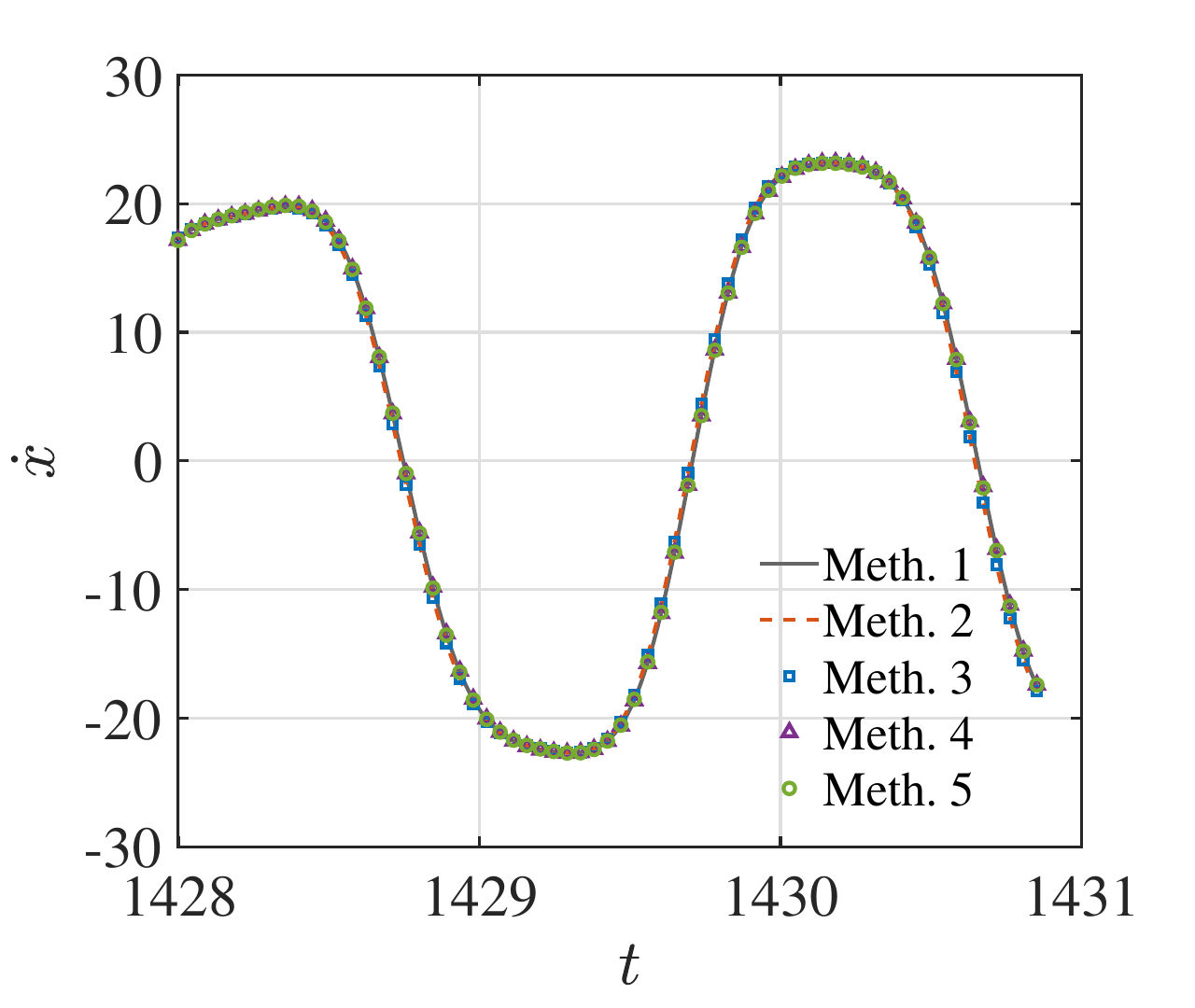}
		\caption{\small Time history of $\dot{x}$}
	\end{subfigure}
	\caption{\small Time histories of 2-tori in the Duffing oscillator system obtained by different methods ($\omega_1 = 4.4$).}
	\label{fig5Meth}
	% Two panels comparing time histories of x and x-dot of 2-tori obtained by the different numerical methods in QuasiP.
\end{figure}
\begin{figure}[tp]
	\centering
	\begin{subfigure}{0.4\textwidth}
		\includegraphics[width=\textwidth]{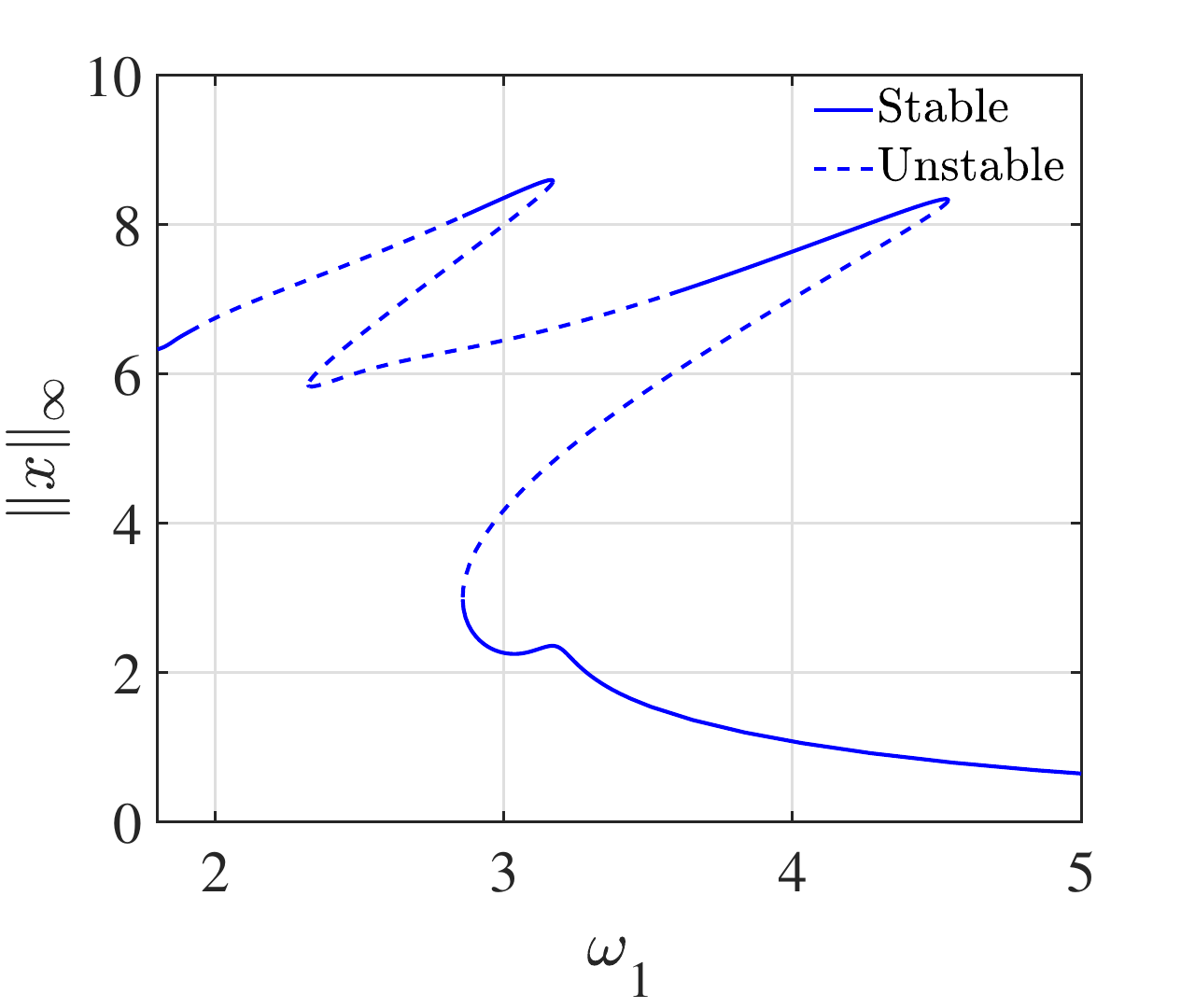}
		\caption{\small FRC}
	\end{subfigure}
	\hspace{0.04\textwidth}
	\begin{subfigure}{0.4\textwidth}
		\includegraphics[width=\textwidth]{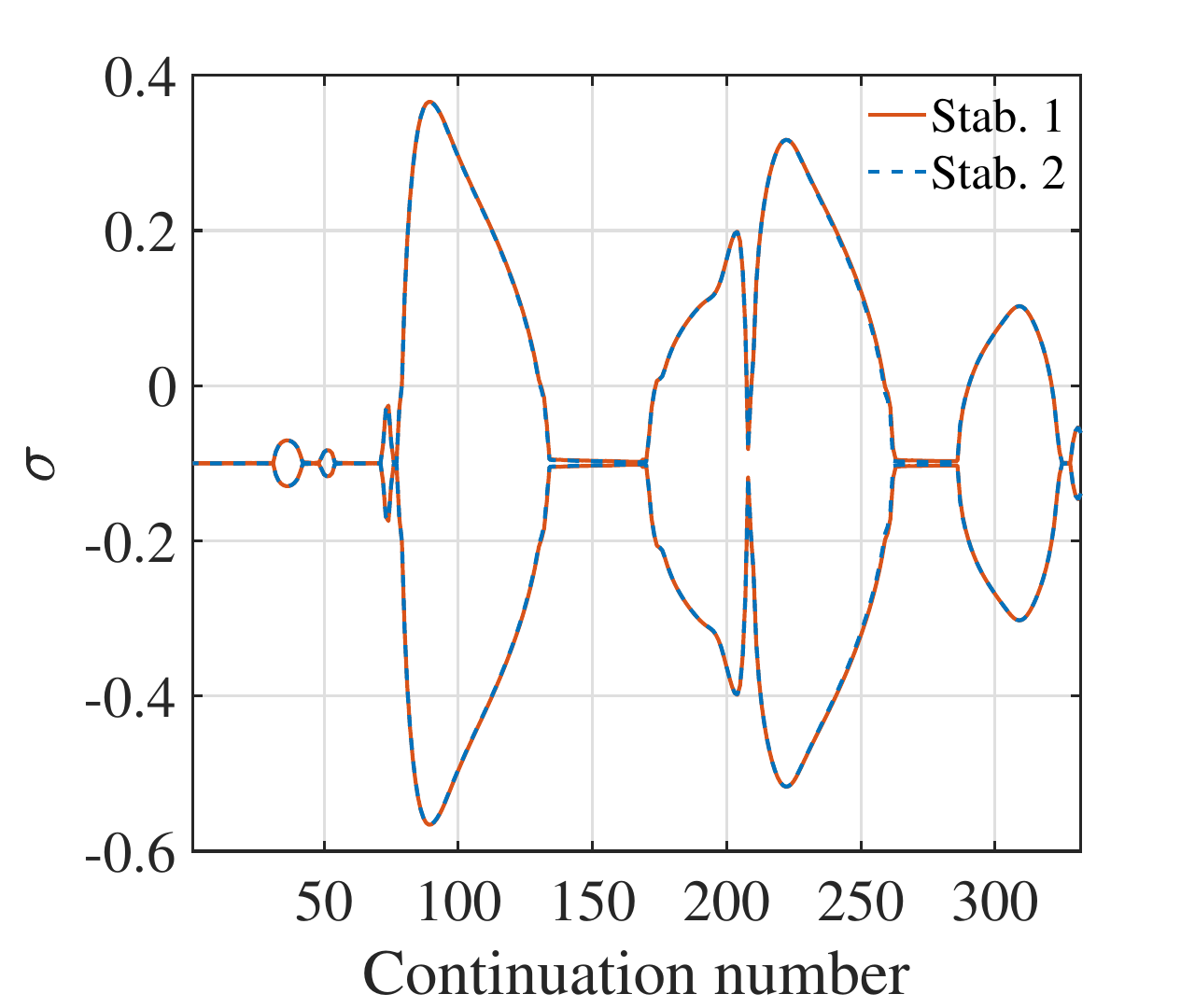}
		\caption{\small Lyapunov exponents $\sigma$}
	\end{subfigure}
	\caption{\small Lyapunov stability of 2-tori in the Duffing oscillator system with different \texttt{Omt} value in \texttt{sta\_opts}.}
	\label{figStab}
	% Two panels showing the stability of forced response curve and the Lyapunov exponents of the 2-tori computed with different Omt settings.
\end{figure}
\begin{figure}[tp]
	\centering
	\begin{subfigure}{0.4\textwidth}
		\includegraphics[width=\textwidth]{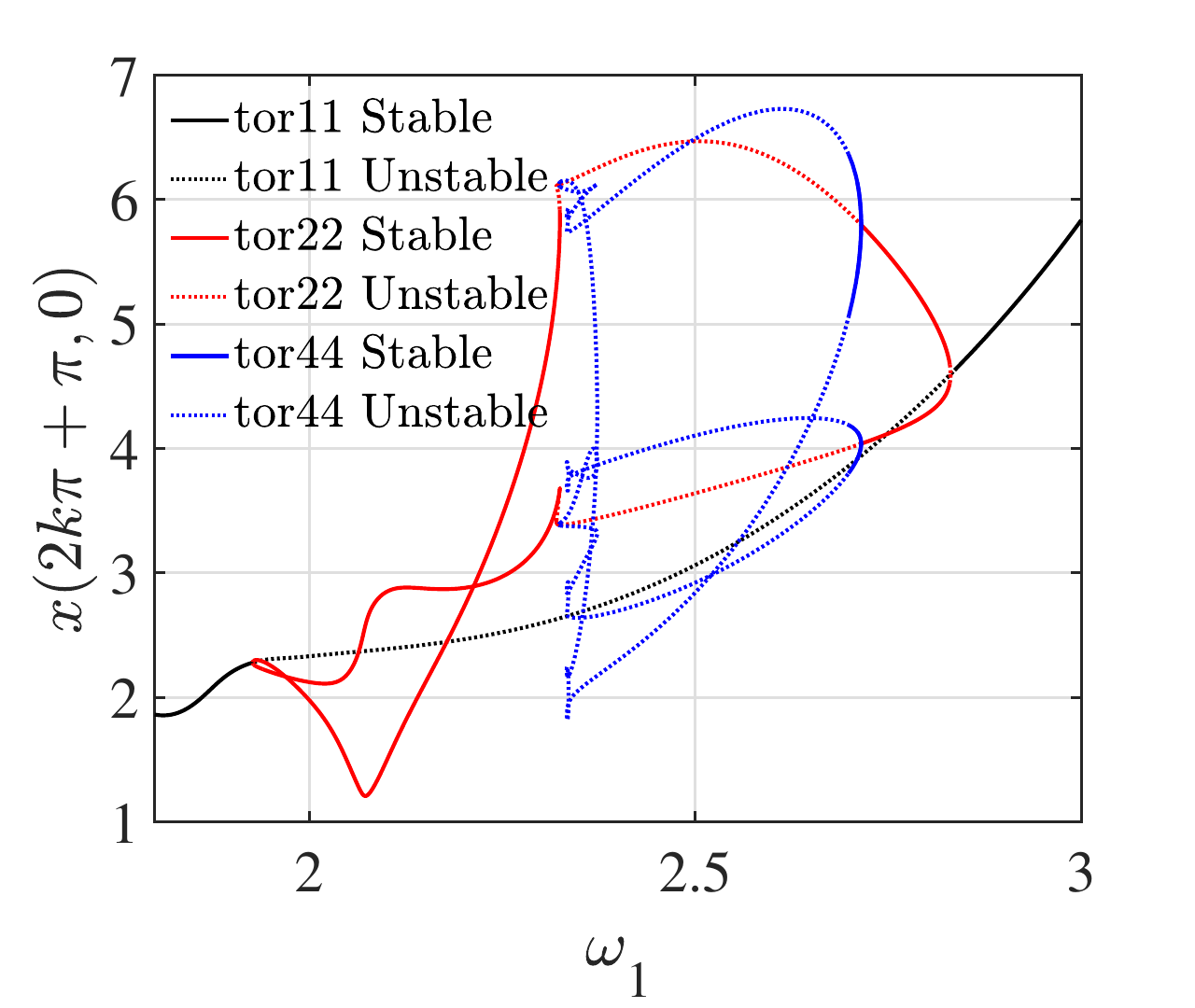}
		\caption{\small $x(2k\pi+\pi,0)$}
	\end{subfigure}
	\hspace{0.04\textwidth}
	\begin{subfigure}{0.4\textwidth}
		\includegraphics[width=\textwidth]{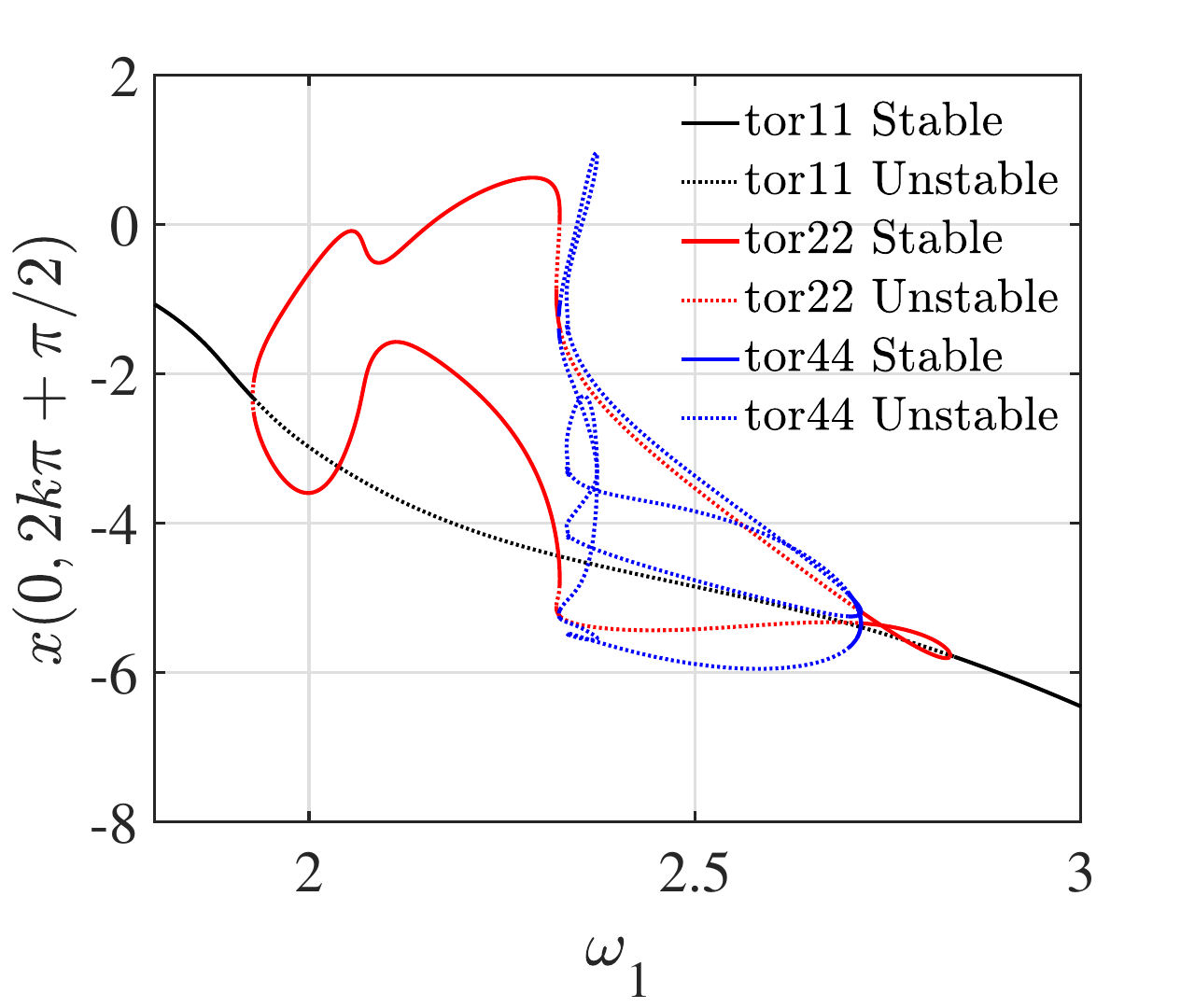}
		\caption{\small $x(0,2k\pi+\pi/2)$}
	\end{subfigure}
	\caption{\small Torus-doubling (TD) bifurcation of 2-tori in the Duffing oscillator system ($\omega_1 \in [1.8,3]$).}
	\label{figTD}
	% Two panels depicting the torus-doubling bifurcation of the 2-tori through the sections x(2k pi + pi, 0) and x(0, 2k pi + pi/2).
\end{figure}

\textsc{QuasiP} supports multiple methods for computing quasi-periodic solutions with $\omega_2=\omega_1/\sqrt{2}$, as shown in Fig. \ref{fig5Meth}. Taking Sys. (1) as an example, Fig. \ref{fig5Meth} presents the time histories of quasi-periodic solutions for fixed system parameters \texttt{p0} and excitation base frequency $\omega_1=4.4$.

\begin{samepage}
The printed \texttt{PHI}, \texttt{N}, \texttt{L}, and \texttt{P*S} corresponding to the five methods are given as follows
\begin{itemize}
	\footnotesize
	\setlength{\itemsep}{0pt}  
	\setlength{\parskip}{0pt}   
	\item Meth. 1: \texttt{PHI = MP\_mVCF\_HB+HB\_Od(2,1)}, \texttt{N = 1}, \texttt{L = 121}, and \texttt{P*S = 32+32}.
	\item Meth. 2: \texttt{PHI = MP\_mVCF\_HB+FD\_Od(1,2)}, \texttt{N = 1}, \texttt{L = 352}, and \texttt{P*S = 32+32}.
	\item Meth. 3: \texttt{PHI = MP\_mVCF\_CO+FD\_Od(1,2)}, \texttt{N = 1}, \texttt{L = 1024}, and \texttt{P*S = 32+32}.
	\item Meth. 4: \texttt{PHI = MT\_SHT\_HT\_Newmark\_t(1)\_M(2)}, \texttt{N = 2}, \texttt{L = 64}, and \texttt{P*S = 256+32}.
	\item Meth. 5: \texttt{PHI = MT\_SHT\_MF\_ode45\_t(2)\_M(1)}, \texttt{N = 2}, \texttt{L = 11}, and \texttt{P*S = 32+UN}.
\end{itemize}
\end{samepage}
The computation times for solving this point are 0.15 s, 0.19 s, 1.1 s, 4.7 s and 14.1 s. Generally, \textit{m}-VCF applies to small systems, while FSE-SHT is suited for high-dimensional ones.

\textsc {QuasiP} also supports stability analysis for quasi-periodic solutions, as illustrated in Fig. \ref {figStab}. Fig. \ref{figStab}a depicts the Lyapunov stability of quasi-periodic solutions of Sys. (1) under two-frequency excitation, where solid lines denote stable solutions and dashed lines denote unstable ones. Fig. \ref{figStab}b shows the evolution of Lyapunov exponents when \texttt{Omt} in \texttt{sta\_opts} is set to 1 and 2, and the results exhibit good consistency. The stability information and Lyapunov exponents are stored in \texttt{bddate}

\begingroup
\footnotesize
\begin{verbatim}
	Stab = coco_bd_col(bd,'Stab');
	Ly   = coco_bd_col(bd,'Ly');
\end{verbatim}
\endgroup

\begin{figure}[tp]
	\centering
	\begin{subfigure}{0.325\textwidth}
		\centering
		\includegraphics[width=\textwidth]{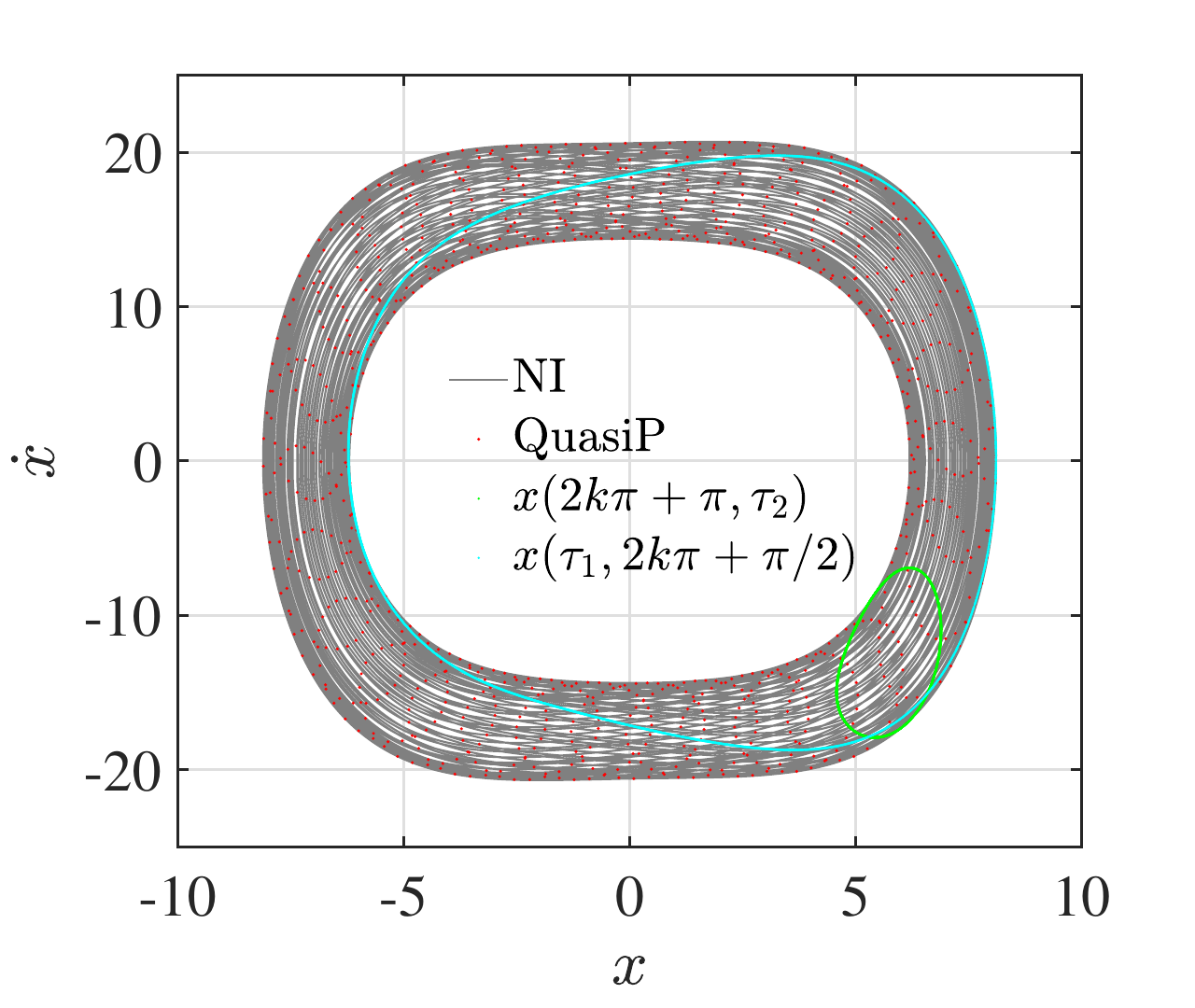}
	\end{subfigure}
	\hfill
	\begin{subfigure}{0.325\textwidth}
		\centering
		\includegraphics[width=\textwidth]{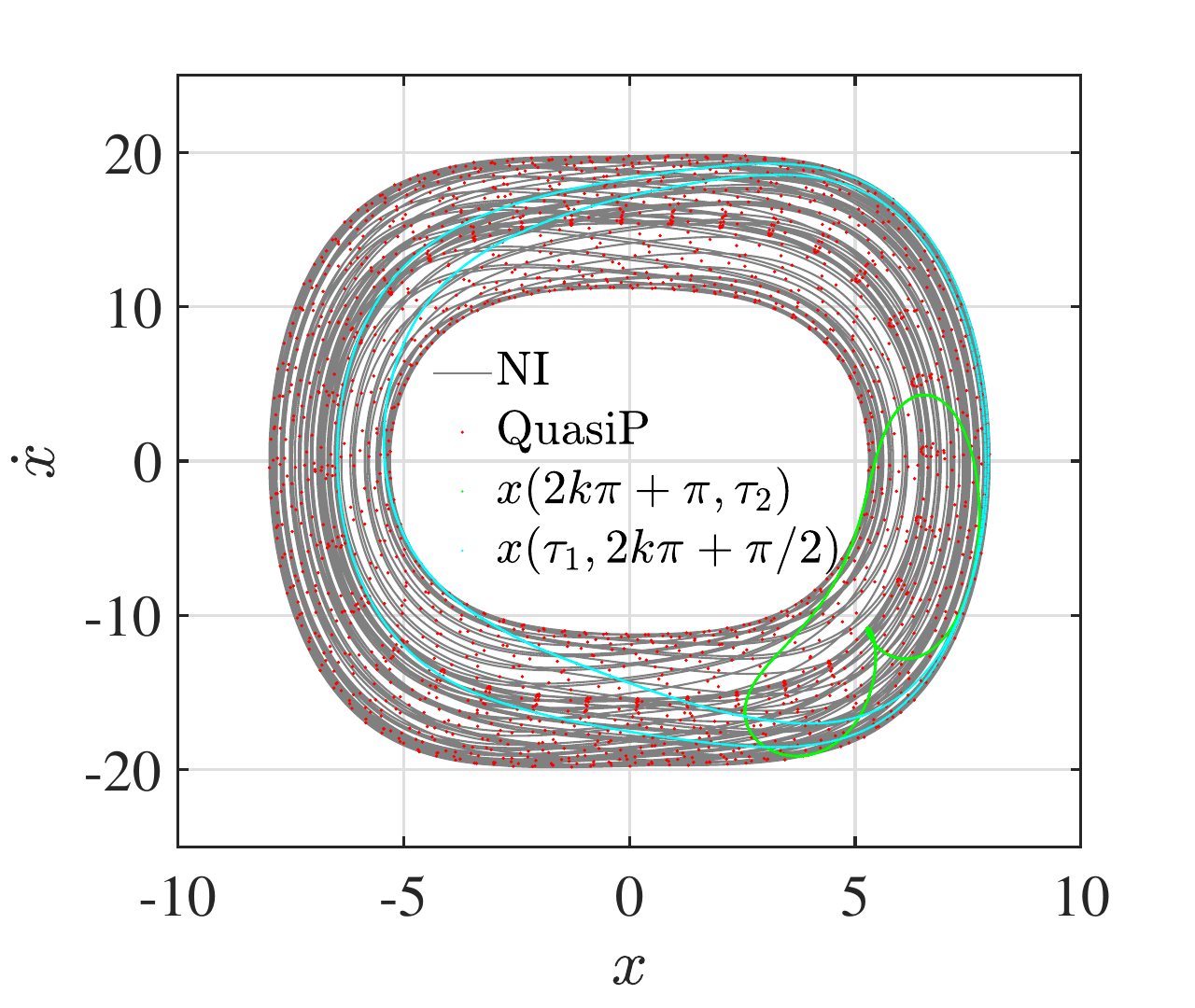}
	\end{subfigure}
	\hfill
	\begin{subfigure}{0.325\textwidth}
		\centering
		\includegraphics[width=\textwidth]{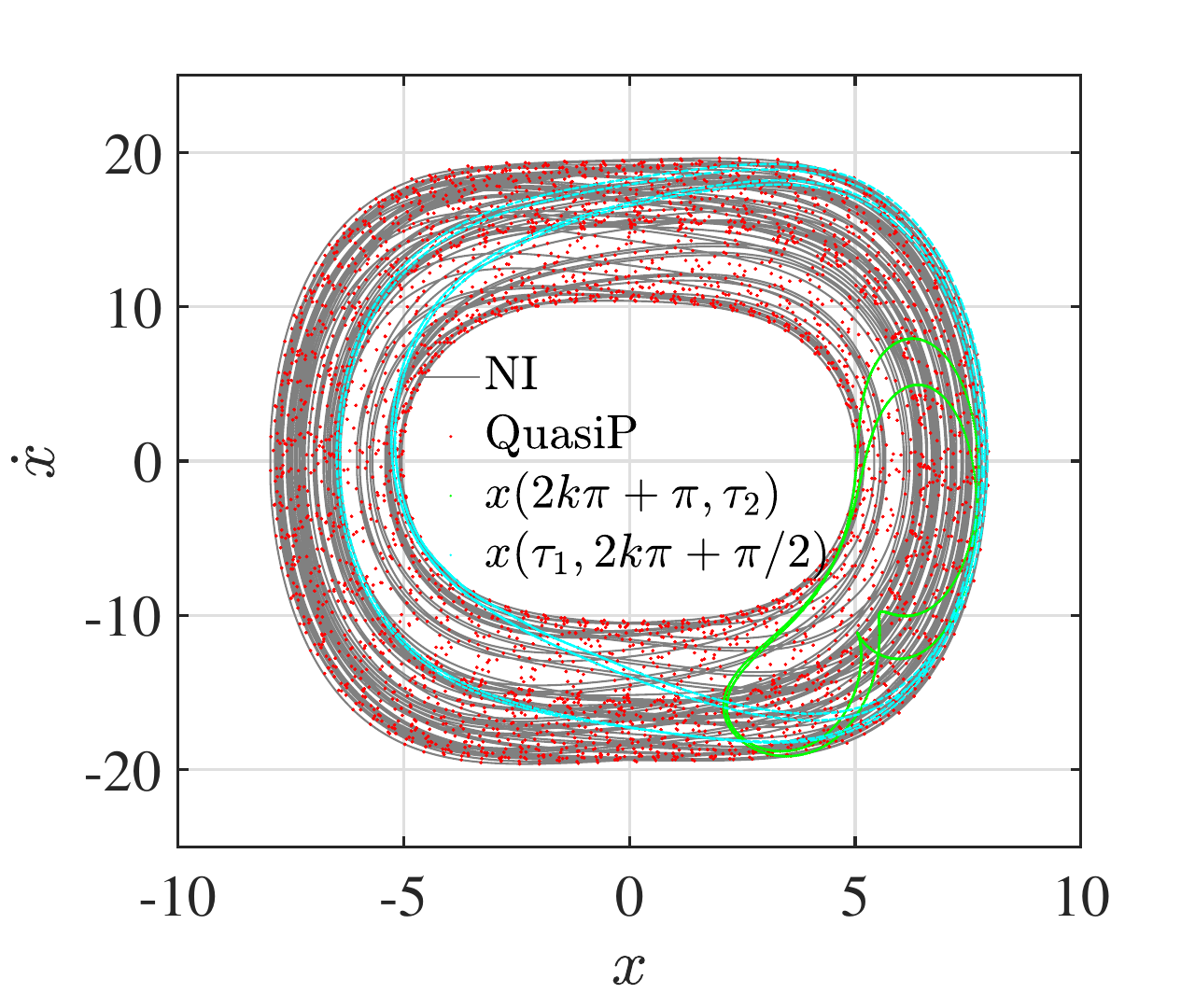}
	\end{subfigure}
	\vspace{-0.4cm}
	
	\begin{subfigure}{0.325\textwidth}
		\centering
		\includegraphics[width=\textwidth]{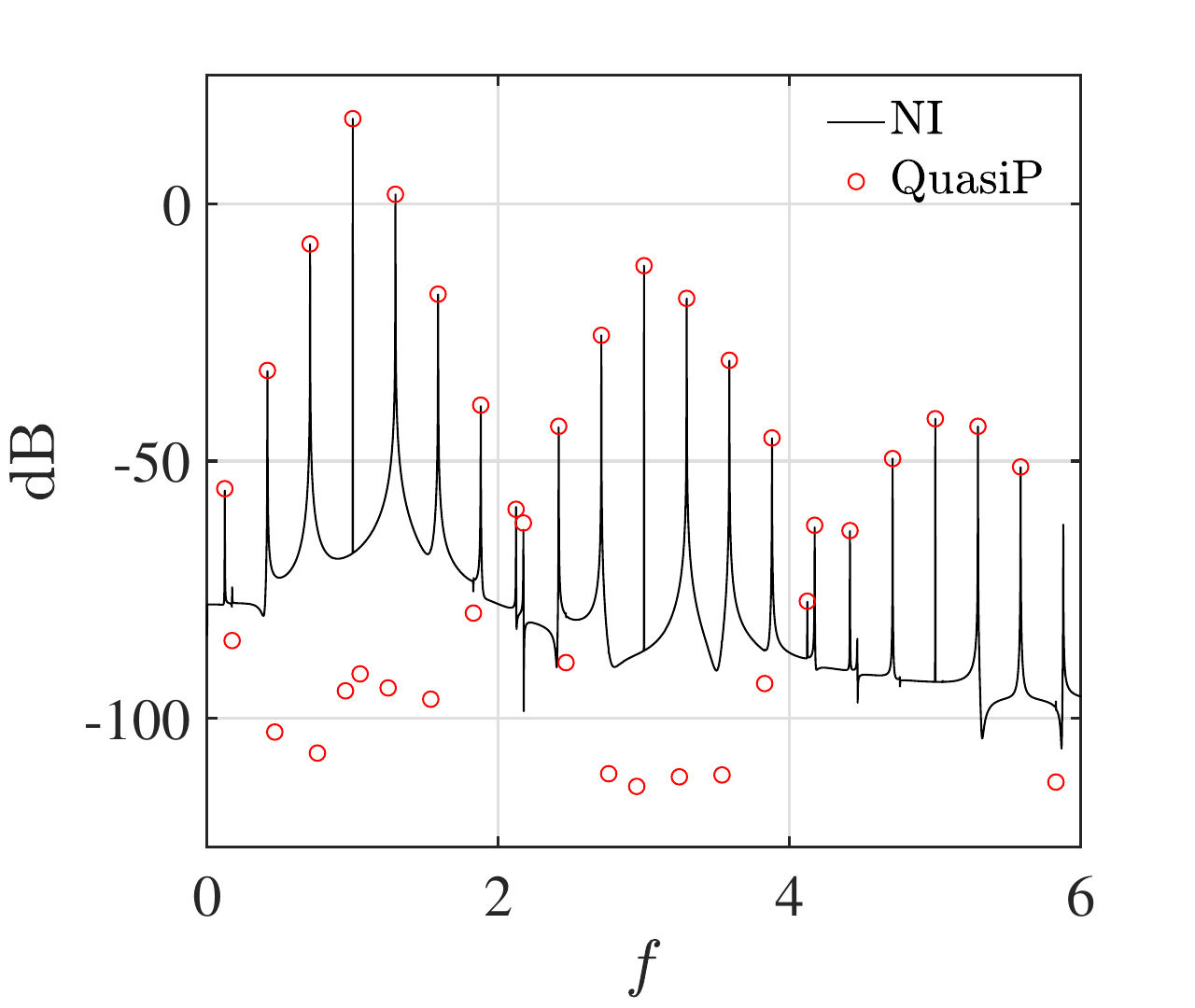}
		\subcaption{$\mathrm{P}_1=\mathrm{P}_2 = 1$, $\omega_1 = 2.85$}
	\end{subfigure}
	\hfill
	\begin{subfigure}{0.325\textwidth}
		\centering
		\includegraphics[width=\textwidth]{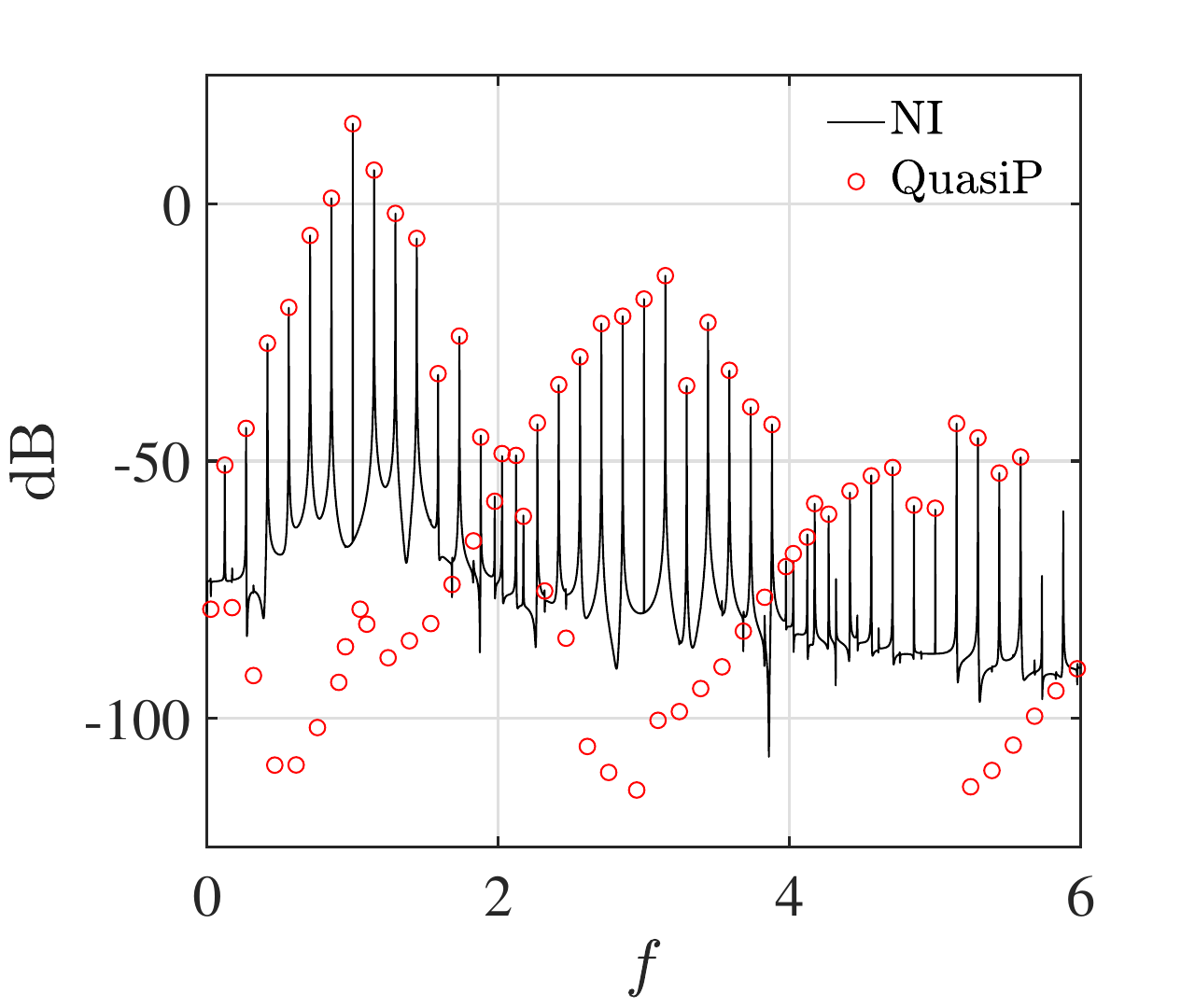}
		\subcaption{$\mathrm{P}_1=\mathrm{P}_2 = 2$, $\omega_1 = 2.75$}
	\end{subfigure}
	\hfill
	\begin{subfigure}{0.325\textwidth}
		\centering
		\includegraphics[width=\textwidth]{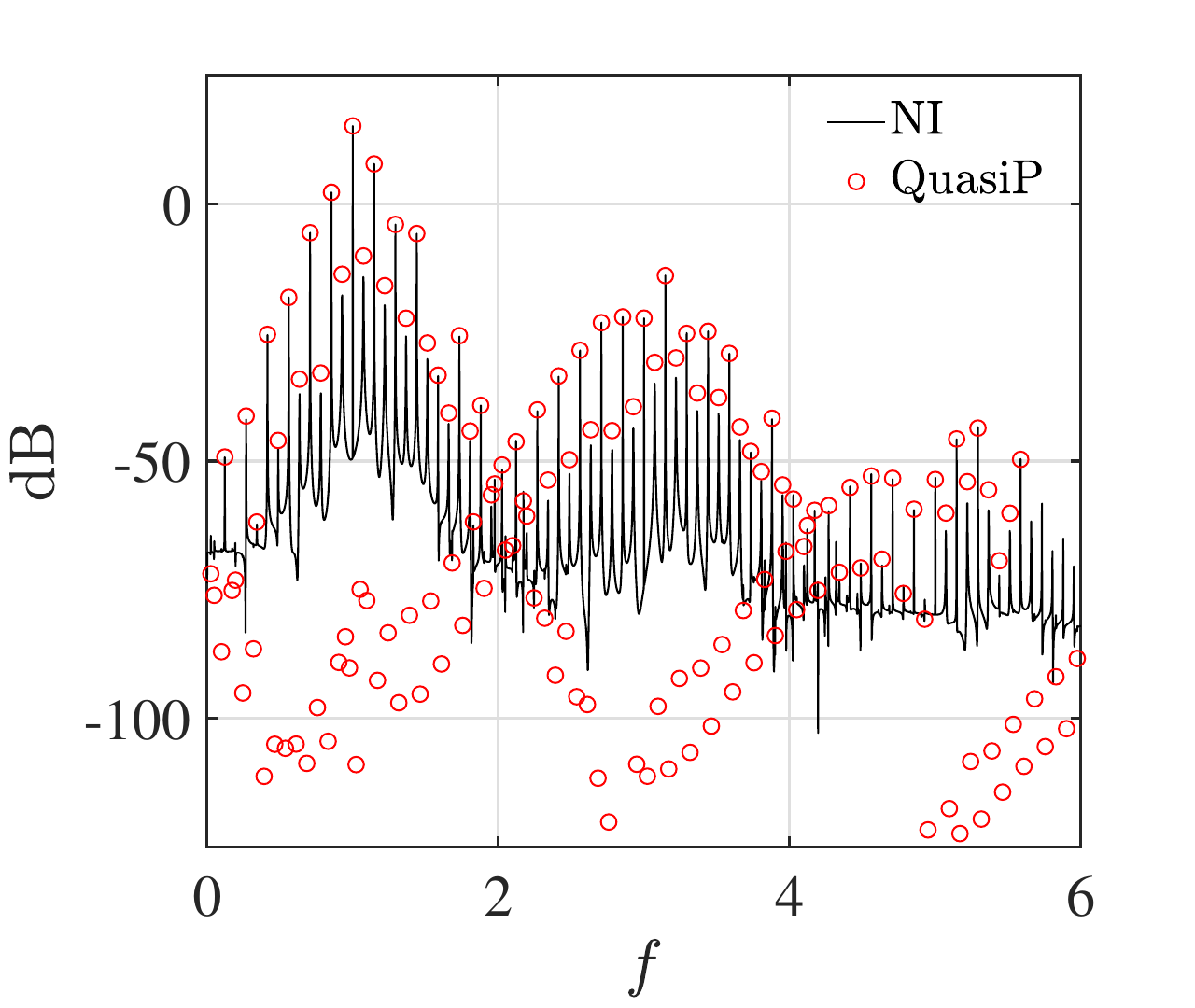}
		\subcaption{$\mathrm{P}_1=\mathrm{P}_2 = 4$, $\omega_1 = 2.71$}
	\end{subfigure}
	
	\caption{\small Phase portraits and spectra of 2-tori with different $\mathrm{P}_i$ in the Duffing oscillator system.}
	\label{figtor}
	% Six panels showing phase portraits and spectra of 2-tori with different torus-doubling numbers P1 and P2 and frequencies omega1.
\end{figure}

However, Lyapunov exponents fail to capture bifurcations of quasi-periodic solutions. The system actually undergoes complex torus-doubling bifurcations. Taking $\omega_1\in[1.8,3]$ as an example, \textsc{QuasiP} can produce such bifurcation diagrams in Fig. \ref{figTD} en route to chaos, where tori11 denotes the 2-torus with $\mathrm{P}_1 = 1$ and $\mathrm{P}_2 = 1$, solid and dashed lines represent stable and unstable tori, respectively. Based on Fig. \ref{figTD}a and b, the tori undergo torus-doubling along both $\theta_1$ and $\theta_2$. Accordingly, Fig. \ref{figtor} presents phase portraits (including first-order Poincaré sections) and spectra for three types of 2-tori. The results obtained with \textsc{QuasiP} show good agreement with direct numerical integration. The cyan and green sections, $x(2k\pi+\pi,\tau_2)$ and $x(\tau_1,2k\pi+\pi/2)$, clearly reveal the torus-doubling behaviour. As discussed in Sec. \ref{sec3.3}, predicting approximate \texttt{Xk\_MF} based on the spectrum $\mathbf{X}_c(f)$ from numerical integration is critical for the above implementation. A set of harmonic combinations, denoted as $\mathbf{k}_p$, is predefined according to the torus type, with $f_p=\bm{\omega}_1^{d,\top} \mathbf{k}_p$. Each harmonic order in $\mathbf{k}_p$ is taken from the set $\{-\mathrm{H}_i, \cdots, -\frac{1}{\mathrm{P}_i},0,\frac{1}{\mathrm{P}_i},\dots,\mathrm{H}_i\}$, where $\mathrm{H}_i$ is the maximum harmonic order. Matching f against $f_p$ then enables the selection of suitable $\tilde{\mathbf{k}}$ and $\mathbf{X}_c$.

\begin{figure}[tp]
	\centering
	
	\begin{subfigure}{0.325\textwidth}
		\centering
		\includegraphics[width=\textwidth]{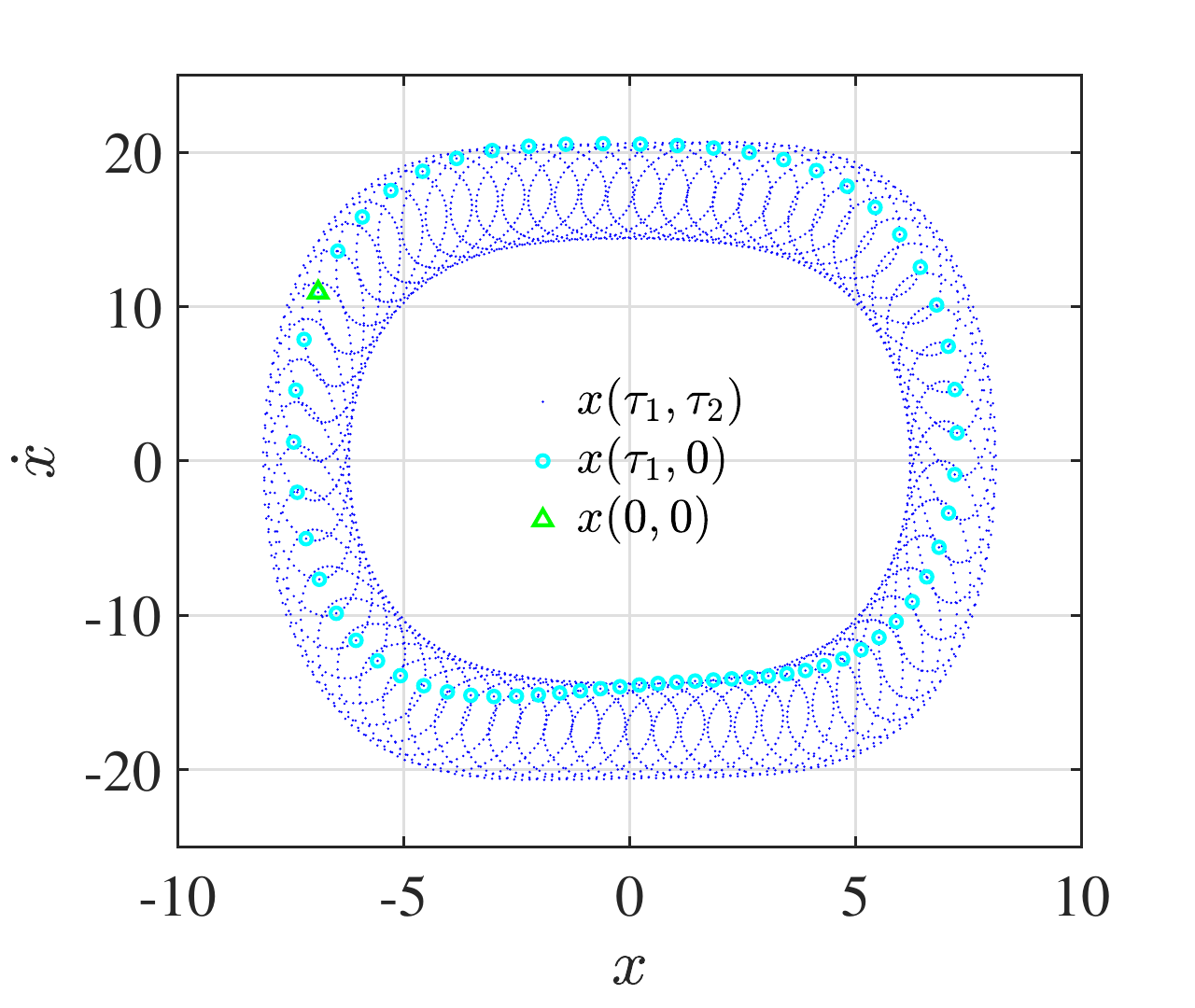}
	\end{subfigure}
	\hfill
	\begin{subfigure}{0.325\textwidth}
		\centering
		\includegraphics[width=\textwidth]{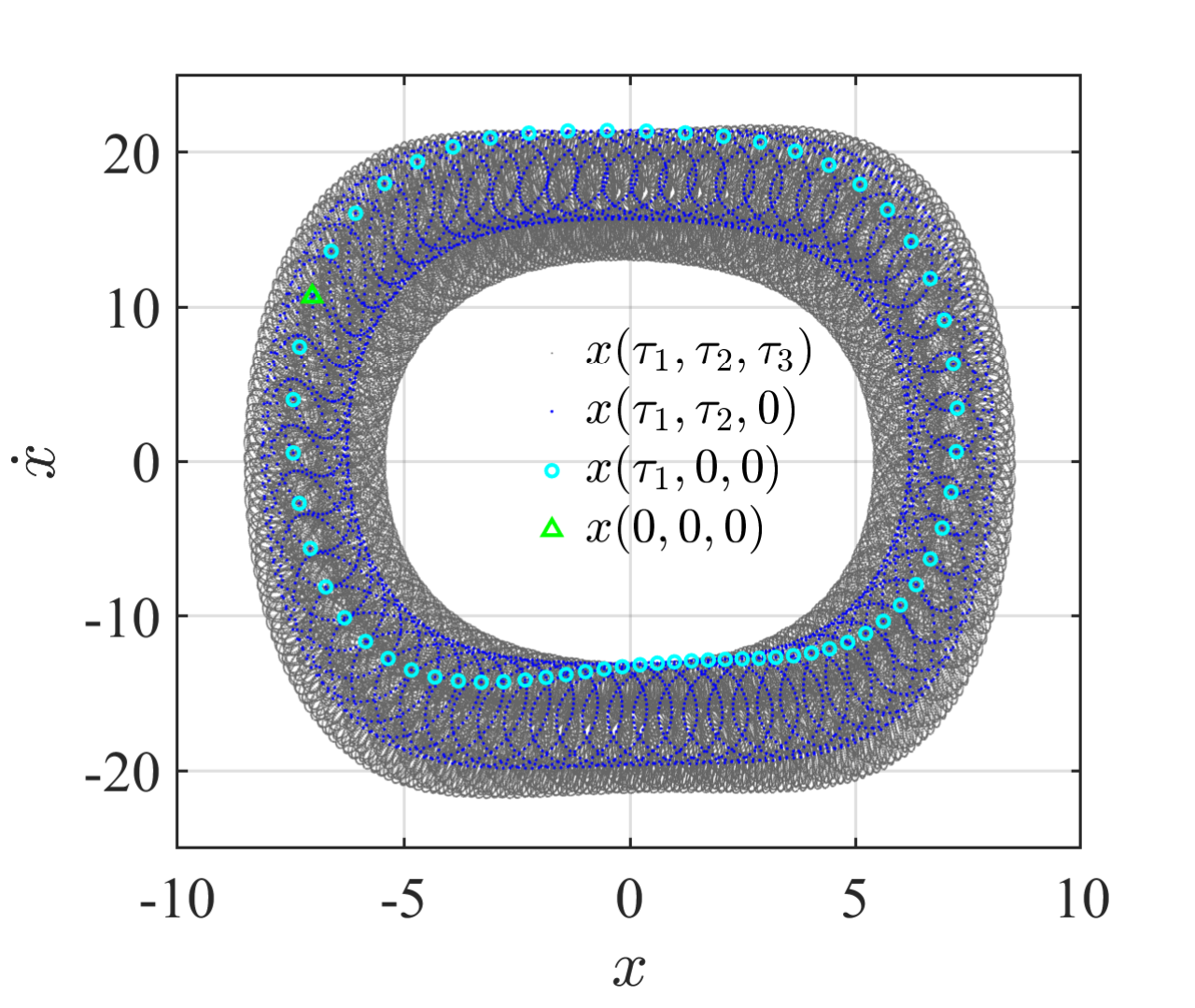}
	\end{subfigure}
	\hfill
	\begin{subfigure}{0.325\textwidth}
		\centering
		\includegraphics[width=\textwidth]{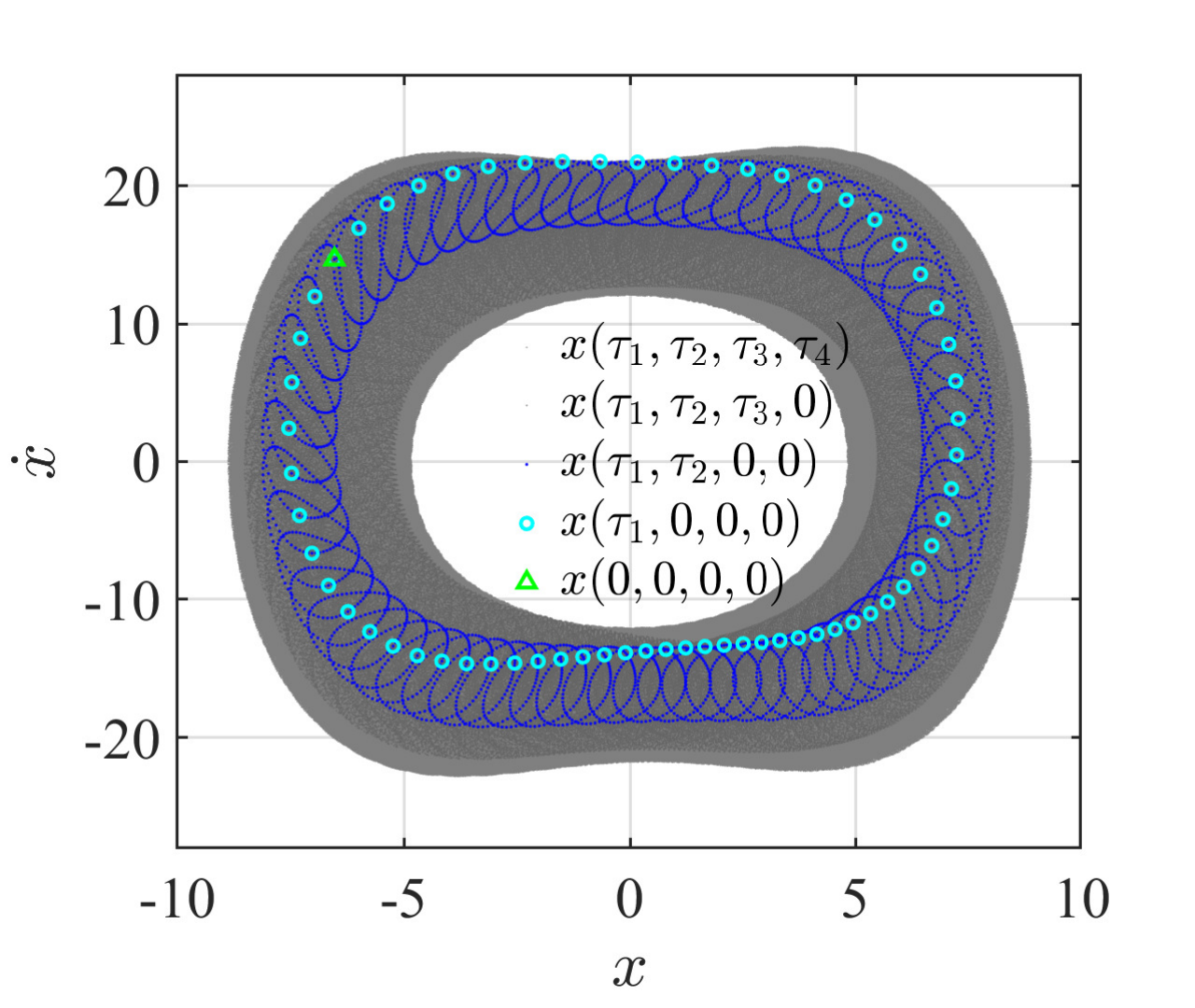}
	\end{subfigure}
	\vspace{-0.4cm}
	
	\begin{subfigure}{0.325\textwidth}
		\centering
		\includegraphics[width=\textwidth]{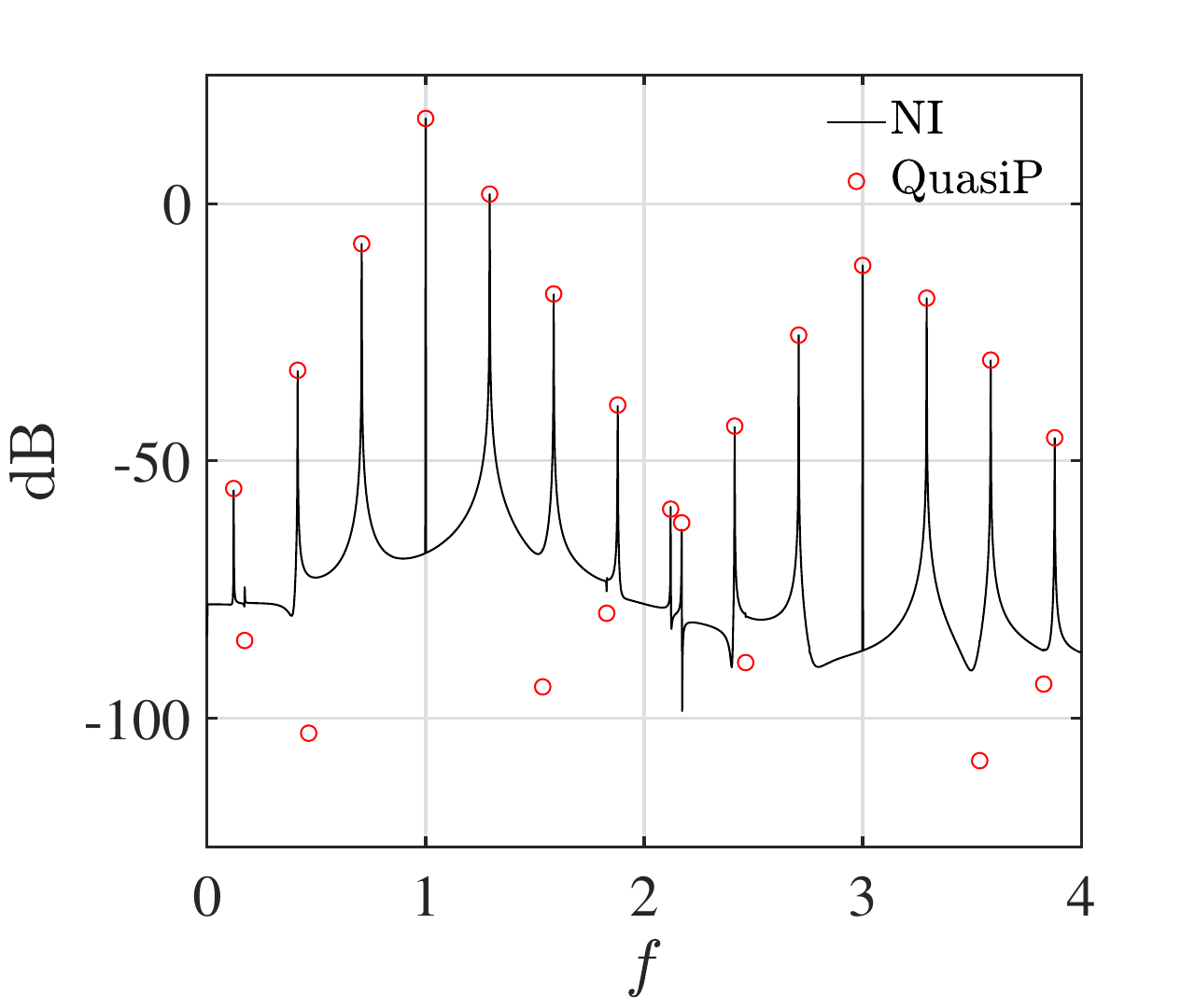}
		\subcaption{$d=e=2$}
	\end{subfigure}
	\hfill
	\begin{subfigure}{0.325\textwidth}
		\centering
		\includegraphics[width=\textwidth]{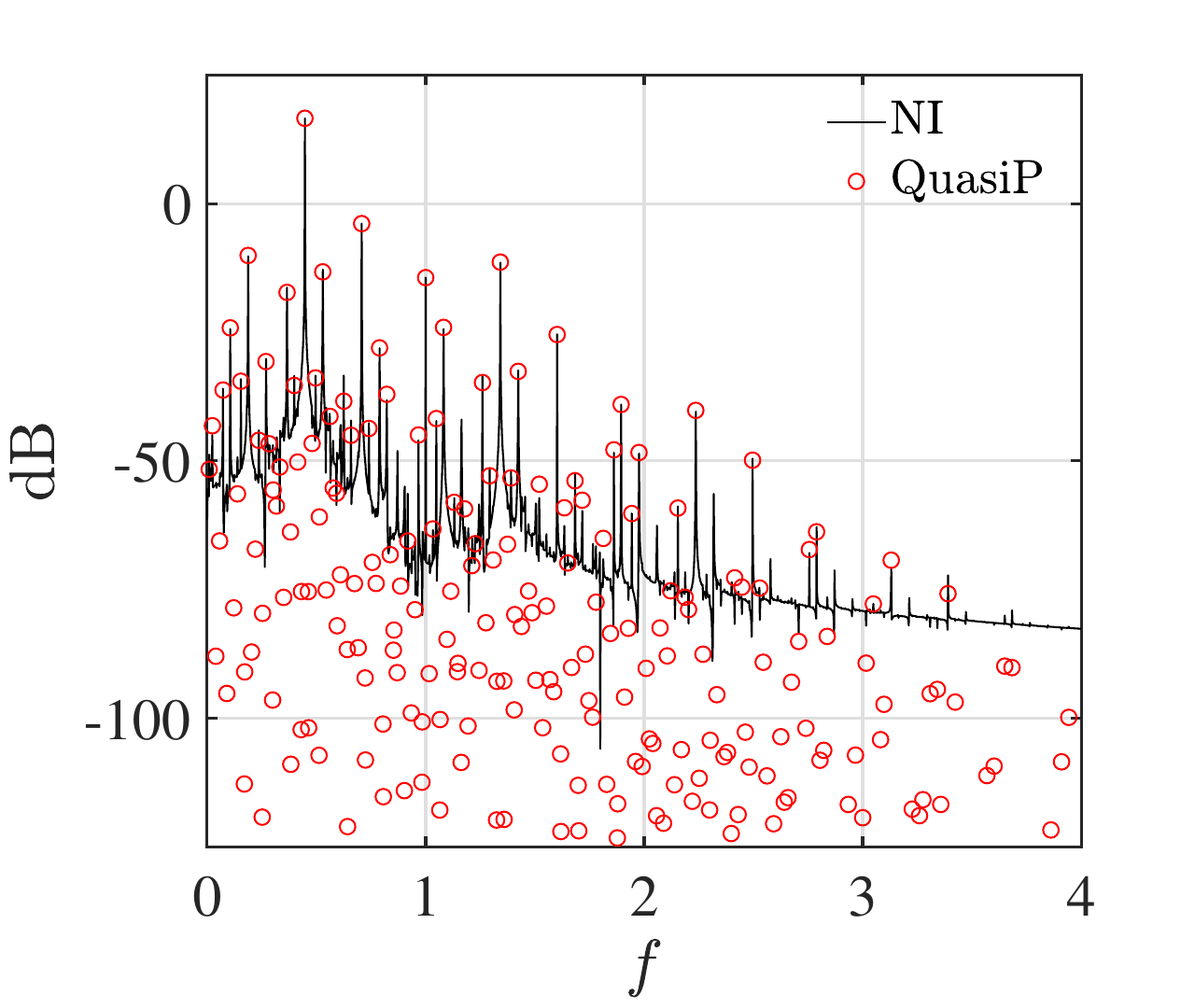}
		\subcaption{$d=e=3$}
	\end{subfigure}
	\hfill
	\begin{subfigure}{0.325\textwidth}
		\centering
		\includegraphics[width=\textwidth]{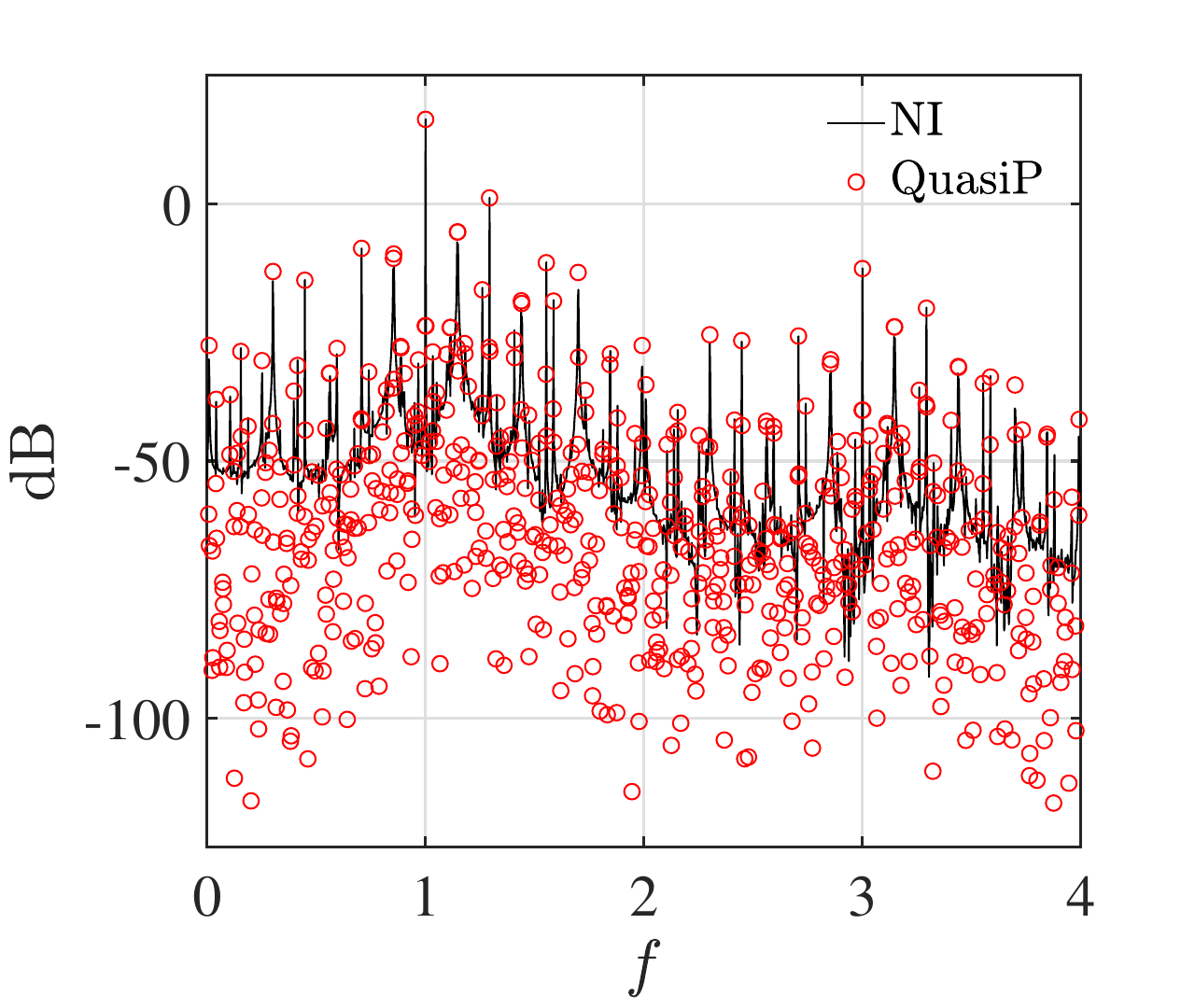}
		\subcaption{$d=e=4$}
	\end{subfigure}
	
	\caption{\small Phase portraits and spectra of tori with different $d$ in Duffing oscillator system ($\omega_1 = 2.85$).}
	\label{fig3Exc}
	% Six panels showing phase portraits and spectra of tori with base-frequency counts d = e = 2, 3 and 4, with Poincare sections of all orders.
\end{figure}

\textsc{QuasiP} can also compute quasi-periodic solutions with an arbitrary number of base frequencies, as shown in Fig. \ref{fig3Exc}. Here, Fig. \ref{fig3Exc} presents phase portraits (including Poincaré sections of all orders) and spectra of tori for $d=e= 2,3,4$ in the Duffing oscillator system at $\omega_1=2.85$. For the phase portraits, the topological structure becomes increasingly complex as $d$ grows. For the 4-torus, its first-order Poincaré section is a 3-torus, and its second-order Poincaré section reduces to a 2-torus, whose topologies match those of the tori in subplots b and a; for the spectra, the \textsc{QuasiP} results (red circles) match the numerical integration (black lines) well at major frequency peaks, and spectral density increases with the torus dimension $d$.

\subsection{A self-excited airfoil system with a store}\label{sec5.2}

A self-excited airfoil system with a store is used to verify the applicability of proposed phase conditions to self-excited systems, whose governing equation is given as follows
\begin{equation}
	\mathbf{M}_{\mathrm{q}} \ddot{\mathbf{q}} + \mathbf{C}_{\mathrm{q}} \dot{\mathbf{q}} + \mathbf{K}_{\mathrm{q}} \mathbf{q} + \mathbf{K}_3(\mathbf{q}) = \mathbf{0}
\end{equation}
where the degrees of freedom $q_1$, $q_2$, and $q_3$ represent the relative magnitudes of the wing plunge displacement, pitch angle, and store pitch angle, respectively. The corresponding matrices are defined as
\begin{equation}
	\mathbf{M}_{\mathrm{q}} =
	\begin{bmatrix}
		\mu + \mu_\beta & \mu x_\alpha + \mu_\beta x_\beta - \mu_\beta \bar{L} & \mu_\beta x_\beta \\
		\mu x_\alpha + \mu_\beta x_\beta - \mu_\beta \bar{L} & \mu r_\alpha^2 + \mu_\beta r_\beta^2 + \mu_\beta \bar{L}^2 - 2\mu_\beta x_\beta \bar{L} & \mu_\beta r_\beta^2 - \mu_\beta x_\beta \bar{L} \\
		\mu_\beta x_\beta & \mu_\beta r_\beta^2 - \mu_\beta x_\beta \bar{L} & \mu_\beta r_\beta^2
	\end{bmatrix}
\end{equation}

\begin{equation}
	\mathbf{C}_{\mathrm{q}} =
	\begin{bmatrix}
		c_h & 0 & 0 \\
		0 & c_\alpha & 0 \\
		0 & 0 & c_\beta
	\end{bmatrix}
\end{equation}
\begin{equation}
	\mathbf{K}_{\mathrm{q}} =
	\begin{bmatrix}
		\mu(\omega_h/\omega_\alpha)^2 & 2Q & 0 \\
		0 & \mu r_\alpha^2 - 2(\bar{L}+a)Q & 0 \\
		0 & 0 & \mu_\beta r_\beta^2(\omega_\beta/\omega_\alpha)^2
	\end{bmatrix}
\end{equation}
and
\begin{equation}
	\mathbf{K}_3(\mathbf{q}) =
	\begin{bmatrix}
		k_{h3} & 0 & 0 \\
		0 & k_{\alpha3} & 0 \\
		0 & 0 & k_{\beta3}
	\end{bmatrix}
	\begin{bmatrix}
		q_1^3 \\
		q_2^3 \\
		q_3^3
	\end{bmatrix}
\end{equation}
where parameter values are given as:
$\mu = m/\pi\rho b^2 = 12.8,\ \mu_\beta = m_\beta/\pi\rho b^2 = 4,\ x_\alpha = 0.15,\ x_\beta = 0.2,\ r_\alpha^2 = 0.3,\ r_\beta^2 = 0.89,\ \bar{L}=0.18,\ a=-0.41,\ b=0.118,\ c_h=c_\alpha=0.2,\ c_\beta=0,\ \omega_h=34.6,\ \omega_\alpha=88,\ \omega_\beta=60,\ k_{h3}=k_{\alpha3}=0,\ k_{\beta3}=10$.

\begin{figure}[!htbp]
	\centering
	
	\begin{subfigure}{0.325\textwidth}
		\centering
		\includegraphics[width=\textwidth]{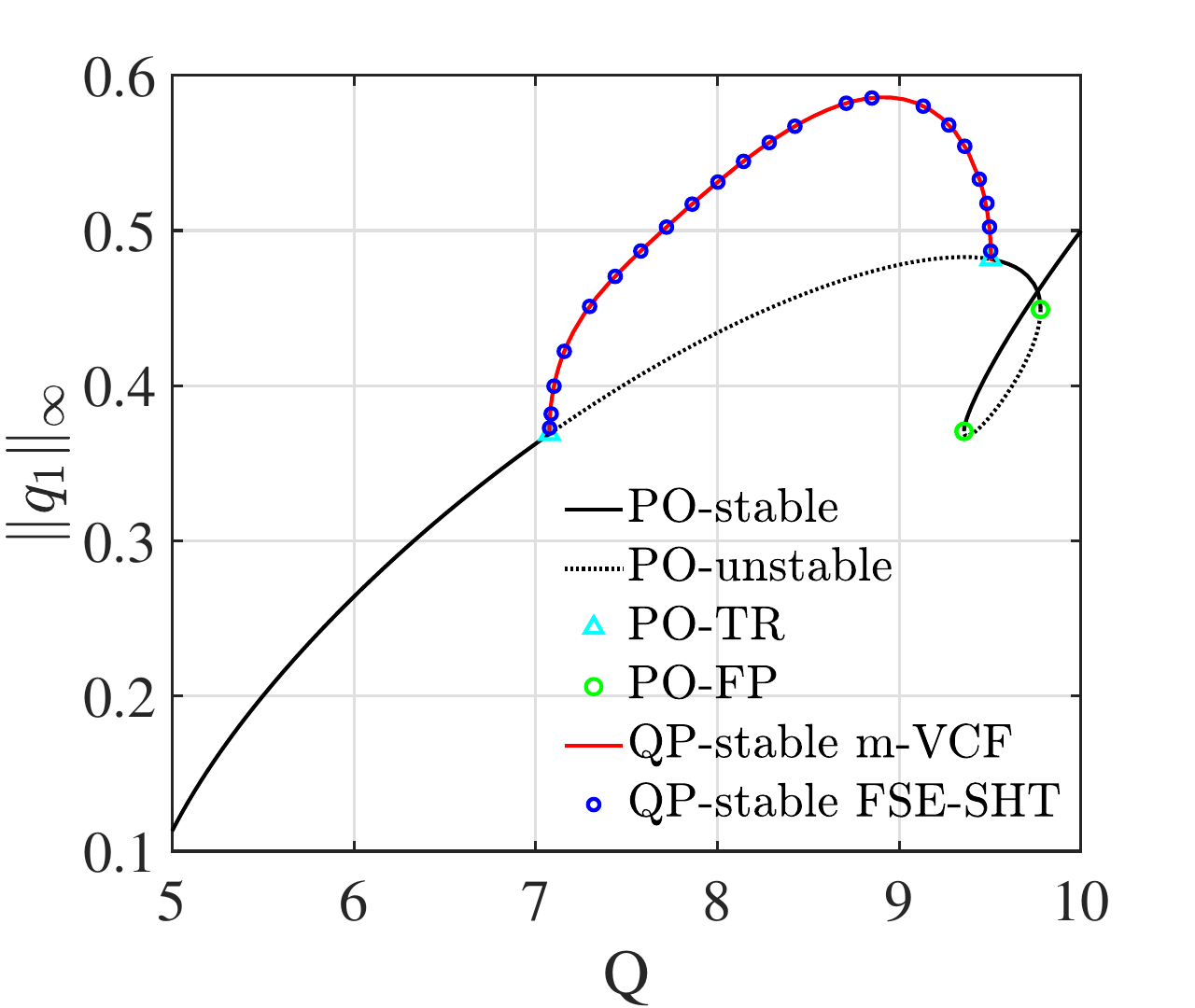}
		\subcaption{$q_1$}
	\end{subfigure}
	\hfill
	\begin{subfigure}{0.325\textwidth}
		\centering
		\includegraphics[width=\textwidth]{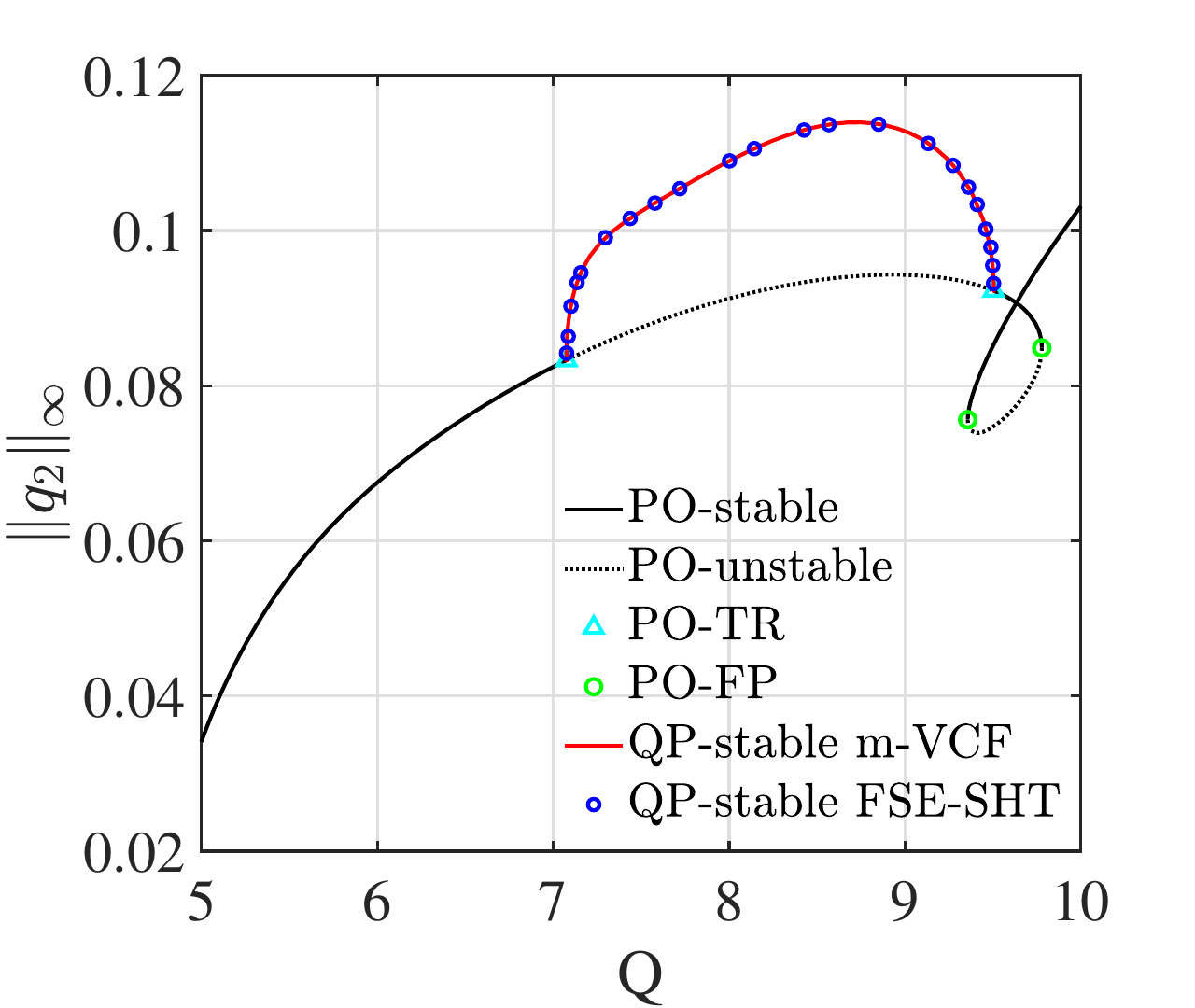}
		\subcaption{$q_2$}
	\end{subfigure}
	\hfill
	\begin{subfigure}{0.325\textwidth}
		\centering
		\includegraphics[width=\textwidth]{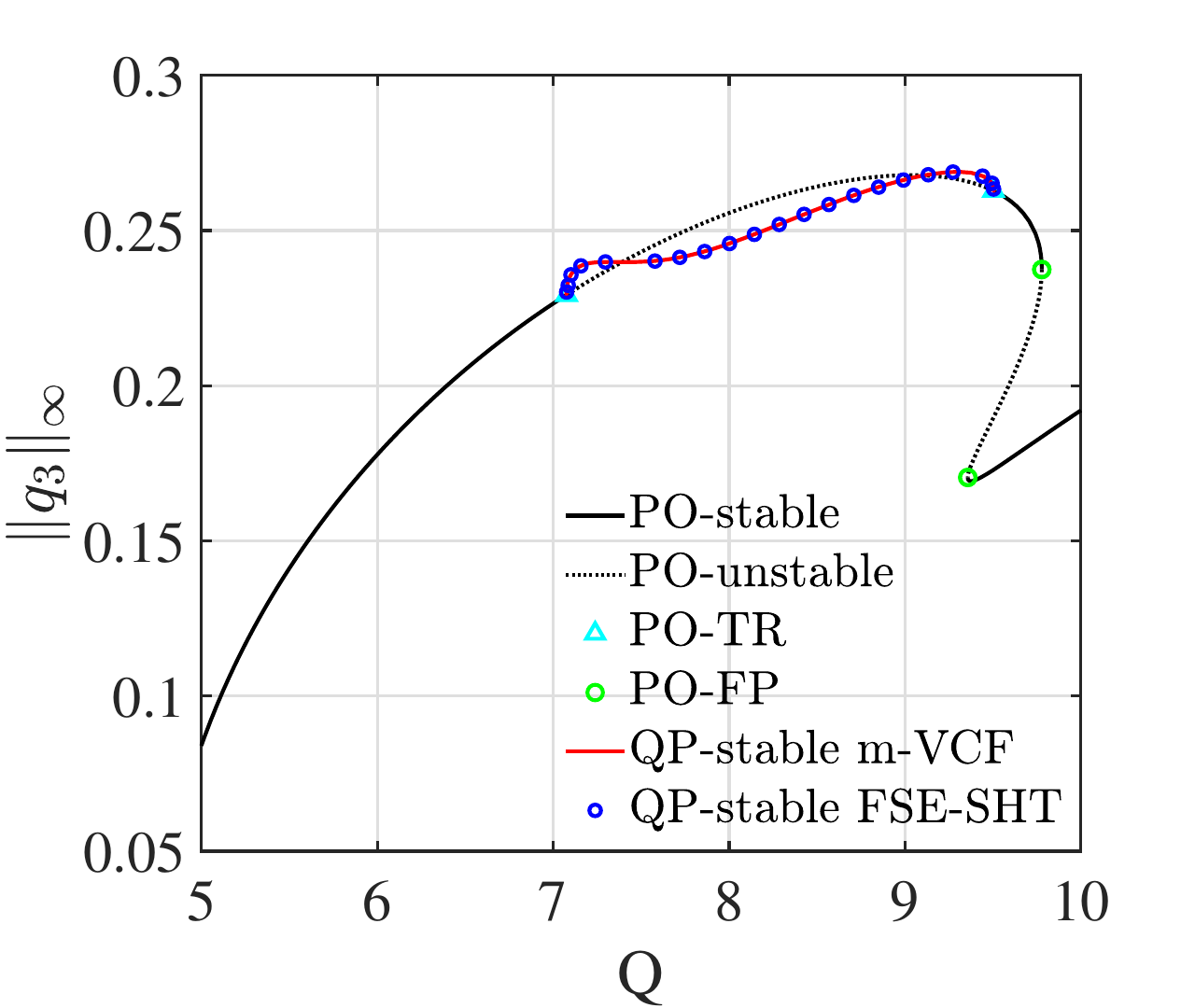}
		\subcaption{$q_3$}
	\end{subfigure}
	\caption{\small Branches of periodic and quasi-periodic orbits emerging from Neimark-Sacker/Torus bifurcations along continuation parameter $Q$ in the self-excited airfoil system.}
	\label{figQq}
	% Three panels showing branches of periodic and quasi-periodic orbits for the state variables q1, q2 and q3 emerging from Neimark-Sacker torus bifurcations along the continuation parameter Q.
\end{figure}

For this self-excited system, as $Q$ evolves, its stable equilibrium point undergoes a Hopf bifurcation and loses stability at $Q= 4.7440$, inducing a periodic solution with an unknown base frequency. This procedure can be implemented using the \textsc{eq} and \textsc{po} toolboxes in COCO, where the \texttt{ode\_HB2po} constructs the periodic orbit starting from the Hopf point. Notably, the proposed \textsc {QuasiP} toolbox is also capable of computing periodic solutions, which can be achieved by specifying $d=1$. As shown in Fig. \ref{figQq}, we first use \texttt{ode\_isol2QuasiP} to encode the periodic branch, indicated by the black curve

\begingroup
\scriptsize
\begin{verbatim}
	pname = {'Q'};
	p0 = 6;
	prob = coco_prob();
	ode_opts = struct('n',3, 'd',1, 'e',0, 'isfwithu',false);
	amp_opts = struct('isamp',true,'isuamp',true,'outdof',[1,2,3]);
	sta_opts = struct('issta',true,'L1',2^8);
	prob = coco_set(prob,'QuasiP','ode_opts',ode_opts,'amp_opts',amp_opts,'sta_opts',sta_opts); 
	PHI_INITIAL = struct( 'param',  'MP', ...
	                      'method', 'mVCF', ...
	                      'type',   { {'HB'} }, ...
	                      'k',      { {9} }, ... 
	                      'P',      { {1} }, ...
	                      'S',      { {2^5} }, ...
	                      'S_wave', { {2^8} } );
	prob = coco_set(prob, 'QuasiP', 'PHI_INITIAL', PHI_INITIAL); 
	funcs = {@Airfoil1_F, @Airfoil1_DFDX, [], @Airfoil1_L}; 
	prob = ode_isol2QuasiP(prob, '', funcs{:}, Xk_MF0, OM0, pname, p0);
	coco(prob, 'qp_d1', [], 1, {'Q' 'u_om1'}, [5 10]);
\end{verbatim}
\endgroup
where the \texttt{OM0} and \texttt{Xk\_MF0} are predicted by numerical integration. In Fig. \ref{figQq}, the stable periodic solution then undergoes an \texttt{TR} bifurcation and loses stability at $Q = 7.0762$, giving rise to a quasi-periodic solution with two unknown base frequencies. A second \texttt{TR} bifurcation occurs at a larger value of $Q = 9.5035$, where the periodic orbit regains stability and the quasi-periodic solution vanishes. One can use \texttt{ode\_TR2QuasiP} to encode this quasi-periodic branch between $Q \in [7.0762,9.5035]$

\begingroup
\footnotesize
\begin{verbatim}
	bd   = coco_bd_read('qp_d1');
	lab  = coco_bd_labs(bd,'TR');
	lab  = min(lab);
	prob = coco_prob();
	amp_opts = struct('isamp',true,'isuamp',true,'isht',true,'outdof',[1,2,3]);
	sta_opts = struct('issta',true,'S',2^5,'L1',2^8,'N_Ly',500,'Omt',[1,2]);
	prob = coco_set(prob,'QuasiP','amp_opts',amp_opts,'sta_opts',sta_opts); 
	PHI_INITIAL = struct( 'param', 'MP', ...
	                      'method', 'mVCF', ...
	                      'type',   { {'HB','HB'} }, ... 
	                      'k',      { {9,7} }      , ...       
	                      'P',      { {1,1} }      , ...    
	                      'S',      { {2^6,2^6} }  , ...
	                      'S_wave', { {2^8,2^8} }  , ...
	                      'OmOd' ,   [1,2] );
	prob = coco_set(prob, 'QuasiP', 'PHI_INITIAL', PHI_INITIAL); 
	prob = ode_TR2QuasiP(prob, '', 'qp_d1',  lab , 0.1);
	coco(prob, 'qp_d2_mvf', [], 1, { 'Q' 'u_om1' 'u_om2'}, [7.0762 9.5035]);
\end{verbatim}
\endgroup
where \texttt{TR} represents a Neimark–Sacker (torus) bifurcation point at which a periodic orbit loses stability to spawn a 2-torus; $\varepsilon = 0.1$ in Eq. \eqref{eqTRQP}. The \texttt{amp\_opts}, \texttt{sta\_opts} and \texttt{PHI\_INITIAL} are reconfigured to compute quasi-periodic solutions with 2 base frequencies emerging from the \texttt{TR} bifurcation. By contrast, \texttt {ode\_opts} and \texttt {funcs} are inherited in \texttt {ode\_TR2QuasiP}, where $d$ is set to 2. Furthermore, suppose that the \textit{m}-VCF method is used to compute the periodic solutions without supplying \texttt{fth}, whereas the FSE-SHT method with $e>0$ is intended for the quasi-periodic continuation; then \texttt{fth} can be supplied within \texttt{ode\_TR2QuasiP}, i.e.,

\begingroup
\footnotesize
\begin{verbatim}
	prob = ode_TR2QuasiP(prob, '', 'qp_d1',  lab , 0.1, @fth);
\end{verbatim}
\endgroup

\begin{figure}[!htbp]
	\centering
	\begin{subfigure}{0.4\textwidth}
		\includegraphics[width=\textwidth]{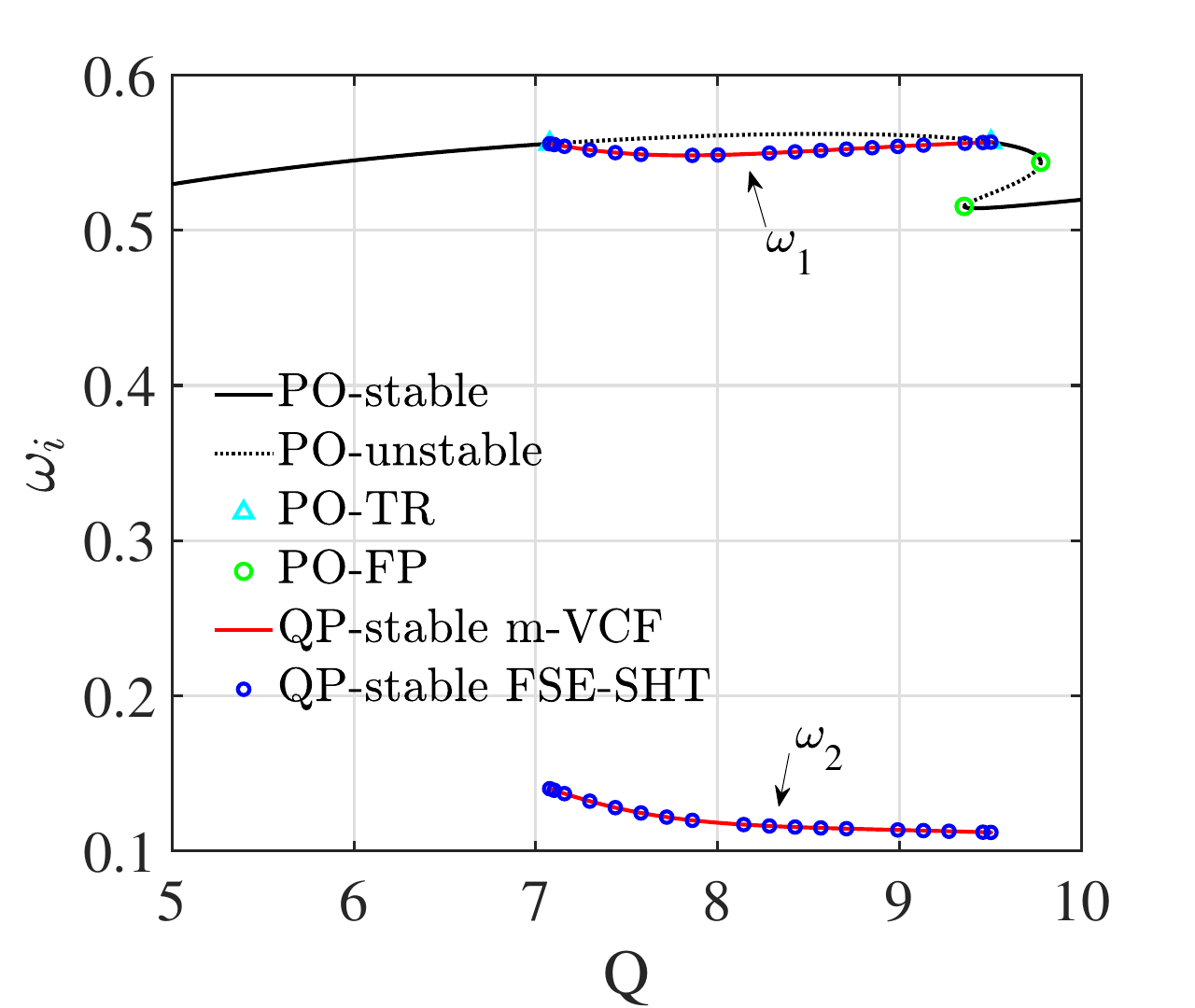}
		\caption{\small $Q\text{-}\omega_i$}
	\end{subfigure}
	\hspace{0.04\textwidth}
	\begin{subfigure}{0.4\textwidth}
		\includegraphics[width=\textwidth]{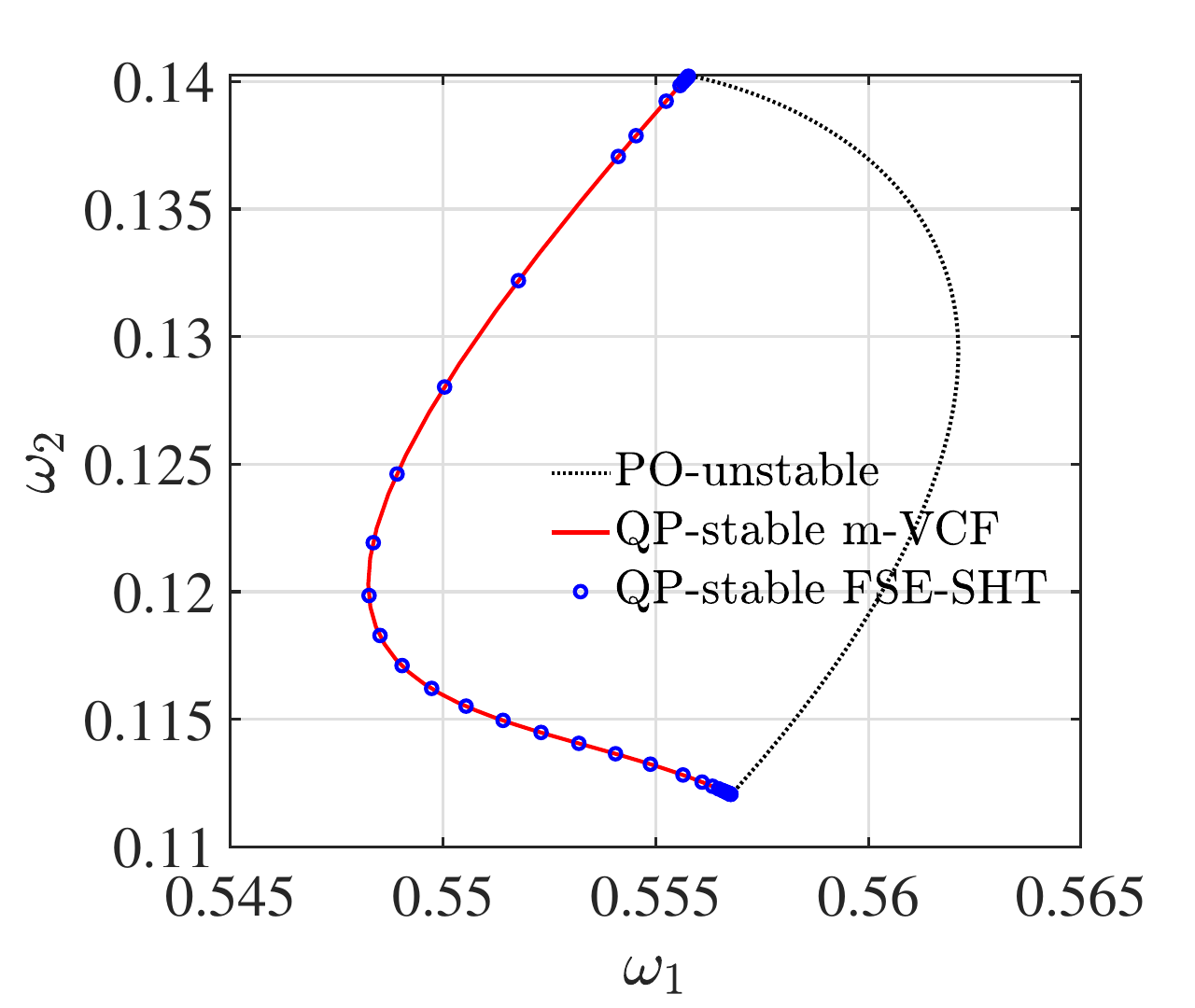}
		\caption{\small $\omega_1\text{-}\omega_2$}
	\end{subfigure}
	\caption{\small Base frequencies of periodic and quasi-periodic orbits emerging from Neimark-Sacker/Torus bifurcations along continuation parameter $Q$ in the self-excited airfoil system.}
	\label{figQOme}
	% Two panels showing the base frequencies of periodic and quasi-periodic orbits as functions of Q and the relation between omega1 and omega2.
\end{figure}

Fig. \ref{figQq} shows the quasi-periodic solutions obtained by the two methods, which exhibit good agreement. Furthermore, Fig. \ref {figQOme} illustrates how the base frequencies $\omega_i$ of periodic and quasi-periodic solutions evolve as $Q$ varies. At the \texttt{TR} bifurcation, $\omega_1$ remains unchanged for both the periodic and newly born quasi-periodic solutions, and a new base frequency $\omega_2$ is generated, where $\omega_1$ and $\omega_2$ are incommensurate. The base frequencies calculated by the two methods also show good agreement. For the initialization method of quasi-periodic solutions from periodic orbits, we present in Fig. \ref {figQOme}b the relation between the second predicted base frequency (extracted from periodic solutions) and $\omega_1$ in the interval between two \texttt{TR} bifurcations. It is observed that the predicted frequency agrees closely with the true value near the \texttt{TR} bifurcation, which lays the foundation for \texttt{ode\_TR2QuasiP} to handle such problems. 

\begin{figure}[!htbp]
	\centering
	\begin{subfigure}{0.4\textwidth}
		\includegraphics[width=\textwidth]{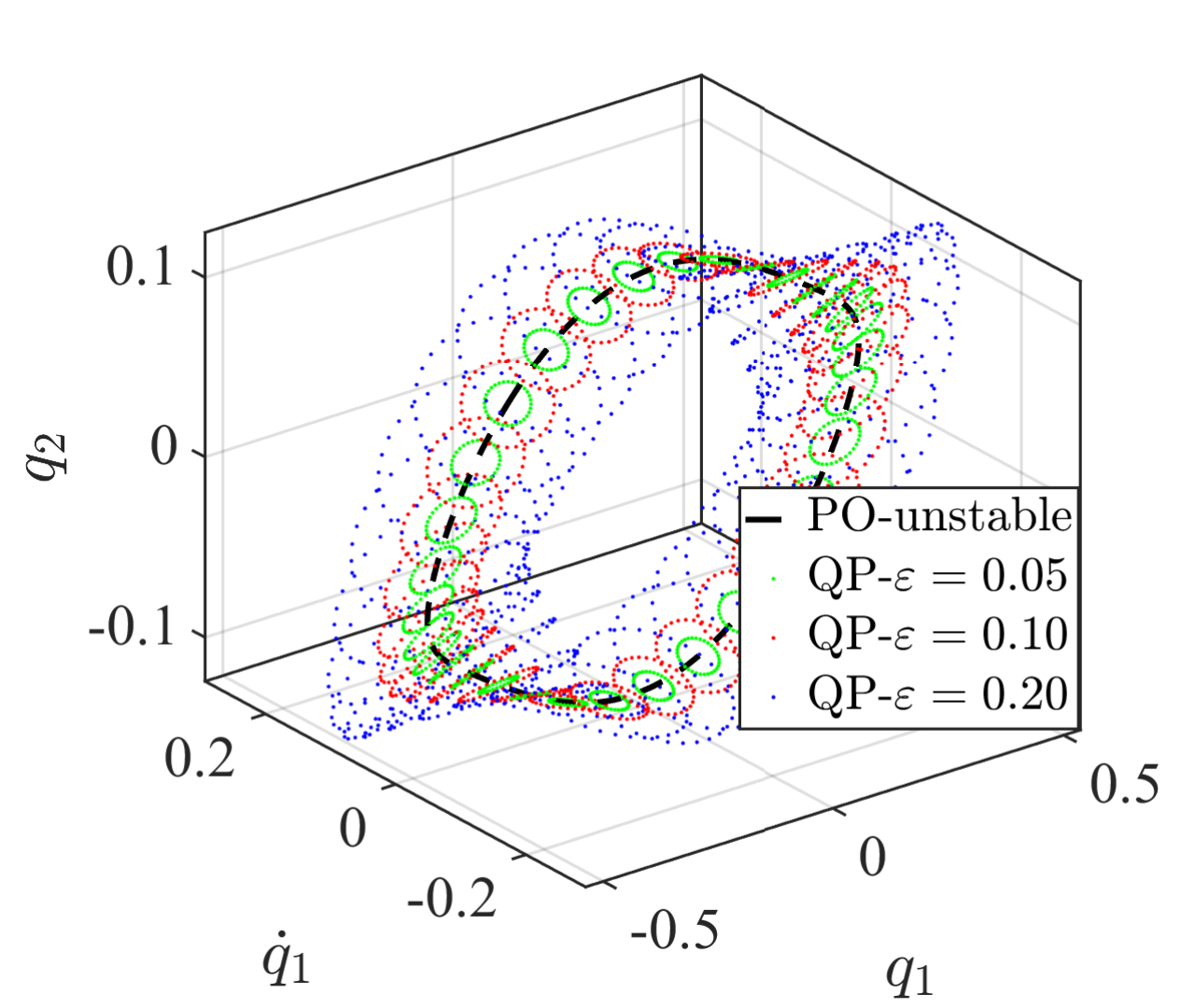}
		\caption{\small \texttt{TR1} at $Q=7.0762$}
	\end{subfigure}
	\hspace{0.04\textwidth}
	\begin{subfigure}{0.4\textwidth}
		\includegraphics[width=\textwidth]{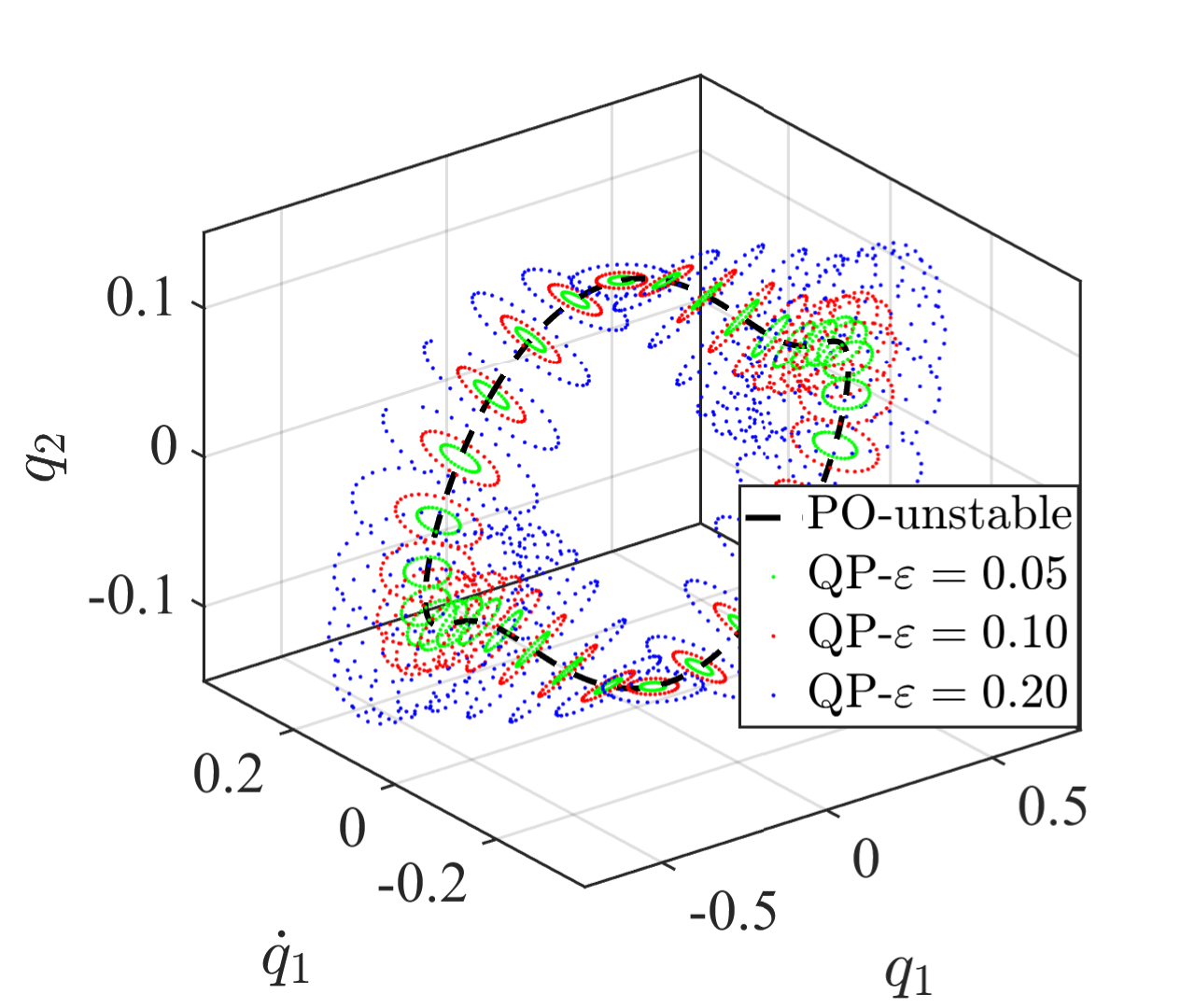}
		\caption{\small \texttt{TR2} at $Q=9.5035$}
	\end{subfigure}
	\caption{\small Initialization of quasi-periodic solutions emerging from Neimark-Sacker/Torus bifurcations in the self-excited airfoil system.}
	\label{figTR}
	% Two panels showing the initialization of quasi-periodic solutions from the TR1 and TR2 Neimark-Sacker torus bifurcations at different Q values.
\end{figure}

Eq. \eqref{eqTRQP} controls the spatial extent of the quasi-periodic solution in the phase space through $\varepsilon$. As illustrated in Fig. \ref{figTR}, the initialization of the quasi-periodic solution is essentially reduced to a limit cycle spanned by the eigenvectors $\bm{\nu}(\theta_1)$ at an arbitrary point on the periodic orbit. A larger $\varepsilon$ yields a wider spanned region, accompanied by greater spectral energy associated with $\omega_2$. In general, after the \texttt{TR} bifurcation, the amplitude of the quasi-periodic solution increases rapidly under small variations of the continuation parameter, as shown in Fig. \ref{figQq}. To avoid incorrect convergence toward the periodic solution during continuation, we may appropriately increase $\varepsilon$ to enforce convergence to the quasi-periodic solution.

% \enlargethispage{20pt}

\section{Conclusions}\label{sec6}

This work presents \textsc{QuasiP}, a unified continuation framework tailored for tracing invariant tori and quasi-periodic responses of nonlinear dynamical systems. Distinct from existing continuation toolboxes, this toolbox supports both first- and second-order ordinary differential equations, covering autonomous, periodically forced, and quasi-periodically forced non-autonomous systems. It can compute multi-frequency quasi-periodic solutions with torus-doubling behavior, where periodic solutions are naturally recovered as a degenerate case. Moreover, the toolbox incorporates a dedicated module for Lyapunov stability evaluation. The feasibility and reliability of \textsc{QuasiP} are validated on two benchmark cases: a SDOF Duffing oscillator and a self-excited airfoil with store. Two extra test models, a non-smooth rotor–stator rubbing system and a finite-element model of von Kármán beam, are bundled with the toolbox for additional tests. The \textit{m}-VCF and FSE-SHT schemes in \textsc{QuasiP} are complementary. \textit{m}-VCF is robust for initial torus guesses but generates many unknowns in high-dimensional problems. FSE-SHT, by comparison, has fewer unknowns and enables parallel computation once a good initial guess is available. Meanwhile, within the same $\mathbb{S}^d$ domain, \textit{m}-VCF provides higher accuracy. One may trace branches with FSE-SHT and refine selected solutions with \textit{m}-VCF for better precision.

As a flexible numerical platform for torus continuation and stability analysis, \textsc{QuasiP} is expected to aid the investigation of complex quasi-periodic dynamics, with ongoing extensions targeting high-dimensional and strongly non-smooth systems. In addition, Lyapunov exponents can only characterize local stability and do not provide a direct criterion for detecting torus bifurcations, which calls for dedicated auxiliary indicators.

\vspace{.5cm}
\noindent\textbf{Acknowledgments} 

This work was supported by the National Natural Science Foundation of China (Grant Nos. 12572010 and 12172267). We would like to thank Hongming Liang and Feng Wang (Southern University of Science and Technology) for valuable discussions during the development of \textsc{QuasiP}.

\begin{appendices}

\section{Transformation matrices in \textit{m}-VCF}\label{appA}

We briefly describe the construction of matrices $\bm{\Xi}_i$ and $\bm{\Gamma}_i$ for the three types of methods in \textit{m}-VCF.

For HB, the shape function $\bm{\Phi}_i$ contains functions $\cos{(k_{i,l}\tau_i)}$ and $\sin{(k_{i,l}\tau_i)}$, where harmonic order $k_{i,l}$ is selected from the set $\{\frac{1}{\mathrm{P}_i},\frac{2}{\mathrm{P}_i},\dots,\mathrm{H}_i\}$ with the maximum harmonic order $\mathrm{H}_i$. The matrices $\bm{\Xi}_i$ are computed by the following Fourier-Galerkin procedure
\begin{equation}
	\begin{aligned}
		\bm{\Xi}_{i}{}^{0}=\frac{\left\lceil2\right\rceil}{2\mathrm{P}_i\pi}\int_{0}^{2\mathrm{P}_i\pi}\bm{\Phi}_{i}^{\mathrm{T}}\bm{\Phi}_{i}d\tau_{i},\quad 
		\bm{\Xi}_{i}{}^{1}=\frac{\left\lceil2\right\rceil}{2\mathrm{P}_i\pi}\int_{0}^{2\mathrm{P}_i\pi}\bm{\Phi}_{i}^{\mathrm{T}}\bm{\Phi}_{i}^{\prime}d\tau_{i} ,\quad
		\bm{\Xi}_{i}{}^{2}=\frac{\left\lceil2\right\rceil}{2\mathrm{P}_i\pi}\int_{0}^{2\mathrm{P}_i\pi}\bm{\Phi}_{i}^{\mathrm{T}}\bm{\Phi}_{i}^{\prime\prime}d\tau_{i}
	\end{aligned}
\end{equation}
The matrix $\bm{\Gamma}_i{}^0:= \bm{\Phi}_{i}(k_i,\bar{\tau}_i)$ and $\bm{\Gamma}_i{}^1:= \bm{\Phi}^\prime_{i}(k_i,\bar{\tau}_i)= \bm{\Gamma}_i{}^0 \bm{\Xi}_{i}{}^{1}$. Moreover, $\bm{\Gamma}_i{}^{0,-1}$ is the Moore-Penrose pseudo inverse of $\bm{\Gamma}_i{}^0$, i.e., $\bm{\Gamma}_i{}^{0,-1}\times\bm{\Gamma}_i{}^0 = \mathbf{I}_{\mathrm{U}_i}$.

For FD, $k_i = \bar{\tau}_i$ holds, and its matrices are assembled respectively from $ [\alpha_{g,l},\cdots,\alpha_{g,0},\cdots,\alpha_{g,r}]$, with $g =0,1,2$ indexing $\bm{\Xi}_{i}{}^{g}$ and $w_i=\{l,\dots,0,\dots,r\}$ denotes the positions of neighboring points selected in the difference formulation \eqref{eqfd}
\begin{equation}
	\left.\frac{\partial^g\mathbf{X}^{i-1}(\tau_i,\bm{\tau}_{i+1}^d)}{\partial\tau_i{}^g}\right|_{\tau_{i,j}}=\frac{1}{(\Delta\tau_i)^g}\sum_{p=l}^{r}\alpha_{g,p}\mathbf{X}^i(k_{i,j+p},\bm{\tau}_{i+1}^d)
	\label{eqfd}
\end{equation}
then
\begin{equation}
	\bm{\Xi}_{i}{}^{g}=\frac1{(\Delta\tau_i)^\mathrm{g}}
	\begin{bmatrix}
		\alpha_{_{\mathrm{g},0}} &\alpha_{_{\mathrm{g},r}}& & &\alpha_{_{\mathrm{g},l}}\\
		\alpha_{_{\mathrm{g},l}}&\alpha_{_{\mathrm{g},0}} &\alpha_{_{\mathrm{g},r}}& &\\
		&\ddots&\ddots&\ddots &\\
		&&\alpha_{_{\mathrm{g},l}}&\alpha_{_{\mathrm{g},0}} &\alpha_{_{\mathrm{g},r}}\\
		\alpha_{_{\mathrm{g},r}}&&&\alpha_{_{\mathrm{g},l}}&\alpha_{_{\mathrm{g},0}}\\			
	\end{bmatrix}
\end{equation}
where $\Delta\tau_i = \frac{2\pi}{\mathrm{S}_i}$. The matrices $\bm{\Gamma}_i{}^0= \bm{\Gamma}_i{}^{0,-1} = \mathbf{I}_{\mathrm{U}_i}$ and $\bm{\Gamma}_i{}^1 = \bm{\Gamma}_i{}^0 \bm{\Xi}_{i}{}^{1}= \bm{\Xi}_{i}{}^{1}$.

For CO, $k_i = \bar{\tau}_i$ also holds. The matrices $\bm{\Xi}_i$ correspond to the values of shape functions $\bm{\Phi}_i$ at the Gauss point $\mathring{\tau}_i$, i.e.,
\begin{equation}
	\bm{\Xi}_{i}{}^{g} = \frac{\partial^g \bm{\Phi}_i(k_i,\mathring{\tau}_i)}{\partial\tau_i{}^g} =
	\begin{bmatrix}
		\mathring{L}^g_{i;0} & \cdots & \mathring{L}^g_{i;m_i} \\
		& \mathring{L}^g_{i;0} & \cdots & \mathring{L}^g_{i;m_i} \\
		& & &  \ddots & \\
		\mathring{L}^g_{i;m_i} & & & \mathring{L}^g_{i;0} & \cdots 
	\end{bmatrix}
\end{equation}
with Lagrange basis polynomials of degree $m_i$
\begin{equation}
	L^0_{i;w}(\tau_i)= \prod_{o = 0, o\neq w}^{m_i} \frac{\tau_i - \tau_{i;o}}{\tau_{i;w} - \tau_{i;o}}
	, \quad w = 0,\cdots,m_i
\end{equation}
where $\tau_{i;w} - \tau_{i;o} = (w-o)\Delta \tau_i = \frac{2 (w-o)\pi}{\mathrm{S}_i}$ and $\tau_i$ of $L^0_{i;w}(\tau_i)$ is defined in the interval $[\tau_{i;0},\tau_{i;m})$. $L^1$ and $L^2$ are derivatives of $L^0$ with respect to $\tau_i$. Similarly, the matrices $\bm{\Gamma}_i{}^0= \bm{\Gamma}_i{}^{0,-1} = \mathbf{I}_{\mathrm{U}_i}$ and $\bm{\Gamma}_i{}^1$ correspond to the values of shape functions $\bm{\Phi}^\prime_i$ at $\bar{\tau}_i$. 

For detailed calculations, see the functions \texttt{MP\_\hspace{0pt}mVCF\_\hspace{0pt}ShapeF\_\hspace{0pt}HB}, \texttt{MP\_\hspace{0pt}ShapeF\_\hspace{0pt}FD}, and \texttt{MP\_\hspace{0pt}ShapeF\_\hspace{0pt}CO}.

\section{Numerical integration for FSE-SHT}\label{appB}

For a trajectory $\mathbf{y}(\phi_1,\bm{\phi}_2^d)$ at specified $\bm{\phi}_2^d$, assuming that the initial state $\mathbf{y}_s$ at $\phi_1 = \phi_{1s}$ is known, the terminal state $\mathbf{y}_e$ at $\phi_1 = \phi_{1e}$ and its parameter sensitivities with respect to $\mathbf{y}_s$, $\bm{\omega}_1^e$ and $\mathbf{p}$ can be computed by the first-order integrator (e.g., \texttt{ode45, ode23, ode113, ode15s, ode23s, ode23t, ode23tb})
\begin{equation}
	\begin{cases}
		\bm{\Psi}^\prime = \frac{1}{\omega_1}\mathbf{g}, & \bm{\Psi}(\phi_{1s} ) = \mathbf{y}_s\\
		\bm{\Psi}_{\mathbf{y}_s}^\prime = \frac{1}{\omega_1} \frac{\partial \mathbf{g}}{\partial\mathbf{y}}\bm{\Psi}_{\mathbf{y}_s}, & \bm{\Psi}_{\mathbf{y}_s}(\phi_{1s} ) = \mathbf{I}_N\\
		\bm{\Psi}_{\omega_1}^\prime =\frac{1}{\omega_1} \frac{\partial \mathbf{g}}{\partial\mathbf{y}}\bm{\Psi}_{\omega_1} 
		-\frac{1}{\omega_1^2}\mathbf{g} - \sum_{j=2}^d \frac{\omega_j\phi_1}{\omega_1^3}\frac{\partial \mathbf{g}}{\partial\breve{\theta}_j}, & \bm{\Psi}_{\omega_1}(\phi_{1s} ) = \mathbf{0} \\
		\bm{\Psi}_{\omega_j}^\prime =\frac{1}{\omega_1} \frac{\partial \mathbf{g}}{\partial\mathbf{y}}\bm{\Psi}_{\omega_j} 
		+ \frac{\phi_1}{\omega_1^2}\frac{\partial \mathbf{g}}{\partial\breve{\theta}_j}, & \bm{\Psi}_{\omega_j}(\phi_{1s} ) = \mathbf{0} \\
		\bm{\Psi}_{\mathbf{p}}^\prime = \frac{1}{\omega_1} \frac{\partial \mathbf{g}}{\partial\mathbf{y}}\bm{\Psi}_{\mathbf{p}}              
		+\frac{1}{\omega_1} \frac{\partial \mathbf{g}}{\partial\mathbf{p}}, & \bm{\Psi}_{\mathbf{p}}(\phi_{1s} ) = \mathbf{0} \\
	\end{cases}
\end{equation}
where the flow $\bm{\Psi}:= \mathbf{y}$. For detailed calculations, see the function \texttt{MT\_SHT\_MATLABsolver1}.  

Similarly, for second-order ODEs given below
\begin{equation}
	\omega_1^2\mathbf{A}(\mathbf{p})\mathbf{x}^{\prime\prime}(\phi_1,\bm{\phi}_2^d) + \omega_1\mathbf{B}(\mathbf{p})\mathbf{x}^{\prime}(\phi_1,\bm{\phi}_2^d)
	+ \mathbf{C}(\mathbf{p})\mathbf{x}(\phi_1,\bm{\phi}_2^d) - \mathbf{f}(\mathbf{x},\omega_1\mathbf{x}^{\prime}, \bm{\theta}_1^e,\mathbf{p} ) = \mathbf{0}
\end{equation} 
where $\mathbf{y}:=[\mathbf{x};\,\mathbf{x}^\prime]$ is the vector of state variables with $N = 2n$. The second-order integrator (e.g., \texttt{Newmark}) is adopted as follows
\begin{equation}
	\begin{cases}
		\breve{\mathbf{M}}\bm{\Psi}^a + \breve{\mathbf{D}}\bm{\Psi}^u + \mathbf{K}\bm{\Psi}^q = \mathbf{f} \\
		\breve{\mathbf{M}}\bm{\Psi}^a_{-} + (\breve{\mathbf{D}} - \frac{\partial \mathbf{f}}{\partial \mathbf{u}})\bm{\Psi}^u_{-} + (\mathbf{K} - \frac{\partial \mathbf{f}}{\partial \mathbf{q}})\bm{\Psi}^q_{-} = [\mathbf{F}_{\mathbf{q}},\mathbf{F}_{\mathbf{u}},\mathbf{F}_{\bm{\omega}_1^d},\mathbf{F}_{\mathbf{p}}]
	\end{cases}
\end{equation}
where $\breve{\mathbf{M}} = \omega_1^2\mathbf{A}$, $\breve{\mathbf{D}} = \omega_1\mathbf{B}$, and $\mathbf{K} = \mathbf{C}$; $\mathbf{a} = \mathbf{x}^{\prime\prime}$, $\mathbf{u} = \mathbf{x}^{\prime}$, and $\mathbf{q} = \mathbf{x}$; $\mathbf{q}(\phi_{1s} ) = \mathbf{q}_s$ and $\mathbf{u}(\phi_{1s} ) = \mathbf{u}_s$; $\bm{\Psi}_{-} = [\bm{\Psi}_{\mathbf{q}_s},\bm{\Psi}_{\mathbf{u}_s},\bm{\Psi}_{\bm{\omega}_1^e},\bm{\Psi}_{\mathbf{p}}]$. Consequently, 
$\bm{\Psi}^q_{-}(\phi_{1s}) = [\mathbf{I}_n,\mathbf{0}_{n,n},\mathbf{0}_{n,e},\mathbf{0}_{n,a}]$ and $\bm{\Psi}^u_{-}(\phi_{1s}) = [\mathbf{0}_{n,n},\mathbf{I}_n,\mathbf{0}_{n,e},\mathbf{0}_{n,a}]$; $\mathbf{F}_{\mathbf{q}} = \mathbf{0}_{n,n}$, $\mathbf{F}_{\mathbf{u}} = \mathbf{0}_{n,n}$, and    
\begin{equation}
	\begin{cases}
		\mathbf{F}_{\omega_1} = -\frac{2}{\omega_1}(\mathbf{f}-\mathbf{K}\mathbf{q} - \breve{\mathbf{D}}\mathbf{u} ) - \mathbf{B}\mathbf{q}  - \sum_{j=2}^d \frac{\omega_j\phi_1}{\omega_1^2}\frac{\partial \mathbf{f}}{\partial\breve{\theta}_j} \\
		\mathbf{F}_{\omega_j} = \frac{\phi_1}{\omega_1}\frac{\partial \mathbf{f}}{\partial\breve{\theta}_j} \\
		\mathbf{F}_{\mathrm{P}_i} = \frac{\partial \mathbf{A}}{\partial \mathrm{P}_i}\mathbf{A}^{-1}(\mathbf{f}-\mathbf{K}\mathbf{q} - \breve{\mathbf{D}}\mathbf{u}) + \frac{\partial \mathbf{f}}{\partial \mathrm{P}_i} - \frac{\partial \mathbf{C}}{\partial \mathrm{P}_i}\mathbf{q} - \frac{\partial \mathbf{B}}{\partial \mathrm{P}_i}\mathbf{u}
	\end{cases}
\end{equation}
For detailed calculations, see the function \texttt{Newmark}.  

Then, the Jacobian matrix of the NAEs can be computed by the following procedure
\begin{equation}
	\begin{cases}
		\bm{\Psi} \\
		\bm{\Psi}_{\mathbf{y}_s} \\
		\bm{\Psi}_{\bm{\omega}_1^e} \\
		\bm{\Psi}_{\mathbf{p}}
	\end{cases}
	\xrightarrow{\text{Assembly}} \,
	\begin{cases}
		\bar{\mathbf{y}}_{e,j} \\
		\frac{\partial \bar{\mathbf{y}}_{e,j} }{ \partial \bar{\mathbf{y}}_{s,j} } \\
		\frac{\partial \bar{\mathbf{y}}_{e,j} }{ \partial \bm{\omega}_1^d } \\
		\frac{\partial \bar{\mathbf{y}}_{e,j} }{ \partial \mathbf{p} }
	\end{cases}
	\xrightarrow{\text{AUS}} \,
	\begin{cases}
		{\mathbf{Y}}_{e,j} \\
		\frac{\partial \mathbf{Y}_{e,j}}{ \partial {\mathbf{Y}}_{s,j} } \\
		\frac{\partial \mathbf{Y}_{e,j}}{ \partial \bm{\omega}_1^d } \\
		\frac{\partial \mathbf{Y}_{e,j}}{ \partial \mathbf{p} }
	\end{cases}
\end{equation}
These quantities are computed by the functions \texttt{MT\_SHT\_HT\_QuasiP} and \texttt{MT\_SHT\_MF\_QuasiP}.

\section{One-parameter continuation with OPC}\label{appC}

For NAEs of $\mathbf{R}(\bm{\mathcal{C}},\bm{\omega}_{u},\lambda) = \mathbf{0}$ with $\mathbf{R}:\mathbb{R}^{NL}\times\mathbb{R}^{d-e}\times\mathbb{R}\to\mathbb{R}^{NL}$, the continuation procedure along parameter $\lambda$ can be formulated by introducing the $d-e$ OPCs in Eq. \ref{eqOPC}, which usually consists two steps: tangent prediction and orthogonal correction 

\textbf{First step: Tangent prediction.} A point $(\bm{\mathcal{C}}_{j+1}^0,\bm{\omega}_{u,j+1}^0,\lambda_{j+1}^0)$ at the ($j+1$)-th point on the continuation branch is first predicted from the tangent vector $\mathbf{T}_{j} = [\Delta \bm{\mathcal{C}}_j;\Delta \bm{\omega}_{u,j};\Delta\lambda_j]$ of $\mathbf{R}(\bm{\mathcal{C}},\bm{\omega}_{u},\lambda) = \mathbf{0}$ at $j$-th known point $(\bm{\mathcal{C}}_{j},\bm{\omega}_{u,j},\lambda_{j})$
\begin{equation}
	\left[\begin{matrix}
		\left.\partial_{\bm{\mathcal{C}}}\mathbf{R}\right|_j & \left.\partial_{\bm{\omega}_u}\mathbf{R}\right|_j & \left.\partial_{\lambda}\mathbf{R}\right|_j \\
		\bm{\Upsilon}^\top(\bm{\mathcal{C}}_j) & \mathbf{0} & 0 \\
		 & \mathbf{T}_{j-1}^\top &  \\
	\end{matrix}\right] 
	\left[\begin{matrix}
		\Delta \bm{\mathcal{C}}_j \\ \Delta \bm{\omega}_{u,j}\\ \Delta\lambda_j \\
	\end{matrix}\right] =
	\left[\begin{matrix}
		\mathbf{0} \\ 	\mathbf{0} \\ 1 \\
	\end{matrix}\right] 
\end{equation} 
where $\partial_{\square}\mathbf{R}$ denotes the partial derivative of $\mathbf{R}(\bm{\mathcal{C}},\bm{\omega}_{u},\lambda)$ with respect to $\square$; the second equation ensures that the coefficient-associated vectors $\bm{\Upsilon}(\bm{\mathcal{C}}_j) = [\Upsilon_{e+1},\Upsilon_{e+2},\cdots,\Upsilon_d] \in \mathbb{R}^{NL\times (d-e)}$ are orthogonal to the vector $\Delta \bm{\mathcal{C}}_j$, the last equation prevents the continuation procedure from turning back. By means of normalization $\mathbf{T}_{j} = \mathbf{T}_{j}/|\lambda|$, the predicted point is
\begin{equation}
	\left[\begin{matrix}
		\bm{\mathcal{C}}_{j+1}^0\\\bm{\omega}_{u,j+1}^0\\\lambda_{j+1}^0
	\end{matrix}\right]
	= 
	\left[\begin{matrix}
		\bm{\mathcal{C}}_j \\ \bm{\omega}_{u,j}\\ \lambda_j \\
	\end{matrix}\right] + \delta s_j \mathbf{T}_{j}
\end{equation} 
where $\delta s_j$ represents the step of $j$-th point.

\textbf{Second step: Orthogonal corrections.}

The next solution point $(\bm{\mathcal{C}}_{j+1},\bm{\omega}_{u,j+1},\lambda_{j+1})$ can then be computed by using the Newton-Raphson algorithm
iteratively with the predicted point $(\bm{\mathcal{C}}_{j+1}^0,\bm{\omega}_{u,j+1}^0,\lambda_{j+1}^0)$ as the initial condition
\begin{equation}
	\left[\begin{matrix}
		\left.\partial_{\bm{\mathcal{C}}}\mathbf{R}\right|_{j+1}^k & \left.\partial_{\bm{\omega}_u}\mathbf{R}\right|_{j+1}^k & \left.\partial_{\lambda}\mathbf{R}\right|_{j+1}^k \\
		\bm{\Upsilon}^\top(\bm{\mathcal{C}}_{j+1}^k) & \mathbf{0} & 0 \\
		& \mathbf{T}_{j}^\top &  \\
	\end{matrix}\right] 
	\left[\begin{matrix}
		\delta \bm{\mathcal{C}}_{j+1}^{k+1} \\ \delta \bm{\omega}_{u,j+1}^{k+1}\\ \delta\lambda_{j+1}^{k+1} \\
	\end{matrix}\right] =   
	\left[\begin{matrix}
		-	\left.\mathbf{R}\right|_{j+1}^k \\ 	\mathbf{0} \\ 0 \\
	\end{matrix}\right] 
\end{equation}
where the second equation also ensures that the coefficient-associated vectors $\bm{\Upsilon}^\top(\bm{\mathcal{C}}_{j+1}^k)$ are orthogonal to the vector $\delta \bm{\mathcal{C}}_{j+1}^{k+1}$. The last equation is known as the orthogonal condition, which corrects the solution iteratively in the direction orthogonal to $\mathbf{T}_{j}$ until the residual $\left\| \left.\mathbf{R}\right|_{j+1}^k \right\| \le \epsilon$ is satisfied, with $\epsilon$ being a user-defined convergence criterion. The point is updated via the additive correction given below
\begin{equation}
	\left[\begin{matrix}
		 \bm{\mathcal{C}}_{j+1}^{k+1} \\  \bm{\omega}_{u,j+1}^{k+1} \\
		 \lambda_{j+1}^{k+1} \\
	\end{matrix}\right]
	= 
	\left[\begin{matrix}
		\bm{\mathcal{C}}_{j+1}^{k} \\  \bm{\omega}_{u,j+1}^{k} \\
		\lambda_{j+1}^{k} \\
	\end{matrix}\right] + \left[\begin{matrix}
	\delta \bm{\mathcal{C}}_{j+1}^{k+1} \\ \delta \bm{\omega}_{u,j+1}^{k+1}\\ \delta\lambda_{j+1}^{k+1} \\
	\end{matrix}\right]
\end{equation}

\end{appendices}

\end{document}